\PassOptionsToPackage{nospace}{cite}
\documentclass{m2an}
\usepackage[T1]{fontenc}
\usepackage{lmodern,microtype,amsmath,amssymb,amsthm,mathtools,stmaryrd,mathrsfs}
\usepackage{enumitem,booktabs,tabularx,graphicx,placeins}
\usepackage[hidelinks,hypertexnames=false]{hyperref}
\newtheorem{theorem}{Theorem}[section]
\newtheorem{lemma}[theorem]{Lemma}
\newtheorem{proposition}[theorem]{Proposition}

\theoremstyle{remark}\newtheorem{remark}[theorem]{Remark}
\newtheorem*{remark*}{Remark}
\numberwithin{equation}{section}
\newcommand{\R}{\mathbb R}
\newcommand{\K}{\mathbb K}
\newcommand{\Vs}{\mathcal V}
\newcommand{\St}{\operatorname{St}_M(N,p)}
\newcommand{\Mset}{\mathcal M}
\newcommand{\Hess}{\operatorname{Hess}}
\newcommand{\tr}{\operatorname{tr}}
\newcommand{\hp}[2]{(#1,#2)_H}
\newcommand{\gm}[2]{\llbracket #1,#2\rrbracket_H}
\newcommand{\gma}[2]{\llbracket #1,#2\rrbracket_a}
\newcommand{\norm}[1]{\lVert #1\rVert}
\newcommand{\bu}{{\mathbf u}}\newcommand{\bv}{{\mathbf v}}\newcommand{\bw}{{\mathbf w}}
\newcommand{\bz}{{\mathbf z}}\newcommand{\bx}{{\mathbf x}}

\newcommand{\Ly}{\mathcal L}
\newcommand{\op}{\mathrm{op}}
\allowdisplaybreaks[1]
\setlist{itemsep=3pt,topsep=5pt}
\newcolumntype{Y}{>{\raggedright\arraybackslash}X}

\newif\ifarxiv\arxivtrue
\makeatletter
\ifarxiv
  \def\@NMJRNL@E{}\def\@NMJRNL@F{}\def\@JRNL@X{}\def\@SKIP@Ab{\vspace*{1cm}}
  \def\ps@firstpage{\ps@plain\def\@oddhead{\null\hss}\let\@evenhead\@oddhead}
  \def\@MSSG@RNNGTTL{\uppercase{An efficient splitting method for GP and KS energies}}
  \def\@MSSG@RNNGTHR{\uppercase{Jiaxing Li and Xiangxiong Zhang}}
  \let\@setdate\relax
\fi
\makeatother

\begin{document}
\title{An efficient splitting method for Gross--Pitaevskii and Kohn--Sham energies with manifold constraints}
\runningtitle{An efficient splitting method for GP and KS energies}
\author{Jiaxing Li}\address{Department of Mathematics, Purdue University, 150 N. University Street,
  West Lafayette, IN 47907; \email{li4944@purdue.edu\ \&\ zhan1966@purdue.edu}}
\author{Xiangxiong Zhang}\sameaddress{1}

\begin{abstract}
We propose and analyze a scheme based on the Davis--Yin splitting (DYS) for the
discretized coupled Gross--Pitaevskii (GP) model and Kohn--Sham (KS) model.
The scheme is simple, with each iteration consisting of a discrete $L^2$ projection onto the manifold, an explicit gradient evaluation, and an inversion of a shifted Laplacian, easily implemented by fast GPU solvers.
For the discrete coupled GP problem with a positive definite interaction
matrix and a monotone discrete Laplacian, we prove global convergence to the
unique positive ground state for every nonnegative feasible initial guess.
For the discrete KS problem in the local density approximation, we prove
that the whole sequence of orbitals converges to a critical point for every
orthonormal initial guess. Both results hold for any constant step size below a threshold.
In numerical tests for KS, Anderson-accelerated DYS is as fast as Riemannian Newton on
a pentacene problem. On one node with eight
H200 GPUs, it reaches a stationarity residual below $10^{-8}$
for the water box of $4096$ orbitals with 5 billion unknowns and 134 billion grid
values, in 618 seconds, about $1.7$ times faster than Riemannian CG.
\end{abstract}
\maketitle

\section{Introduction}\label{sec:model}

\subsection{Continuum and discrete problems}
The continuum Gross--Pitaevskii (GP) and Kohn--Sham (KS) models describe
Bose--Einstein condensates~\cite{BaoCai} and electronic
structure~\cite{KS65}, respectively. Following~\cite[Section~2.1]{APSnewton}, we write the energies in both models as
\begin{equation}\label{eq:intro-energy}
 E(\bu)=\frac12\sum_{j=1}^p\int_\Omega|\nabla u_j|^2\,dx+F(\bu),
 \qquad \bu=(u_1,\ldots,u_p),
\end{equation}
where $\Omega\subset\R^d$, $d\le3$, and real or complex $u_j$ satisfy
suitable boundary conditions such as homogeneous Dirichlet, Neumann, or
periodic boundary conditions.
The GP and KS ground-state problems minimize $E$ over the respective
sets
\begin{equation}\label{eq:intro-constraints}
 \mathcal M_{\rm GP}=\left\{\bu:\int_\Omega |u_j|^2\,dx=N_j,\quad 1\le j\le p\right\},
 \qquad
 \mathcal M_{\rm KS}=\left\{\bu:\int_\Omega \overline{u_i}u_j\,dx=\delta_{ij},
                  \quad 1\le i,j\le p\right\}.
\end{equation}
These are the generalized oblique manifold (GP, with $N_j>0$) and the Stiefel manifold (KS).

For coupled GP with potentials $V_j$ and symmetric interaction coefficients
$\kappa_{ij}$, $F(\bu)$ is given as
\[
 F_{\rm GP}(\bu)=\frac12\sum_{j=1}^p\int_\Omega V_j|u_j|^2\,dx
   +\frac14\sum_{i,j=1}^p\kappa_{ij}\int_\Omega |u_i|^2|u_j|^2\,dx .
\]

For KS in three dimensions, we consider the spin-unpolarized
local-density approximation (LDA) in atomic units and assume that the $p$
spatial orbitals have a common occupation $f>0$ ($f=2$ for doubly occupied
orbitals). Set $\rho_\bu=\sum_j|u_j|^2$ and let $n_\bu=f\rho_\bu$
be the electron density. The electronic energy divided by $f$ has the
form \eqref{eq:intro-energy} with  $F(\bu)$ given as
\begin{equation}\label{eq:intro-KS-energy}
 F_{\rm KS}(\bu)
 =\int_\Omega\Bigl(V_{\rm loc}\rho_\bu
   +\tfrac f2\rho_\bu V_{\rm H}[\rho_\bu]
   +\tfrac1f e_{\rm xc}(n_\bu)\Bigr)\,dx
   +\sum_{j=1}^p\int_\Omega\overline{u_j}(V_{\rm nl}u_j)\,dx .
\end{equation}
Here $V_{\rm loc}$ is the real local ionic pseudopotential, $V_{\rm nl}$
is the self-adjoint finite-rank nonlocal pseudopotential, and $e_{\rm xc}$ is the
exchange--correlation energy per unit volume. The Hartree potential
satisfies $-\Delta V_{\rm H}[\rho]=4\pi\rho$ with the chosen electrostatic
boundary conditions. In the periodic case, the source is
$4\pi(\rho-\langle\rho\rangle_\Omega)$, with $\langle\rho\rangle_\Omega$ denoting
the spatial mean of $\rho$, and the potential $V_{\rm H}[\rho]$ has zero mean.
In \eqref{eq:intro-KS-energy} we have used the linearity of the Hartree
potential, $V_{\rm H}[n_\bu]=fV_{\rm H}[\rho_\bu]$.

By discretizing the energies
and constraints in space via finite element method with quadrature in Section~\ref{sec:setting}, with discrete negative Laplacian $-\Delta_h$
and discrete $L^2$ inner product $(\cdot,\cdot)_h$, the resulting finite-dimensional
problems minimize
\begin{equation}\label{eq:intro-discrete-energy}
 E_h(\bu)=\frac12\sum_{j=1}^p(u_j,-\Delta_hu_j)_h+F_h(\bu),
 \qquad \bu\in\mathcal M_h ,
\end{equation}
where $\mathcal M_h$ is the discrete GP or KS constraint set.

\subsection{Numerical methods and their convergence theory}
\emph{Coupled GP.}
For coupled condensates, normalized gradient flows restore the
prescribed masses after each update~\cite{BaoMulti,LiuCai}. Direct minimization
on the product of mass spheres
includes preconditioned and Riemannian conjugate gradients (PCG and RCG)
adapted from scalar GP~\cite{ALT,DP}, which invert only a fixed shifted
Laplacian per step, as well as Riemannian gradient and Newton
methods~\cite{AHPSoblique}.  For a rotating two-component model with
Josephson coupling, whole-sequence convergence of a semi-implicit gradient
flow to a stationary state is proved for sufficiently small time
steps~\cite[Corollary~4.6]{FLT}. Whole-sequence convergence to the
positive ground state is proved for simultaneous continuum energy-adaptive
Riemannian gradient descent (eaRGD) from nonnegative data with suitable shifts
and steps~\cite[Theorem~14]{AHPSoblique}. For a two-component finite-difference
model, the alternating Newton--Noda iteration reaches the positive ground state
from positive data under its hypotheses, including uniqueness of the
nonnegative eigenpair~\cite[Section~4]{HYANNI}.

\emph{Kohn--Sham.}
Gradient flows and Riemannian methods also apply to KS on the manifold of
orthonormal frames; see~\cite{CLMYReview} for a survey of KS
discretizations and solvers. The self-consistent field (SCF) iteration updates
the density from the occupied eigenspace at the current density, often with
Pulay mixing~\cite{Pulay}. Local convergence has been studied for
damped SCF~\cite{CKL}, while the global
convergence analysis of SCF in~\cite{LWWY} assumes a sufficiently large uniform
occupied--unoccupied gap and bounded second derivatives of the
exchange--correlation functional.
Direct minimization methods bypass inner eigensolves and include preconditioned
conjugate gradients~\cite{PTA,DLZZ}, energy-adaptive descent~\cite{APS}
and its conjugate gradient variant~\cite{PPS},
and Riemannian Newton~\cite{APSnewton}. Orthogonality-preserving gradient flows
have local convergence results~\cite{DWZ}, and orbital-wise splittings give
energy stability~\cite{ZWH}. For energy-adaptive descent,
which solves an iterate-dependent shifted Hamiltonian system at each step,
stationarity of accumulation points holds under an assumed step-size descent
condition, and whole-sequence convergence follows if a \L{}ojasiewicz gradient
inequality holds at an accumulation point~\cite{APS}.

\subsection{The proposed efficient splitting scheme}
Our goal is to develop an efficient scheme for both models with a global
convergence guarantee, requiring only the inversion of a fixed shifted Laplacian
in addition to a gradient evaluation and a manifold projection at each
iteration.
This simple scheme is obtained by applying to the discrete problem
\eqref{eq:intro-discrete-energy} the Davis--Yin splitting (DYS)~\cite{DY},
which was designed and is usually used for maximal monotone operator splitting, e.g.,
convex composite minimization. In~\cite{GPE}, we considered the same splitting
scheme for the single-component GP problem, with a proof of global convergence
to the unique positive ground state and a demonstration of its computational
efficiency. See~\cite[Appendix~B]{GPE} and Appendix~\ref{app:dys-derivation}
for the derivation of the scheme.

Given an auxiliary iterate $\bz^k$ and a fixed step
$\gamma>0$, one DYS iteration for~\eqref{eq:intro-discrete-energy} takes the form
\begin{equation}\label{eq:intro-dys}
 \left\{
 \begin{aligned}
 &\bu^k=P(\bz^k),\\
 &\bx^k=(I-\gamma\Delta_h)^{-1}[2\bu^k-\bz^k-\gamma\nabla F_h(\bu^k)],\\
 &\bz^{k+1}=\bz^k+\bx^k-\bu^k.
 \end{aligned}
 \right.
\end{equation}
Here $\nabla F_h$ is the gradient with respect to the discrete $L^2$ inner product, and $P$ is
the discrete $L^2$ projection onto the manifold $\mathcal M_h$, i.e., it is
componentwise mass normalization for GP and polar projection for KS.

Each iteration applies $(I-\gamma\Delta_h)^{-1}$ once per GP component
or KS orbital and evaluates $\nabla F_h$ explicitly. On structured
grids, the shifted Laplacian can be efficiently inverted on GPUs by the simple
methods in~\cite{LiuShenZhang,LiuZhang}.
In KS, evaluating the gradient also requires a Poisson solve for the Hartree
potential. The polar projection forms a $p\times p$ Gram matrix and applies
its inverse square root. In \eqref{eq:intro-dys}, the variable $\bz$ is the DYS fixed point
iteration variable while $\bu$ is the physical variable converging to critical
points. Thus one more advantage of such a fixed point iteration on manifolds is
the simplicity of using Anderson acceleration (AA), since AA can be easily
applied to the variable $\bz$, and one more projection onto the manifold
recovers the physical variable $\bu$.

\subsection{Contributions}
First, to our knowledge, this is the first time that DYS has been considered
for the discrete coupled GP and KS ground-state problems, with a convergence
proof and large-scale numerical verification. Classical convergence theory for
DYS~\cite{DY} does not apply to the nonconvex constraint $\mathcal M_h$. The
convergence analysis of DYS for nonconvex problems in~\cite{BZ} requires the
function in the first proximal step to have a Lipschitz continuous gradient. In
\eqref{eq:intro-dys}, however, the first proximal step is the projection onto
$\mathcal M_h$, and the corresponding indicator function is nonsmooth. As in our
previous work~\cite{GPE}, we establish convergence by considering a Lyapunov
function, which can be derived from an exact augmented
Lagrangian~\cite{DiPilloGrippo,NaAnitescuKolar}. In the DYS iteration, the
energy may not decrease, but for general $C^2$ discrete energies, for every initial guess on the
constraint set and every constant step size below the threshold
\eqref{eq:gammastar}, this Lyapunov function decreases in every iteration
and every accumulation point of the projected iterates is a critical point
(Theorem~\ref{thm:A}).

Second, for coupled GP we prove that, for a monotone discrete
Laplacian, for every nonnegative feasible initial guess and every constant
step size $0<\gamma\le\gamma_{\rm GS}$, with $\gamma_{\rm GS}>0$ given
explicitly in \eqref{eq:gp-positive-step}, the iterates converge to the unique
positive discrete ground state, and once they are close to it the convergence
is linear (Theorem~\ref{thm:ob-critical}(ii)). To our knowledge, this is
the first such result for a method that inverts only a fixed shifted Laplacian.
The assumptions on the model, nonnegative traps and a positive definite
interaction matrix, are those of the existing global
theory~\cite{AHPSoblique}.
Under these assumptions and a connected monotone discretization, the unique
positive ground state is the only componentwise nonnegative critical point
(Lemma~\ref{lem:ob-ground}), so nonnegativity selects the global minimizer.
We control the normalization factors on either side of one to
preserve positivity and identify the limiting ground state, following the
use of positivity in the scalar Sobolev flow~\cite{HP}.

Third, for discrete KS in the local density approximation we prove that,
for every orthonormal initial guess and every constant step size
$0<\gamma\le\gamma_{\rm KS}$, the whole sequence of orbitals converges to a
critical point (Theorem~\ref{thm:KS-linear-rate}(i)).
We prove descent and use the Kurdyka--\L{}ojasiewicz inequality to
bound the total length of the auxiliary iterates (Proposition~\ref{prop:conv}).
No spectral gap is required and the limit may be degenerate. For Dirac
exchange alone or with a regularized correlation term such as the PW92
correlation of Remark~\ref{rem:PW92}, the energy is not real analytic at zero
density, and we derive this inequality in Appendix~\ref{app:KL} by applying the
classical \L{}ojasiewicz gradient inequality to a real analytic lifting of the
energy.

Last but not least, we demonstrate the efficiency of the scheme for large
problems on GPUs in Section~\ref{sec:numerics}. We use a constant step size $\gamma$ tuned by a few trial runs. On a three-component GP problem with $4\times 10^8$ unknowns on one
GPU, the nonlinear PCG method is the fastest of the other solvers, and the
variant DYS~II of~\cite{GPE}, which also treats the separable traps
implicitly, matches it in wall-clock time when combined with Anderson
acceleration.
For KS, DYS with Anderson acceleration is as fast as the Riemannian
Newton method on a pentacene problem. On periodic water boxes, it reaches a
stationarity residual below $10^{-8}$ about $1.5$ times faster than RCG with $512$ and
$1024$ orbitals and about $1.7$ times faster with $4096$ orbitals on eight H200 GPUs.
The Python (JAX) code for all numerical experiments in this paper will be
available at \url{https://github.com/li4944/dys-gp-ks}.

\subsection{Organization of the paper}
As preliminaries, we first discuss the spatial discretization of the GP and
KS models and the assumptions for the main results in Section~\ref{sec:setting},
where both discrete problems are written in a unified formulation. The Lyapunov function and the
one-step descent estimate are given in Section~\ref{sec:scheme}. We present the
general convergence results in Section~\ref{sec:convergence}, and the main
convergence results for the coupled GP and KS models in
Section~\ref{sec:extensions}, with numerical experiments given in
Section~\ref{sec:numerics}. The derivation of the scheme can be found in
Appendix~\ref{app:dys-derivation}. Appendix~\ref{app:KL} proves the gradient
inequality \eqref{eq:LS} for both models. Concluding remarks are given in
Section~\ref{sec:conclusion}.

\section{The discrete problem and assumptions}\label{sec:setting}

In this section, we describe the spatial discretization of both models,
with a symmetric positive definite mass matrix and a
symmetric positive semidefinite stiffness matrix.
After the two discrete energies are given, both problems are written in
a unified formulation, so that a single analysis covers
them.
We first discretize the continuum energy \eqref{eq:intro-energy} and the
constraints \eqref{eq:intro-constraints} by the finite element method with
nodal basis functions $\phi_a(x)$ ($a=1,\ldots,N$) and a quadrature such that the
mass matrix is diagonal, following the notation in~\cite{GPE,CLLZ2}. Let $x_a$
be the nodes and let $w_a>0$ be the quadrature weight at $x_a$. Each
component or orbital $u_{j,h}(x)=\sum_{a=1}^N u_{j,a}\phi_a(x)$ is represented by
its nodal values $u_{j,a}=u_{j,h}(x_a)$, which form the column vector
$u_j=(u_{j,1},\ldots,u_{j,N})^T\in\K^N$, where $\K=\R$ or $\mathbb C$. We collect
these vectors in the matrix $U=[u_1,\ldots,u_p]\in\K^{N\times p}$.

Let $\langle\cdot,\cdot\rangle$ denote the quadrature approximation of the
$L^2$ inner product. The mass matrix $M$, the stiffness matrix $\mathsf S$, and
the discrete negative Laplacian $-\Delta_h$ are given by
\begin{equation}\label{eq:MS}
 M=\operatorname{diag}(w_a),\qquad
 \mathsf S_{ab}=\langle\nabla\phi_a,\nabla\phi_b\rangle,\qquad
 -\Delta_h=M^{-1}\mathsf S,
\end{equation}
with $M\succ0$ and
$\mathsf S=\mathsf S^T\succeq0$.
The discrete energy has the form
\begin{equation}\label{eq:discrete-general-energy}
 E_h(U)=\tfrac12\sum_{j=1}^p u_j^*\mathsf S u_j+F_h(U),
\end{equation}
where $F_h$ is the discrete counterpart of $F$. With the discrete $L^2$
inner product $(u_i,u_j)_h=u_i^*Mu_j$, the discrete counterparts of the
constraint sets \eqref{eq:intro-constraints} are
\begin{equation}\label{eq:discrete-constraints}
 \mathcal M_{{\rm GP},h}=\{U\in\K^{N\times p}:u_j^*Mu_j=N_j,\quad 1\le j\le p\},
 \qquad
 \mathcal M_{{\rm KS},h}=\{U\in\K^{N\times p}:U^*MU=I_p\}.
\end{equation}
The discretizations  \eqref{eq:MS} \eqref{eq:discrete-general-energy} \eqref{eq:discrete-constraints}  include
the $Q^1$ finite element method with Gauss--Lobatto quadrature on a uniform
rectangular mesh, which coincides with the classical second-order finite
difference scheme, and the $Q^k$ spectral element method~\cite{LiAppeloZhang}. For the plane-wave
discretization, the general quadrature form~\eqref{eq:KS} of the KS energy is
given in Section~\ref{sec:KS}. The analysis in Sections~\ref{sec:scheme}
and~\ref{sec:convergence} uses $M$ and $\mathsf S$ only through $M\succ0$ and
$\mathsf S=\mathsf S^T\succeq0$, which also hold for the plane-wave discretization.

\subsection{Gross--Pitaevskii}
With $V_{j,a}=V_j(x_a)$, the discrete energy is
\begin{equation}\label{eq:GP-energy}
 E_{{\rm GP},h}(U)
 =\tfrac12\sum_{j=1}^p u_j^*\mathsf S u_j
  +\tfrac12\sum_{a=1}^N\sum_{j=1}^p w_a V_{j,a}|u_{j,a}|^2
  +\tfrac14\sum_{a=1}^N\sum_{i,j=1}^p w_a\kappa_{ij}|u_{i,a}|^2|u_{j,a}|^2.
\end{equation}
The discrete ground state minimizes $E_{{\rm GP},h}$ over
$\mathcal M_{{\rm GP},h}$.
Under the assumptions on the coefficients and on the discrete Laplacian in
Lemma~\ref{lem:ob-ground}, it suffices to take
$\K=\R$ when computing a ground state (see the remark following the lemma).

\subsection{Kohn--Sham}
For $p\le N$ orbitals with common occupation $f>0$, set
$\rho_a=\sum_j|u_{j,a}|^2$ and $n_a=f\rho_a$ at each node.
The discrete electronic energy divided by $f$ is
\begin{equation}\label{eq:discrete-KS-energy}
 E_{{\rm KS},h}(U)
 =\tfrac12\sum_{j=1}^p u_j^*\mathsf S u_j
   +\sum_{a=1}^N w_a\Bigl(V_{{\rm loc},a}\rho_a
   +\tfrac f2\rho_a(A_h\rho)_a+\tfrac1f e_{\rm xc}(n_a)\Bigr)
   +\sum_{j=1}^p u_j^*B_{\rm nl}u_j.
\end{equation}
Here $V_{{\rm loc},a}$ is the local ionic pseudopotential at $x_a$,
$B_{\rm nl}=B_{\rm nl}^*$ is the nonlocal energy matrix, and $A_h$ maps
$\rho=(\rho_a)_a$ to the discrete Hartree potential, with $MA_h=A_h^TM$.
If the grid is periodic and $\ker\mathsf S=\operatorname{span}\{\mathbf1\}$,
the potential $v=A_h\rho$ solves
\[
 \mathsf Sv=4\pi M(\rho-\bar\rho\mathbf1),\qquad
 \mathbf1^TMv=0,\qquad
 \bar\rho=\frac{\mathbf1^TM\rho}{\mathbf1^TM\mathbf1}.
\]
Stationary KS orbitals are critical points of $E_{{\rm KS},h}$ on
$\mathcal M_{{\rm KS},h}$.

\subsection{A unified formulation}\label{sec:blocks}
We write the discrete GP and KS energies and constraints in a unified
formulation so that a single convergence proof for the Davis--Yin operator
splitting scheme in Section~\ref{sec:convergence} covers both models.
We partition the $p$ columns of $U$ into $m$ blocks $\bu_j\in\K^{N\times r_j}$
($\sum_{j=1}^m r_j=p$) with $1\le r_j\le N$ and prescribed column mass
$n_j\ge1$ in each block.
The space of the unknowns and the constraint set in the unified formulation are
\begin{equation}\label{eq:stiefel}
 H=\prod_{j=1}^m\K^{N\times r_j},\qquad
 \Mset=\{\bu=(\bu_j)_{j=1}^m\in H:\ \bu_j^*M\bu_j=n_jI_{r_j},
                         \quad j=1,\ldots,m\}.
\end{equation}
For KS, we have $m=1$ with $r_1=p$ and $n_1=1$. For GP, we have $m=p$
with $r_j=1$, and we normalize so that the smallest prescribed mass is
one. Namely, we define the rescaled column masses $n_j$ by
\begin{equation}\label{eq:scaling}
 N_*=\min_jN_j,\qquad n_j=N_j/N_*\ge1,
\end{equation}
and
let $E_h$, $F_h$, $M$, and $\mathsf S$ in the unified formulation denote the original functionals and matrices
divided by $N_*$.
This normalization scales the GP energy, discrete $L^2$ inner product, and prescribed masses
by the same positive factor, and therefore preserves the feasible set,
projection, gradients, and $\Delta_h$. The property $n_j\ge1$ is used in
the norm comparisons at the end of this section.

Since the energy is real valued,
we should view $H$ as a real vector space, regardless of $\K=\R$ or $\mathbb C$. For
$\bu,\bv\in H$, we define the discrete $L^2$ inner product, the bilinear form, and
the discrete $L^2$ norm by
\begin{equation}\label{eq:ip}
 \hp\bu\bv=\operatorname{Re}\sum_j\tr(\bu_j^*M\bv_j),\qquad
 a(\bu,\bv)=\operatorname{Re}\sum_j\tr(\bu_j^*\mathsf S\bv_j),\qquad
 \norm\bv_H=\hp\bv\bv^{1/2}.
\end{equation}
Under Assumption~\ref{as:C2} in
Section~\ref{sec:assumptions}, for
$\bu,\bv,\bw\in H$, we denote the first and second derivatives of $F_h$ by
\begin{equation}\label{eq:derivs}
 F_h'(\bu)[\bv]=\frac{d}{dt}F_h(\bu+t\bv)\Big|_{t=0},\qquad
 F_h''(\bu)[\bv,\bw]=\frac{\partial^2}{\partial s\,\partial t}
 F_h(\bu+s\bv+t\bw)\Big|_{s=t=0},
\end{equation}
where $s,t\in\R$, and similarly for $E_h$. Let
$\nabla F_h(\bu)\in H$ denote the gradient of $F_h$ with respect to $\hp\cdot\cdot$,
i.e., $\hp{\nabla F_h(\bu)}\bv=F_h'(\bu)[\bv]$ for all $\bv\in H$.
The energy and its gradient with respect to $\hp\cdot\cdot$ are
\begin{equation}\label{eq:energy}
 E_h(\bu)=\tfrac12a(\bu,\bu)+F_h(\bu),\qquad
 \nabla E_h(\bu)=-\Delta_h\bu+\nabla F_h(\bu).
\end{equation}

We call $\bu\in H$ feasible if $\bu\in\Mset$. For a feasible $\bu$,
differentiating the constraints in \eqref{eq:stiefel} gives the tangent space
of $\Mset$ at $\bu$,
\begin{equation}\label{eq:tangent}
 T_\bu\Mset=\{\bv\in H:\ \operatorname{sym}(\bu_j^*M\bv_j)=0,\quad
                   j=1,\ldots,m\},
 \qquad \operatorname{sym}(A)=\tfrac12(A+A^*).
\end{equation}
Its orthogonal complement with respect to the discrete $L^2$ inner product
$\hp\cdot\cdot$ is the normal space
\begin{equation}\label{eq:normal}
 N_\bu\Mset=\{\bu D\in H:\ D\in\mathcal H\},\qquad
 \mathcal H=\{D=\operatorname{diag}_jD_j:\ D_j^*=D_j\in\K^{r_j\times r_j}\},
\end{equation}
i.e., $\mathcal H$ is the space of block-diagonal matrices with self-adjoint
blocks, which are real symmetric when $\K=\R$ and Hermitian when $\K=\mathbb C$.
We denote the normal
and tangent components of $\nabla E_h(\bu)$ by $\bu\Lambda(\bu)$ and $g_h(\bu)$,
respectively, i.e., $\nabla E_h(\bu)=\bu\Lambda(\bu)+g_h(\bu)$ with
$\Lambda(\bu)\in\mathcal H$ and $g_h(\bu)\in T_\bu\Mset$. Requiring
$\nabla E_h(\bu)-\bu\Lambda(\bu)$ to be tangent gives
\begin{equation}\label{eq:explicit-multiplier}
 \Lambda_j(\bu)=n_j^{-1}\operatorname{sym}
       \big(\bu_j^*M[\nabla E_h(\bu)]_j\big),\qquad
 \Lambda(\bu)=\operatorname{diag}_j\Lambda_j(\bu),\qquad
 g_h(\bu)=\nabla E_h(\bu)-\bu\Lambda(\bu).
\end{equation}
For $\bv\in T_\bu\Mset$, we have $E_h'(\bu)[\bv]=\hp{g_h(\bu)}\bv$, so $\bu$ is
a constrained critical point, i.e., a critical point of $E_h$ on $\Mset$, if and
only if $g_h(\bu)=0$.

For convenience, for $\bu,\bv\in H$ we denote the normalized block Gram
matrix by
\begin{equation}\label{eq:gram}
 \gm\bu\bv=\operatorname{diag}_j(n_j^{-1}\bu_j^*M\bv_j),
\end{equation}
so that the block constraints \eqref{eq:stiefel} can be written as
$\gm\bu\bu=I$.
For any block-diagonal matrix $A=\operatorname{diag}_jA_j$ with
$A_j\in\K^{r_j\times r_j}$ and any $D,T\in\mathcal H$, we define the weighted
trace, inner product, and norm by
\begin{equation}\label{eq:weighted}
 \operatorname{tr}_nA=\sum_jn_j\tr A_j,\qquad
 \langle D,T\rangle_n=\operatorname{Re}\operatorname{tr}_n(D^*T),\qquad
 \norm D_n^2=\langle D,D\rangle_n=\sum_jn_j\tr(D_j^2).
\end{equation}
This inner product is used in the Lagrangian in
Section~\ref{sec:iteration} for the constraint residual $\gm\bu\bu-I$ and its
multiplier.
Let $\norm{\cdot}_\op$ denote
the spectral norm of a matrix, i.e., its largest singular value.
The weights $n_j$ cancel the normalization in the Gram matrix. Together with
$n_j\ge1$ and
$\norm{D_j}_\op^2\le\tr(D_j^2)$, this gives, for any $\bu,\bv\in H$ and any
$D\in\mathcal H$,
\begin{equation}\label{eq:normfacts}
 \operatorname{Re}\operatorname{tr}_n\gm\bu\bv=\hp\bu\bv,\qquad
 \norm{\bu D}_H=\norm D_n\ \text{ if }\bu\in\Mset,\qquad
 \norm D_\op=\max_j\norm{D_j}_\op\le\norm D_n.
\end{equation}
For every $\bv\in H$, $D_j^2\preceq\norm{D_j}_\op^2I_{r_j}$,
$\bv_j^*\mathsf S\bv_j\succeq0$, and \eqref{eq:normfacts} give
\begin{equation}\label{eq:aDbound}
 a(\bv D,\bv D)=\sum_j\tr\bigl(D_j^2(\bv_j^*\mathsf S\bv_j)\bigr)
 \le\sum_j\norm{D_j}_\op^2\tr(\bv_j^*\mathsf S\bv_j)
 \le\norm D_\op^2a(\bv,\bv)\le\norm D_n^2a(\bv,\bv).
\end{equation}

\subsection{Assumptions}\label{sec:assumptions}
All assumptions below are made on a given fixed mesh.
\begin{enumerate}[label=(A\arabic*)]
\item\label{as:C2} $F_h\in C^2(H;\R)$.
\item\label{as:monotone} $-\Delta_h$ is a monotone discrete Laplacian in the
sense that $\mathsf S_{ab}\le0$ for $a\ne b$, and the graph with edges where
$\mathsf S_{ab}<0$ is connected.
\end{enumerate}
The results in Section~\ref{sec:scheme} and Theorem~\ref{thm:A} use only
\ref{as:C2}. The derivative bounds
\eqref{eq:kato}--\eqref{eq:gradbound} follow from \ref{as:C2} by compactness and
are not further assumptions. The whole-sequence convergence in
Proposition~\ref{prop:conv} additionally uses the inequality \eqref{eq:LS} at an
accumulation point, which is proven in Appendix~\ref{app:KL} at every constrained
critical point of the GP and KS energies in Section~\ref{sec:extensions}. The local linear rate in Theorem~\ref{thm:rate} requires the
Hessian of $E_h$ on $\Mset$ to be nondegenerate at the limit transversally to the
manifold of critical points, which is a condition on the limit rather than on
the model.

The coupled GP energy is a polynomial, so \ref{as:C2} holds.
Theorem~\ref{thm:ob-critical} further assumes real
coefficients, $V_{j,a}\ge0$, and a positive definite interaction matrix
$\mathsf B=(\kappa_{ij})$, and its convergence to the positive ground state
requires in addition \ref{as:monotone}. Assumption \ref{as:monotone} holds for the
second-order finite difference scheme, and for the $P^1$ finite element method on
a simplicial mesh with a mild angle condition~\cite{CLLZ2} if the graph in
\ref{as:monotone} is connected. For KS,
\ref{as:C2} holds for Dirac exchange with or without a regularized correlation
term such as the PW92 correlation, including at zero density, see
Section~\ref{sec:KS}.

\section{A Lyapunov function and one-step descent}\label{sec:scheme}
We say
that $\bz\in H$ has full block rank if every block $\bz_j$ has full column
rank. As derived in Appendix~\ref{app:dys-derivation}, for a fixed step size
$\gamma>0$ and $\bz^k$ of full block rank, applying Davis--Yin splitting
(DYS)~\cite{DY} to minimizing \eqref{eq:energy} under manifold constraints
\eqref{eq:stiefel} gives the scheme \eqref{eq:intro-dys}. For simplicity, we drop the superscript $k$, and use
superscript $+$ to denote the next iterate, i.e., the three steps of
\eqref{eq:intro-dys} are now denoted as
\begin{equation}\label{eq:algorithm}
 \bu=P(\bz),\qquad
 \bx=(I-\gamma\Delta_h)^{-1}[2\bu-\bz-\gamma\nabla F_h(\bu)],\qquad
 \bz^+=\bz+\bx-\bu.
\end{equation}

\subsection{A Lyapunov function for Davis--Yin splitting}\label{sec:iteration}
To analyze fixed points, we use
the polar decomposition $\bz=P(\bz)P_Z$, with polar factor $P(\bz)\in\Mset$ and positive definite
factor $P_Z$ given by
\begin{equation}\label{eq:polar}
 P(\bz)_j=\sqrt{n_j}\,\bz_j(\bz_j^*M\bz_j)^{-1/2},\qquad
 P_Z=\operatorname{diag}_j\left[(n_j^{-1}\bz_j^*M\bz_j)^{1/2}\right].
\end{equation}
At $\bz=\bu\in\Mset$, let a dot denote differentiation in the direction
$\nabla E_h(\bu)$. Since $P_Z=I$ at this point, differentiating
$P_Z^2=\gm\bz\bz$ gives $2\dot P_Z=\gm\bu{\nabla E_h(\bu)}
+\gm{\nabla E_h(\bu)}\bu=2\Lambda(\bu)$ by \eqref{eq:explicit-multiplier}.
Differentiating $\bz=P(\bz)P_Z$ then gives
$\dot P=\nabla E_h(\bu)-\bu\dot P_Z=g_h(\bu)$.
At a fixed point of the DYS scheme \eqref{eq:algorithm}, $\bx=\bu$, so
$\bz=\bu-\gamma\nabla E_h(\bu)$. Substituting $\bz=\bu P_Z$ gives
$\nabla E_h(\bu)=\bu(I-P_Z)/\gamma$. Since $(I-P_Z)/\gamma\in\mathcal H$,
the gradient $\nabla E_h(\bu)$ is in the normal space \eqref{eq:normal}.
Comparing with the decomposition \eqref{eq:explicit-multiplier} gives $g_h(\bu)=0$ and
$\Lambda(\bu)=(I-P_Z)/\gamma$ at a fixed point. For a general $\bz$ of full
block rank, we define
the splitting multiplier and its residual by
\begin{equation}\label{eq:residual}
 \widehat\Lambda(\bz)=\frac{I-P_Z}{\gamma},\qquad
 R_\gamma(\bz)=\gamma\big(\Lambda(\bu)-\widehat\Lambda(\bz)\big)
                =P_Z-I+\gamma\Lambda(\bu).
\end{equation}
The residual $R_\gamma(\bz)$ is $\gamma$ times the difference between the
multiplier $\Lambda(\bu)$ of the projected iterate and the splitting multiplier
$\widehat\Lambda(\bz)$, and $R_\gamma(\bz)=0$ is equivalent
to $P_Z=I-\gamma\Lambda(\bu)$, which is the positive definite factor at a fixed point.
The fixed-point condition is equivalent to $g_h(\bu)=0$ and
$R_\gamma(\bz)=0$ (see \eqref{eq:step-primal}). A constrained critical
point $\bar\bu$ gives the fixed point
$\bar\bz=\bar\bu(I-\gamma\Lambda(\bar\bu))$ when $I-\gamma\Lambda(\bar\bu)$ is
positive definite.

Following our previous work on the DYS scheme for the single-component GP
problem with a sphere constraint in~\cite{GPE}, we define a Lyapunov function by
\begin{equation}\label{eq:lyap}
 \Ly_\gamma(\bz)=E_h(\bu)+\gamma^{-1}\norm{R_\gamma(\bz)}_n^2.
\end{equation}

The energy $E_h(\bu^k)$ of the projected iterates may not decrease
in \eqref{eq:intro-dys}, but we will prove that $\Ly_\gamma(\bz^k)$ decreases.
Next, we will discuss how this Lyapunov function can also be derived from or
written as an exact augmented Lagrangian.
For the constraint
$\gm\bu\bu=I$ with multiplier $Y\in\mathcal H$, where $\mathcal H$ is defined in
\eqref{eq:normal}, the ordinary Lagrangian is
\[
 L(\bu,Y)=E_h(\bu)-\tfrac12\langle Y,\gm\bu\bu-I\rangle_n.
\]
Stationarity in $Y$ gives feasibility, and stationarity in $\bu$ gives
the multiplier equation,
\[
 \gm\bu\bu=I,\qquad \nabla E_h(\bu)-\bu Y=0,
\]
which are the constrained critical-point equations for $E_h$.
At a stationary point $(\bu,Y)$, $Y=\Lambda(\bu)$ by \eqref{eq:explicit-multiplier}.
More generally, since $\bu D$ lies in the normal space \eqref{eq:normal}, the
decomposition \eqref{eq:explicit-multiplier} gives
\begin{equation}\label{eq:lagrange}
 E_h'(\bu)[\bu D]=\hp{\nabla E_h(\bu)}{\bu D}=\langle\Lambda(\bu),D\rangle_n
 \qquad(\bu\in\Mset,\ D\in\mathcal H).
\end{equation}

The standard quadratic augmented Lagrangian penalizes constraint violations
by adding a term that depends only on the normalized residual,
\[
 L_\mu(\bu,Y)=L(\bu,Y)+\tfrac\mu8\norm{\gm\bu\bu-I}_n^2,
 \qquad \mu>0.
\]
For fixed $Y$, $L_\mu(\cdot,Y)$ can have infeasible stationary points.
Stationarity in both variables still gives the constrained critical-point
equations because stationarity in $Y$ enforces feasibility, where the
penalty gradient vanishes. For any feasible $\bu$, the constraint residual is zero, so
$L_\mu(\bu,Y)=L(\bu,Y)=E_h(\bu)$ for every $Y$.

To penalize multiplier error even at feasible points, we use the differentiable
exact augmented Lagrangian introduced for equality constraints in~\cite{DiPilloGrippo}. In the form of
\cite[Eq.~(3)]{NaAnitescuKolar}, the added penalty uses the Jacobian of
$\tfrac12(\gm\bu\bu-I)$ applied to the stationarity residual
$\nabla E_h(\bu)-\bu Y$. The resulting function is
\begin{equation}\label{eq:exact-al}
 L_{\mu,\eta}(\bu,Y)
   =L_\mu(\bu,Y)+\tfrac\eta2\norm{\operatorname{sym}
       \big(\gm\bu{\nabla E_h(\bu)-\bu Y}\big)}_n^2,
       \qquad \eta>0.
\end{equation}
At a feasible $\bu$, \eqref{eq:explicit-multiplier} gives
\[
 \operatorname{sym}\big(\gm\bu{\nabla E_h(\bu)-\bu Y}\big)
   =\Lambda(\bu)-Y.
\]
Thus the added term measures multiplier error on the constraint set
and supplies positive curvature in the multiplier directions.
The function $L_{\mu,\eta}$ is called ``exact'' because, for suitable
finite penalty parameters, a constrained minimizer and its multiplier are
recovered by minimizing $L_{\mu,\eta}$ locally and jointly in $\bu$ and
$Y$, under regularity and second-order conditions.

For $\bu=P(\bz)$, we have $\gm\bu\bu=I$, so the constraint terms
in \eqref{eq:exact-al} vanish. Taking
$Y=\widehat\Lambda(\bz)$ and $\eta=2\gamma$ yields
\begin{equation}\label{eq:lyap-exact-al}
 L_{\mu,2\gamma}\big(P(\bz),\widehat\Lambda(\bz)\big)
   =E_h(\bu)+\gamma\norm{\Lambda(\bu)-\widehat\Lambda(\bz)}_n^2
   =E_h(\bu)+\gamma^{-1}\norm{R_\gamma(\bz)}_n^2
   =\Ly_\gamma(\bz).
\end{equation}
Thus the second term in the Lyapunov function \eqref{eq:lyap} is the
multiplier penalty of the exact augmented Lagrangian. The decrease of
$\Ly_\gamma$ along the DYS iterates is proved in Section~\ref{sec:descent}.

\subsection{Regularity and the step-size threshold}\label{sec:selection}
Given $\bu^0\in\Mset$ and $E_0>E_h(\bu^0)$, we define
\begin{equation}\label{eq:c1B}
 c_1=2(E_0-F_{\min})\ \text{ with }\ F_{\min}\le\min_{\Mset}F_h,\qquad
 \mathcal B=\{\zeta\in H:\ \norm\zeta_H^2\le r_n,\
                     a(\zeta,\zeta)\le2c_1\},
\end{equation}
where $r_n=\sum_jn_jr_j$. By \eqref{eq:stiefel}, every $\bu\in\Mset$ satisfies
$\norm\bu_H^2=\sum_j\tr(\bu_j^*M\bu_j)=r_n$.
The enlarged bound $a(\zeta,\zeta)\le2c_1$ allows us to estimate the new iterate
before establishing descent. On the fixed discretization, $\mathcal B$
is compact because it is closed and bounded. By \ref{as:C2}, $F_h'$ and
$F_h''$ are continuous, so
\[
 K_1=\max_{\zeta\in\mathcal B}\norm{F_h'(\zeta)},\qquad
 K_2=\max_{\zeta\in\mathcal B}\norm{F_h''(\zeta)}
\]
are finite, where $\norm{F_h'(\zeta)}$ and $\norm{F_h''(\zeta)}$ denote the
operator norms induced by the discrete $L^2$ norm, i.e., the smallest constants
such that $|F_h'(\zeta)[\bv]|\le\norm{F_h'(\zeta)}\norm\bv_H$ and
$|F_h''(\zeta)[\bv,\bw]|\le\norm{F_h''(\zeta)}\norm\bv_H\norm\bw_H$ for all
$\bv,\bw\in H$. Taking $\bw=\bv$ and $\bw=\bu D$ with feasible $\bu$, and using
$\norm{\bu D}_H=\norm D_n$, we obtain
\begin{align}
 |F_h''(\zeta)[\bv,\bv]|&\le C_{F''}\norm\bv_H^2,\label{eq:kato}\\
 |F_h''(\zeta)[\bv,\bu D]|&\le L_{F'}\norm\bv_H\norm D_n,\label{eq:secant}\\
 |F_h'(\bu)[\bv]|&\le c_2\norm\bv_H,\label{eq:gradbound}
\end{align}
uniformly over $\zeta\in\mathcal B$, $\bv\in H$, $\bu\in\mathcal B\cap\Mset$,
and $D\in\mathcal H$, with $C_{F''}=\max\{1,K_2\}$, $L_{F'}=K_2$, and $c_2=K_1$.
The analysis below uses the derivatives of $F_h$ only through
\eqref{eq:kato}--\eqref{eq:gradbound}, so these constants can be replaced by any
larger ones, such as the explicit values for GP in Section~\ref{sec:oblique}.

\begin{lemma}[Consequences of the energy bound]\label{lem:energy-derivative-bounds}
For any $\bu\in\Mset$ satisfying $E_h(\bu)\le E_0$, we have
\[
 a(\bu,\bu)\le c_1,\qquad \norm{\Lambda(\bu)}_n\le c_1+c_2,
\]
where $\Lambda(\bu)$ is as defined in \eqref{eq:explicit-multiplier},
$c_1$ is as defined in \eqref{eq:c1B}, and $c_2$ is the constant in
\eqref{eq:gradbound}.
For any $\bu\in\Mset$ satisfying $a(\bu,\bu)\le2c_1$, we also have
$\norm{\Lambda(\bu)}_n\le2c_1+c_2$.
The set $\mathcal B$ as defined in \eqref{eq:c1B} is convex, and
every $\bu\in\Mset$ satisfying $a(\bu,\bu)\le2c_1$ is in $\mathcal B$.
\end{lemma}
\begin{proof}
The bound on $a(\bu,\bu)$ follows from \eqref{eq:energy} and the definition of $c_1$
in \eqref{eq:c1B}, since
$\tfrac12a(\bu,\bu)=E_h(\bu)-F_h(\bu)\le E_0-F_{\min}$.
Both multiplier bounds follow from $\norm{\Lambda(\bu)}_n\le a(\bu,\bu)+c_2$
for any $\bu\in\Mset$ satisfying $a(\bu,\bu)\le2c_1$, since $a(\bu,\bu)\le c_1$ when
$E_h(\bu)\le E_0$. For such $\bu$, we have $\bu\in\mathcal B$ since
$\norm\bu_H^2=r_n$, so \eqref{eq:gradbound} applies at $\bu$. For any
$D\in\mathcal H$, the identity \eqref{eq:lagrange} for $\Lambda(\bu)$ as defined in
\eqref{eq:explicit-multiplier} and the energy \eqref{eq:energy} give
\[
 \langle\Lambda(\bu),D\rangle_n=E_h'(\bu)[\bu D]=a(\bu,\bu D)+F_h'(\bu)[\bu D].
\]
Since $\mathsf S\succeq0$, the Cauchy--Schwarz inequality for
$a(\cdot,\cdot)$ and \eqref{eq:aDbound} give
\[
 |a(\bu,\bu D)|\le a(\bu,\bu)^{1/2}a(\bu D,\bu D)^{1/2}\le a(\bu,\bu)\norm D_n.
\]
By \eqref{eq:gradbound} and $\norm{\bu D}_H=\norm D_n$ in \eqref{eq:normfacts}, we
also have $|F_h'(\bu)[\bu D]|\le c_2\norm D_n$. Thus
$|\langle\Lambda(\bu),D\rangle_n|\le(a(\bu,\bu)+c_2)\norm D_n$, and taking
$D=\Lambda(\bu)$ proves $\norm{\Lambda(\bu)}_n\le a(\bu,\bu)+c_2$.
The set $\mathcal B$ is convex since it is an intersection of sublevel sets of
the convex quadratic forms $\norm\zeta_H^2$ and $a(\zeta,\zeta)$. By \eqref{eq:stiefel},
every $\bu\in\Mset$ satisfies $\norm\bu_H^2=\sum_j\tr(\bu_j^*M\bu_j)=r_n$, so every
$\bu\in\Mset$ satisfying $a(\bu,\bu)\le2c_1$ is in $\mathcal B$.
\end{proof}

\emph{Step-size choice and initialization.}
With $c_1$ as defined in \eqref{eq:c1B} and the constants $C_{F''}$,
$L_{F'}$, $c_2$ in \eqref{eq:kato}--\eqref{eq:gradbound}, we define
\begin{equation}\label{eq:cR}
 c_R=\max\{c_1+2c_2,L_{F'},4c_1\},\qquad
 \gamma_*:=\min\left\{1,\frac9{1600c_1},
                  \frac3{50c_R},\frac5{4C_{F''}}\right\}.
\end{equation}
For the initialization
$\bz^0=\bu^0$, for proving convergence, the sufficient step-size condition is
\begin{equation}\label{eq:gammastar}
 0<\gamma\le\min\left\{\gamma_*,
       \frac{E_0-E_h(\bu^0)}{\norm{\Lambda(\bu^0)}_n^2}\right\},
\end{equation}
where the quotient is interpreted as $+\infty$ if $\Lambda(\bu^0)=0$.
For $\gamma>0$, the condition $\gamma\le\gamma_*$ is equivalent to
\begin{equation}\label{eq:C1C4}
 \text{(C1)}\ \gamma\le1,\qquad
 \text{(C2)}\ \gamma c_1\le\tfrac9{1600},\qquad
 \text{(C3)}\ \gamma c_R\le\tfrac3{50},\qquad
 \text{(C4)}\ \gamma C_{F''}\le\tfrac54 .
\end{equation}
Since $P_{Z^0}=I$, \eqref{eq:residual}, \eqref{eq:lyap}, \eqref{eq:gammastar}, and
Lemma~\ref{lem:energy-derivative-bounds} give
\begin{equation}\label{eq:admissible0}
 \Ly_\gamma(\bz^0)=E_h(\bu^0)+\gamma\norm{\Lambda(\bu^0)}_n^2\le E_0,\qquad
 \norm{R_\gamma(\bz^0)}_n=\gamma\norm{\Lambda(\bu^0)}_n\le c_R\gamma.
\end{equation}

\subsection{One-step descent}\label{sec:descent}
With the residual $R_\gamma$ in \eqref{eq:residual}, the Lyapunov function
$\Ly_\gamma$ in \eqref{eq:lyap}, and $c_R$ as defined in \eqref{eq:cR}, we define
the admissible set by
\begin{equation}\label{eq:omega}
 \mathcal A_\gamma=\{\bz\in H\text{ of full block rank}:\
          \Ly_\gamma(\bz)\le E_0,\ \norm{R_\gamma(\bz)}_n\le c_R\gamma\},
\end{equation}
where $E_0$ is an arbitrary number greater than $E_h(\bu^0)$, the same one used to
define $c_1$ in \eqref{eq:c1B}, and we call $\bz$ admissible if $\bz\in\mathcal A_\gamma$.
We show that a single DYS iteration from an admissible input satisfies
a Lyapunov descent estimate and produces an admissible output.
Section~\ref{sec:convergence} applies this result by induction to
obtain descent at every iteration.

We define the energy norm and the step-size-dependent norm by
\begin{equation}\label{eq:metric}
 \norm\bv_{\Vs}^2=\norm\bv_H^2+a(\bv,\bv),\qquad
 \norm\bv_\gamma^2=\norm\bv_H^2+\gamma a(\bv,\bv).
\end{equation}
The corresponding dual norms on $H^*$ are denoted by
$\norm{\cdot}_{\Vs^*}$ and $\norm{\cdot}_X$, respectively. The projected
gradient $g_h(\bu)$ in \eqref{eq:explicit-multiplier} is identified with the functional $g(\bu)\in H^*$ defined by
\begin{equation}\label{eq:gfun}
 g(\bu)[\bv]=\hp{g_h(\bu)}\bv,\qquad \bv\in H,
\end{equation}
which agrees with $E_h'(\bu)$ on tangent
directions and vanishes on normal directions. Since
$\norm\bv_\gamma^2=\hp\bv{(I-\gamma\Delta_h)\bv}$ and
$\norm\bv_{\Vs}^2=\hp\bv{(I-\Delta_h)\bv}$, we have
\begin{equation}\label{eq:dualnorms}
 \norm{g(\bu)}_X=\hp{g_h(\bu)}{(I-\gamma\Delta_h)^{-1}g_h(\bu)}^{1/2},\qquad
 \norm{g(\bu)}_{\Vs^*}=\hp{g_h(\bu)}{(I-\Delta_h)^{-1}g_h(\bu)}^{1/2}.
\end{equation}

The following identity separates the normal and tangent residuals of one
iteration, and it is an extension of the same result for the single-component GP
problem~\cite[Lemma~4.1, Eq.~(4.4)]{GPE}.

\begin{lemma}[Splitting identity]\label{lem:step-identity}
For an input $\bz$ of full block rank and $\gamma>0$, with $\bu=P(\bz)$,
\begin{equation}\label{eq:step-primal}
 (I-\gamma\Delta_h)(\bz^+-\bz)
       =-\bu R_\gamma(\bz)-\gamma g_h(\bu).
\end{equation}
\end{lemma}
\begin{proof}
From \eqref{eq:algorithm}, the left-hand side is
$\bu-\bz-\gamma\nabla E_h(\bu)$. Substituting $\bz=\bu P_Z$ and
$\nabla E_h(\bu)=\bu\Lambda(\bu)+g_h(\bu)$ from \eqref{eq:explicit-multiplier}
gives $-\bu(P_Z-I+\gamma\Lambda(\bu))-\gamma g_h(\bu)$, which is the right-hand side
by \eqref{eq:residual}.
\end{proof}

Let $J,K:H\to H^*$ be the operators associated with $\hp\cdot\cdot$ and
$a(\cdot,\cdot)$, i.e.,
\begin{equation}\label{eq:JK}
 (J\bv)[\bw]=\hp\bv\bw,\qquad (K\bv)[\bw]=a(\bv,\bw),\qquad \bv,\bw\in H,
\end{equation}
so that $K=-J\Delta_h$ and, by \eqref{eq:gfun}, $g(\bu)=Jg_h(\bu)$. Applying $J$ to
\eqref{eq:step-primal} gives the dual form
\begin{equation}\label{eq:step}
 (J+\gamma K)(\bz^+-\bz)=-J(\bu R_\gamma(\bz))-\gamma g(\bu).
\end{equation}

\begin{lemma}[Norm estimates]\label{lem:step-metric-bounds}
For $0<\gamma\le1$, the norms in \eqref{eq:metric} satisfy
\begin{equation}\label{eq:metricfacts}
 \begin{gathered}
 \sqrt\gamma\norm\bv_{\Vs}\le\norm\bv_\gamma\le\norm\bv_{\Vs},\qquad
 \norm{(J+\gamma K)\bv}_X=\norm\bv_\gamma,\\
 \norm{J\bv}_X\le\norm\bv_H,\qquad
 \norm{K\bv}_X\le\gamma^{-1/2}a(\bv,\bv)^{1/2}.
 \end{gathered}
\end{equation}
\end{lemma}
\begin{proof}
The norm comparisons use $\gamma\le1$ from (C1).
For any $\bv,\bw\in H$, \eqref{eq:JK} gives
$((J+\gamma K)\bv)[\bw]=\hp\bv\bw+\gamma a(\bv,\bw)$, which is the inner product
inducing $\norm\cdot_\gamma$ in \eqref{eq:metric}. The Cauchy--Schwarz inequality for
this inner product gives $|((J+\gamma K)\bv)[\bw]|\le\norm\bv_\gamma\norm\bw_\gamma$,
with equality at $\bw=\bv$, so $\norm{(J+\gamma K)\bv}_X=\norm\bv_\gamma$ since
$\norm\cdot_X$ is the dual norm of $\norm\cdot_\gamma$. The Cauchy--Schwarz
inequalities for $\hp\cdot\cdot$ and $a(\cdot,\cdot)$ give
\[
 |(J\bv)[\bw]|\le\norm\bv_H\norm\bw_H\le\norm\bv_H\norm\bw_\gamma,\qquad
 |(K\bv)[\bw]|\le a(\bv,\bv)^{1/2}a(\bw,\bw)^{1/2}
 \le\gamma^{-1/2}a(\bv,\bv)^{1/2}\norm\bw_\gamma,
\]
since $\norm\bw_H\le\norm\bw_\gamma$ and $\gamma a(\bw,\bw)\le\norm\bw_\gamma^2$.
Taking the supremum over $\norm\bw_\gamma=1$ gives the last two bounds.
\end{proof}

\begin{proposition}[One-step descent and preservation of admissibility]\label{prop:one-step}
Assume \ref{as:C2}. For any $0<\gamma\le\gamma_*$ with
$\gamma_*$ as defined in \eqref{eq:cR} and
any $\bz\in\mathcal A_\gamma$ as defined in \eqref{eq:omega}, the output $\bz^+$ of \eqref{eq:algorithm} belongs to $\mathcal A_\gamma$, and with
$\bu=P(\bz)$ and $\bu^+=P(\bz^+)$, the Lyapunov decrease satisfies
\begin{equation}\label{eq:descent}
 \gamma\bigl(\Ly_\gamma(\bz)-\Ly_\gamma(\bz^+)\bigr)
 \ge \tfrac15\norm{\bu^+-\bu}_\gamma^2
                +\tfrac12\norm{R_\gamma(\bz)}_n^2.
\end{equation}
The step and projected gradient satisfy
\begin{equation}\label{eq:one-step-bounds}
 \norm{\bz^+-\bz}_\gamma^2
 \le5\big(\norm{\bu^+-\bu}_\gamma^2+\norm{R_\gamma(\bz)}_n^2\big),\qquad
 \gamma\norm{g(\bu)}_X
 \le(1+\sqrt5)\big(\norm{\bu^+-\bu}_\gamma^2
                           +\norm{R_\gamma(\bz)}_n^2\big)^{1/2}.
\end{equation}
\end{proposition}

\subsection{Proof of Proposition~\ref{prop:one-step}}\label{sec:one-step-proof}
We first derive block identities which separate the energy and residual
contributions to the Lyapunov decrease (Lemmas~\ref{lem:block-multiplier-bounds}
and~\ref{lem:energy-residual-identities}), and then show that the output has
full block rank by bounds from the admissible input (Lemma~\ref{lem:polar}).
The derivative bounds \eqref{eq:kato} and \eqref{eq:secant} on $F_h$ hold
on the set $\mathcal B$ as defined in \eqref{eq:c1B}, whereas the new
projected iterate $\bu^+$ is known to lie in $\mathcal B$ only after the
descent has bounded its energy by $E_0$.
We therefore first prove the descent and the residual bound under the
additional condition $a(\bu^+,\bu^+)\le2c_1$, and then show by a continuation
argument in the step size that this condition always holds. Readers
primarily interested in the global convergence theorems and applications to GP
and KS may skip directly to Section~\ref{sec:convergence}.

\subsubsection*{Block identities}
The Gram matrix with respect to $a(\cdot,\cdot)$ is
\begin{equation}\label{eq:gma}
 \gma\bu\bv=\operatorname{diag}_j(n_j^{-1}\bu_j^*\mathsf S\bv_j),
 \qquad
 \operatorname{Re}\operatorname{tr}_n\gma\bu\bv=a(\bu,\bv).
\end{equation}
As for $\gm\bu\bv$, the weights $n_j$ in the trace cancel the
factors $n_j^{-1}$.

\begin{lemma}[Block identities]\label{lem:block-multiplier-bounds}
For any $\bu,\bu^+\in\Mset$, $D\in\mathcal H$, $\bv\in H$, and
$\gamma\ge0$, we have, with $d=\bu^+-\bu$,
\begin{equation}\label{eq:column}
 \begin{gathered}
 \norm{\bv D}_H\le\norm D_\op\norm\bv_H,\qquad
 a(\bv D,\bv D)\le\norm D_\op^2a(\bv,\bv),\qquad
 \norm{\bv D}_\gamma\le\norm D_\op\norm\bv_\gamma,\\
 \norm{\bu D}_H=\norm D_n,\qquad
 a(\bu D,\bu D)\le a(\bu,\bu)\norm D_n^2,\\
 \gm\bu d+\gm d\bu=-\gm dd,\qquad
 \hp{\bu D}d=-\tfrac12\operatorname{tr}_n(D\gm dd)=-\tfrac12\hp{dD}d.
 \end{gathered}
\end{equation}
\end{lemma}
\begin{proof}
Using $D_j^2\preceq\norm{D_j}_\op^2I_{r_j}$ against $\bv_j^*M\bv_j\succeq0$
and $\bv_j^*\mathsf S\bv_j\succeq0$ gives the first two bounds and hence the
third. The next two are in \eqref{eq:normfacts} and
\eqref{eq:aDbound}.
Expanding the constraints at $\bu+d$ gives the Gram identity, and taking its
weighted trace against $D=D^*$ gives the final identity.
\end{proof}

\subsubsection*{Energy and residual identities}
The following identities extend the corresponding scalar GP formulas
in~\cite[Lemma~4.2, Eqs.~(4.9)--(4.10)]{GPE} to the block constraints.

\begin{lemma}[Energy and residual identities]\label{lem:energy-residual-identities}
For a step with full block rank at both endpoints, write
$d=\bu^+-\bu$ and $P^+=P_{Z^+}$. Let
\begin{equation}\label{eq:TF}
 T_F(\bu,d)=F_h(\bu^+)-F_h(\bu)-F_h'(\bu)[d].
\end{equation}
Then
\begin{equation}\label{eq:energyid}
 \gamma(E_h(\bu)-E_h(\bu^+))
 =\tfrac12\hp{d(I+P^+)}d+\gamma a\big(d(P^+-\tfrac12I),d\big)
 +\gamma a\bigl(\bu(P^+-P_Z),d\bigr)-\gamma T_F(\bu,d).
\end{equation}
For every $D\in\mathcal H$, the residual satisfies
\begin{equation}\label{eq:residualid}
 \langle R_\gamma(\bz^+),D\rangle_n
 =-\tfrac12\hp{dD}d+\gamma a\bigl(d(I-P^+)-\bu(P^+-P_Z),\bu^+D\bigr)
      +\gamma(F_h'(\bu^+)-F_h'(\bu))[\bu^+D].
\end{equation}
\end{lemma}
\begin{proof}
\emph{Energy identity.}
The expansion of \eqref{eq:energy} at $\bu$ gives
\[
 E_h(\bu^+)-E_h(\bu)=E_h'(\bu)[d]+\tfrac12a(d,d)+T_F(\bu,d).
\]
To evaluate $E_h'(\bu)[d]$, recall the splitting equation \eqref{eq:step-primal},
\[
 (I-\gamma\Delta_h)(\bz^+-\bz)
       =-\bu R_\gamma(\bz)-\gamma g_h(\bu).
\]
By \eqref{eq:residual} and \eqref{eq:explicit-multiplier}, the right-hand
side is $\bu-\bz-\gamma\nabla E_h(\bu)$. Apply $w\mapsto\hp wd$ to each
side and move $\hp{\bu-\bz}d$ to the left to obtain
\[
 -\gamma E_h'(\bu)[d]=\hp{\bz^+-\bu}d+\gamma a(\bz^+-\bz,d).
\]
The polar factorizations give $\bz^+-\bu=dP^++\bu(P^+-I)$ and
$\bz^+-\bz=dP^++\bu(P^+-P_Z)$. The last identity in \eqref{eq:column}
with $D=P^+-I$ gives the mass term
\[
 \hp{\bz^+-\bu}d=\hp{dP^+}d-\tfrac12\hp{d(P^+-I)}d
                =\tfrac12\hp{d(I+P^+)}d.
\]
For the kinetic terms, we have
\[
 \gamma a(\bz^+-\bz,d)-\tfrac{\gamma}{2}a(d,d)
 =\gamma a\bigl(d(P^+-\tfrac12 I),d\bigr)
  +\gamma a\bigl(\bu(P^+-P_Z),d\bigr),
\]
which gives \eqref{eq:energyid} together with the mass term and Taylor remainder.

\emph{Residual identity.}
Since $\bz^+-\bu^+=\bu^+(P^+-I)$, the feasibility of $\bu^+$ gives
$\langle P^+-I,D\rangle_n=\hp{\bz^+-\bu^+}{\bu^+D}$. The residual
definition \eqref{eq:residual} and multiplier identity \eqref{eq:lagrange}
then yield
\[
 \langle R_\gamma(\bz^+),D\rangle_n
 =\hp{\bz^+-\bu^+}{\bu^+D}+\gamma E_h'(\bu^+)[\bu^+D].
\]
Combining the two updates for $\bx$ and $\bz^+$ in \eqref{eq:algorithm}
gives $\bz^+=\bu+\gamma\Delta_h\bx-\gamma\nabla F_h(\bu)$. Substituting
this expression and expanding $E_h'(\bu^+)$ gives
\[
 \begin{aligned}
 \langle R_\gamma(\bz^+),D\rangle_n
 &=-\hp d{\bu^+D}-\gamma a(\bx,\bu^+D)
     -\gamma F_h'(\bu)[\bu^+D]+\gamma E_h'(\bu^+)[\bu^+D]\\
 &=-\hp d{\bu^+D}+\gamma a(\bu^+-\bx,\bu^+D)
     +\gamma(F_h'(\bu^+)-F_h'(\bu))[\bu^+D].
 \end{aligned}
\]
By \eqref{eq:column}, $\hp d{\bu^+D}=\hp{\bu D}d+\hp{dD}d
=\tfrac12\hp{dD}d$. The update $\bx-\bu=\bz^+-\bz$ gives
\[
 \bu^+-\bx=d-(\bz^+-\bz)=d(I-P^+)-\bu(P^+-P_Z).
\]
These two substitutions give \eqref{eq:residualid}.
\end{proof}

\subsubsection*{Full rank and bounds from the input}
Let $\bz=\bu P_Z\in\mathcal A_\gamma$ and $0<\gamma\le\gamma_*$.
Since $E_h(\bu)\le\Ly_\gamma(\bz)\le E_0$,
Lemma~\ref{lem:energy-derivative-bounds} gives $a(\bu,\bu)\le c_1$ and
$\norm{\Lambda(\bu)}_n\le c_1+c_2$. Set
\begin{equation}\label{eq:smallness}
 \alpha=\sqrt{\gamma c_1},\qquad \rho=c_R\gamma,\qquad
 \nu=\gamma(c_1+2c_2),\qquad \lambda_{F'}=\gamma L_{F'}.
\end{equation}
Conditions (C2) and (C3) in \eqref{eq:C1C4} and the definition of $c_R$
in \eqref{eq:cR} give
\begin{equation}\label{eq:input-smallness-bounds}
 \alpha\le\tfrac3{40},\qquad \rho\le\tfrac3{50},\qquad
 \nu,\lambda_{F'}\le\rho,\qquad \alpha^2\le\tfrac{\rho}{4}.
\end{equation}
The first two bounds are (C2) and (C3), respectively.

Write $R=R_\gamma(\bz)$. Equation~\eqref{eq:step} gives
\begin{equation}\label{eq:dsplit}
 \bz^+-\bz=-\bu R+w,\qquad
 w=\gamma(J+\gamma K)^{-1}[K(\bu R)-g(\bu)].
\end{equation}
Since $g(\bu)=K\bu+F_h'(\bu)-J(\bu\Lambda(\bu))$,
\eqref{eq:gradbound}, \eqref{eq:metricfacts},
$\norm{\bu\Lambda(\bu)}_H=\norm{\Lambda(\bu)}_n$ from \eqref{eq:normfacts}, and the two bounds
from Lemma~\ref{lem:energy-derivative-bounds} above give
$\gamma\norm{g(\bu)}_X\le\alpha+\nu$.
Also $\gamma\norm{K(\bu R)}_X\le\alpha\norm R_n\le\alpha\rho$ by
\eqref{eq:metricfacts}, \eqref{eq:column}, $a(\bu,\bu)\le c_1$, and
$\norm R_n\le\rho$ since $\bz\in\mathcal A_\gamma$ in \eqref{eq:omega}. We define
\begin{equation}\label{eq:omega-def}
 \omega=\alpha(1+\rho)+\nu,\qquad t=\gamma(c_1+c_2),\qquad
 B_0=I-\gamma\Lambda(\bu).
\end{equation}
Then \eqref{eq:dsplit}, the identity $\norm{(J+\gamma K)\bv}_X=\norm\bv_\gamma$ in
\eqref{eq:metricfacts}, and the two bounds above give $\norm w_\gamma\le\omega$.
Substituting $\bz=\bu P_Z$ and \eqref{eq:residual} into \eqref{eq:dsplit} gives
$\bz^+=\bu B_0+w$. Since $t\le\nu\le\rho$ and (C3) gives
$\rho\le3/50$, we have $1+\rho\le16/15$. Using (C2) for $\alpha$ gives
\begin{equation}\label{eq:omega-bounds}
 \omega\le\tfrac{16}{15}\alpha+\nu\le\tfrac7{50},\qquad
 t+\omega\le\tfrac15,\qquad 2t+\omega\le\tfrac27 .
\end{equation}

\begin{lemma}[Full rank and polar projection bounds]\label{lem:polar}
For any $0<\gamma\le\gamma_*$ with $\gamma_*$ as defined in \eqref{eq:cR} and any
$\bz\in\mathcal A_\gamma$ as defined in \eqref{eq:omega}, the output $\bz^+$ of
\eqref{eq:algorithm} has full rank in every block. With $\bu=P(\bz)$,
$\bu^+=P(\bz^+)$, $P^+=P_{Z^+}$, $d=\bu^+-\bu$, and $\omega$ as defined in
\eqref{eq:omega-def}, we have
\begin{equation}\label{eq:improvedpolar}
 \norm{P^+-I}_\op\le\tfrac15,\qquad
 \norm d_H\le\tfrac76\omega,\qquad
 \norm d_\gamma\le\tfrac{11}8\omega,\qquad
 \norm{P^+-I}_n<1/4.
\end{equation}
\end{lemma}
\begin{proof}
We use the notation of \eqref{eq:smallness}--\eqref{eq:omega-bounds}, in particular
$\bz^+=\bu B_0+w$ with $w$ in \eqref{eq:dsplit}, $\norm w_\gamma\le\omega$, and
$B_0=I-\gamma\Lambda(\bu)$ and $t=\gamma(c_1+c_2)$ as defined in \eqref{eq:omega-def}.
We also use $a(\bu,\bu)\le c_1$ and $\norm{\Lambda(\bu)}_n\le c_1+c_2$ from
Lemma~\ref{lem:energy-derivative-bounds}, which applies since
$E_h(\bu)\le\Ly_\gamma(\bz)\le E_0$ by \eqref{eq:lyap} and \eqref{eq:omega}.
In each block, $n_j^{-1/2}M^{1/2}\bu_j$ has orthonormal columns and
$n_j^{-1/2}\norm{M^{1/2}w_j}_\op\le\norm w_H\le\omega$.
The eigenvalues of $B_0$ lie in $[1-t,1+t]$ since
$\norm{B_0-I}_\op\le\norm{B_0-I}_n=\gamma\norm{\Lambda(\bu)}_n\le t$ by \eqref{eq:normfacts}
and the bound on $\norm{\Lambda(\bu)}_n$. Since $\bz^+=\bu B_0+w$, the singular values of
$n_j^{-1/2}M^{1/2}\bz_j^+$ lie between
$1-t-\omega>0$ and $1+t+\omega$, where $t+\omega\le1/5$ by \eqref{eq:omega-bounds}. By
\eqref{eq:polar}, these singular values are the eigenvalues of $P^+$ in block $j$. This
proves the rank assertion and
the first bound. Put $T=P^+-B_0$. Then
\[
 w=dP^++\bu T,\qquad
 \hp wd=\tfrac12\operatorname{tr}_n\big((B_0+P^+)\gm dd\big).
\]
The last identity in \eqref{eq:column} gives the second equality. Using
$\tr(SG)=\tr(G^{1/2}SG^{1/2})$ for self-adjoint $S\in\K^{r_j\times r_j}$ and
$G\succeq0$, together with the eigenvalue bounds for $B_0$ and $P^+$ above and
$2t+\omega\le2/7$ from \eqref{eq:omega-bounds}, bounds its right side below by
$(6/7)\norm d_H^2$, so $\norm d_H\le(7/6)\norm w_H$ by the Cauchy--Schwarz inequality
for $\hp\cdot\cdot$.

For $w=0$, we have $P^+=B_0$ since $B_0$ is positive definite.
To control $a(\bu T,d)$ in the estimate of $\norm d_\gamma$ below, we
bound $\norm T_n$ by a multiple of $\norm w_H$. We compare the squares
of $P^+$ and $B_0$, which need not commute.
Since $P^+$ and $B_0$ belong to $\mathcal H$, so does $T$. By \eqref{eq:polar} and
\eqref{eq:gram}, $(P^+)^2=\gm{\bz^+}{\bz^+}$. Substituting $\bz^+=\bu B_0+w$ and using
$\gm\bu\bu=I$ from \eqref{eq:stiefel}, we obtain
\[
 P^+T+TB_0=(P^+)^2-B_0^2=\gm{\bz^+}{\bz^+}-B_0^2
                   =\gm{\bz^+}w+\gm w{\bu B_0}.
\]
Since $T^*=T$, multiplying this identity by $T$ and taking the real part
of the weighted trace gives
\[
 \operatorname{tr}_n\big((P^++B_0)T^2\big)=\hp w{\bz^+T}+\hp w{\bu B_0T},
\]
where the right side uses $\operatorname{Re}\operatorname{tr}_n(\gm{\bz^+}wT)=\hp{\bz^+T}w$
and $\operatorname{Re}\operatorname{tr}_n(\gm w{\bu B_0}T)=\hp w{\bu B_0T}$, which follow
from \eqref{eq:normfacts} and $T^*=T$. As shown at the beginning of the proof, the
eigenvalues of $P^+$ lie in $[1-t-\omega,1+t+\omega]$ and those of $B_0$ lie in
$[1-t,1+t]$. Thus we have
\[
 \operatorname{tr}_n\big((P^++B_0)T^2\big)\ge(2-2t-\omega)\norm T_n^2,\qquad
 \norm{\bz^+T}_H\le(1+t+\omega)\norm T_n,\qquad
 \norm{\bu B_0T}_H\le(1+t)\norm T_n,
\]
where the last two bounds use
$\norm{\bz^+T}_H^2=\operatorname{tr}_n\big(T(P^+)^2T\big)$ and
$\norm{\bu B_0T}_H^2=\operatorname{tr}_n\big(TB_0^2T\big)$. By the
Cauchy--Schwarz inequality and $2t+\omega\le2/7$ from \eqref{eq:omega-bounds}, we obtain
\[
 \norm T_n\le\frac{2+2t+\omega}{2-2t-\omega}\norm w_H
              \le\tfrac43\norm w_H.
\]
For $w=dP^++\bu T$, taking the discrete $L^2$ inner product of
$(I-\gamma\Delta_h)w$ with $d$ gives
\[
 \begin{split}
 \hp wd+\gamma a(w,d)
 &=\tfrac12\operatorname{tr}_n\big((B_0+P^+)\gm dd\big)
   +\gamma\operatorname{tr}_n\big(P^+\gma dd\big)+\gamma a(\bu T,d)\\
 &\ge(1-t-\omega)\norm d_\gamma^2-\alpha\norm T_n\norm d_\gamma.
 \end{split}
\]
The equality uses the identity for $\hp wd$ above and
$a(dP^+,d)=\operatorname{tr}_n(P^+\gma dd)$ from \eqref{eq:gma}. The inequality uses the
eigenvalue bounds for $P^+$ and $B_0$, and
$\gamma|a(\bu T,d)|\le\gamma a(\bu,\bu)^{1/2}\norm T_na(d,d)^{1/2}\le\alpha\norm T_n\norm d_\gamma$,
which follows from the Cauchy--Schwarz inequality for $a(\cdot,\cdot)$, \eqref{eq:column},
and $a(\bu,\bu)\le c_1$.
The left side is at most $\norm w_\gamma\norm d_\gamma$ by the Cauchy--Schwarz
inequality for the inner product $\hp\cdot\cdot+\gamma a(\cdot,\cdot)$. Using
$\norm w_\gamma\le\omega$, $\norm T_n\le\tfrac43\omega$, $1-t-\omega\ge4/5$ from
\eqref{eq:omega-bounds}, and $\alpha\le3/40$ from (C2) gives, when $d\ne0$,
\[
 \norm d_\gamma\le\tfrac54(1+\tfrac43\alpha)\omega
                 \le\tfrac{11}8\omega.
\]
Finally, since $P^+-I=(B_0-I)+T$, \eqref{eq:omega-bounds} gives
$\norm{P^+-I}_n\le\norm{B_0-I}_n+\norm T_n
\le t+\tfrac43\omega\le\tfrac{37}{150}<\tfrac14$.
\end{proof}

\begin{proof}[Proof of Proposition~\ref{prop:one-step}]
For $\bz\in\mathcal A_\gamma$, we use the notation of Lemma~\ref{lem:polar}
and of \eqref{eq:smallness}--\eqref{eq:omega-bounds}.
We also use $a(\bu,\bu)\le c_1$ from Lemma~\ref{lem:energy-derivative-bounds},
which applies since $E_h(\bu)\le\Ly_\gamma(\bz)\le E_0$ by \eqref{eq:lyap} and
\eqref{eq:omega}.

\emph{Step and projected gradient bounds.}
Take the discrete $L^2$ inner product of \eqref{eq:step-primal} with the normal
vector $\bu(P^+-P_Z)$ and use $\bz^+-\bz=dP^++\bu(P^+-P_Z)$ to obtain
\begin{equation}\label{eq:radial}
 \norm{\bu(P^+-P_Z)}_\gamma^2
 =-\langle R,P^+-P_Z\rangle_n-\hp{dP^+}{\bu(P^+-P_Z)}
       -\gamma a\bigl(dP^+,\bu(P^+-P_Z)\bigr).
\end{equation}
Here $\bz^+-\bz=dP^++\bu(P^+-P_Z)$ follows from $\bz^+=\bu^+P^+$ and $\bz=\bu P_Z$, the
term with $g_h(\bu)$ vanishes since $g_h(\bu)$ is tangent and $\bu(P^+-P_Z)$ is normal,
and $\hp{\bu R}{\bu(P^+-P_Z)}=\langle R,P^+-P_Z\rangle_n$ by \eqref{eq:normfacts} and
$\gm\bu\bu=I$.
Let $\sigma=\norm{P^+-I}_\op$, so that $\norm{P^+}_\op\le1+\sigma$. By
\eqref{eq:metric} and \eqref{eq:column}, the left side of \eqref{eq:radial} is at
least $\norm{\bu(P^+-P_Z)}_H^2=\norm{P^+-P_Z}_n^2$. The three terms on the right
side satisfy
\[
 \begin{gathered}
 |\langle R,P^+-P_Z\rangle_n|\le\norm R_n\norm{P^+-P_Z}_n,\qquad
 \gamma|a(dP^+,\bu(P^+-P_Z))|\le(1+\sigma)\alpha\norm d_\gamma\norm{P^+-P_Z}_n,\\
 |\hp{dP^+}{\bu(P^+-P_Z)}|
 \le\tfrac12|\hp{d(P^+-P_Z)}d|+\sigma\norm d_H\norm{P^+-P_Z}_n
 \le\big(\tfrac12\norm d_H+\sigma\big)\norm d_H\norm{P^+-P_Z}_n.
 \end{gathered}
\]
The first bound is the Cauchy--Schwarz inequality for $\langle\cdot,\cdot\rangle_n$.
The second follows from the Cauchy--Schwarz inequality for $a(\cdot,\cdot)$,
\eqref{eq:column}, $a(\bu,\bu)\le c_1$, and $\sqrt\gamma\,a(d,d)^{1/2}\le\norm d_\gamma$.
The third follows from $dP^+=d+d(P^+-I)$, the last identity in \eqref{eq:column}
with $D=P^+-P_Z$, the Cauchy--Schwarz inequality for $\hp\cdot\cdot$, and the
bounds in \eqref{eq:column} and \eqref{eq:normfacts}. If $P^+=P_Z$, the left side
of the following bound is zero. Otherwise, dividing \eqref{eq:radial} by
$\norm{P^+-P_Z}_n$ and using $\norm d_H\le\norm d_\gamma$, we obtain
\[
 \norm{P^+-P_Z}_n
 \le \norm R_n+
    \bigl(\tfrac12\norm d_H+\sigma+(1+\sigma)\alpha\bigr)\norm d_\gamma
 \le \norm R_n+\tfrac38\norm d_\gamma.
\]
Lemma~\ref{lem:polar} and $\omega\le7/50$ from \eqref{eq:omega-bounds} give
$\norm d_H\le(7/6)\omega\le1/6$ and $\sigma\le1/5$.
With (C2), the bracket is at most $1/12+1/5+9/100<3/8$.
Applying the block norm estimates in \eqref{eq:column} to
$\bz^+-\bz=dP^++\bu(P^+-P_Z)$ yields
\[
 \norm{\bz^+-\bz}_\gamma
 \le (1+\sigma)\norm d_\gamma+\sqrt{1+\alpha^2}\norm{P^+-P_Z}_n
 \le \tfrac74\norm d_\gamma+\tfrac54\norm R_n ,
\]
where the first inequality uses
$\norm{\bu(P^+-P_Z)}_\gamma\le\sqrt{1+\alpha^2}\norm{P^+-P_Z}_n$, which follows from
\eqref{eq:column} and $a(\bu,\bu)\le c_1$, and the second uses the bound on
$\norm{P^+-P_Z}_n$ above, $\sigma\le1/5$, and $\sqrt{1+\alpha^2}\le5/4$ by (C2). Since $(7/4)^2+(5/4)^2<5$,
the Cauchy--Schwarz inequality in $\R^2$ gives the first bound in \eqref{eq:one-step-bounds}.
By \eqref{eq:step}
and \eqref{eq:metricfacts}, together with $\norm{\bu R}_H=\norm R_n$,
$\gamma\norm{g(\bu)}_X\le\norm{\bz^+-\bz}_\gamma+\norm R_n$,
which, combined with the first bound in \eqref{eq:one-step-bounds}, gives the second bound.

\emph{Conditional descent and residual bounds.}
By \eqref{eq:lyap}, the Lyapunov decrease is
\[
 \gamma\bigl(\Ly_\gamma(\bz)-\Ly_\gamma(\bz^+)\bigr)
 =\gamma\bigl(E_h(\bu)-E_h(\bu^+)\bigr)
   +\norm{R_\gamma(\bz)}_n^2-\norm{R_\gamma(\bz^+)}_n^2.
\]
We first bound both contributions under the additional condition
\begin{equation}\label{eq:working-set}
 a(\bu^+,\bu^+)\le2c_1,
\end{equation}
and show at the end of the proof by a continuation argument that
\eqref{eq:working-set} always holds. Since $a(\bu,\bu)\le c_1$,
Lemma~\ref{lem:energy-derivative-bounds} and \eqref{eq:working-set} put the segment from
$\bu$ to $\bu^+$ in the set $\mathcal B$ of \eqref{eq:c1B} and let us use \eqref{eq:secant}
with $\bu^+$ in place of $\bu$.

\emph{Energy contribution.}
By Taylor's formula with integral remainder, $T_F$ in \eqref{eq:TF} satisfies
\[
 T_F(\bu,d)=\int_0^1(1-s)F_h''(\bu+sd)[d,d]\,ds.
\]
Since the segment from $\bu$ to $\bu^+$ lies in $\mathcal B$, \eqref{eq:kato} gives
$|T_F(\bu,d)|\le\tfrac12C_{F''}\norm d_H^2$.
Since the eigenvalues of $P^+$ lie in $[1-\sigma,1+\sigma]$, \eqref{eq:normfacts}
and \eqref{eq:gma} give $\hp{d(I+P^+)}d\ge(2-\sigma)\norm d_H^2$ and
$a(d(P^+-\tfrac12I),d)\ge(\tfrac12-\sigma)a(d,d)$.
In \eqref{eq:energyid}, the first two terms minus the remainder give at least
\[
 \left(1-\tfrac{\sigma}{2}-\tfrac{\gamma C_{F''}}2\right)\norm d_H^2
 +\left(\tfrac12-\sigma\right)\gamma a(d,d)
 \ge \tfrac{11}{40}\norm d_\gamma^2 .
\]
Using $\sigma\le1/5$ from Lemma~\ref{lem:polar} and
$\gamma C_{F''}\le5/4$ from (C4) gives the lower bounds $11/40$ and
$3/10$. By the Cauchy--Schwarz inequality for $a(\cdot,\cdot)$, \eqref{eq:column},
and $a(\bu,\bu)\le c_1$,
the mixed stiffness term $\gamma a(\bu(P^+-P_Z),d)$ has magnitude at most
$\alpha\norm{P^+-P_Z}_n\norm d_\gamma$. Using the bound on $\norm{P^+-P_Z}_n$
and $xy\le x^2/4+y^2$ with $x=\norm R_n$, $y=\alpha\norm d_\gamma$, we get
\[
 \gamma\bigl(E_h(\bu)-E_h(\bu^+)\bigr)
 \ge \tfrac7{30}\norm{\bu^+-\bu}_\gamma^2-\tfrac14\norm{R_\gamma(\bz)}_n^2 ,
\]
since (C2) gives $11/40-(3/8)\alpha-\alpha^2\ge11/40-27/800\ge7/30$.

\emph{Residual contribution.}
We bound the terms of \eqref{eq:residualid} for $D\in\mathcal H$. By
\eqref{eq:column} and \eqref{eq:normfacts}, $\tfrac12|\hp{dD}d|\le\tfrac12\norm d_H^2\norm D_n$.
The Cauchy--Schwarz inequality for $a(\cdot,\cdot)$, \eqref{eq:column},
$a(\bu,\bu)\le c_1$, and $a(\bu^+,\bu^+)\le2c_1$ give
\[
 \gamma|a(d(I-P^+),\bu^+D)|\le\sqrt2\alpha\sigma\norm d_\gamma\norm D_n,\qquad
 \gamma|a(\bu(P^+-P_Z),\bu^+D)|\le\sqrt2\alpha^2\norm{P^+-P_Z}_n\norm D_n.
\]
Integrating \eqref{eq:secant} along the segment gives
$\gamma|(F_h'(\bu^+)-F_h'(\bu))[\bu^+D]|\le\lambda_{F'}\norm d_H\norm D_n$. Taking
$D=R_\gamma(\bz^+)$ and using $\norm d_H\le\norm d_\gamma$, we obtain
\begin{equation}\label{eq:res-estimate}
 \norm{R_\gamma(\bz^+)}_n
 \le\sqrt2\alpha^2\norm{P^+-P_Z}_n+\tfrac12\norm d_H^2
             +(\sqrt2\alpha\sigma+\lambda_{F'})\norm d_\gamma .
\end{equation}
Substituting the bound on $\norm{P^+-P_Z}_n$ gives
\[
 \norm{R_\gamma(\bz^+)}_n
 \le\sqrt2\alpha^2\norm R_n+
 \bigl(\tfrac12\norm d_H+\lambda_{F'}
       +\sqrt2\alpha(\sigma+\tfrac38\alpha)\bigr)\norm d_\gamma .
\]
The bound $\norm d_H\le(7/6)(7/50)$ and $\lambda_{F'}\le\rho\le3/50$
from \eqref{eq:input-smallness-bounds} give $17/120$ as an upper bound
on the sum of the first two terms in the bracket.
By (C2) and $\sigma\le1/5$, we have $\sigma+(3/8)\alpha\le7/30$.
Together with $\sqrt2\le10/7$, this bounds the remaining term by $1/40$.
Thus the bracket is at most $1/6$, and (C2) gives $\sqrt2\alpha^2\le1/100$.
Squaring with
$(x+y)^2\le6x^2+(6/5)y^2$ and using $6/100^2\le1/4$ gives
\[
 \norm{R_\gamma(\bz)}_n^2-\norm{R_\gamma(\bz^+)}_n^2
 \ge \tfrac34\norm{R_\gamma(\bz)}_n^2
             -\tfrac1{30}\norm{\bu^+-\bu}_\gamma^2 .
\]
Adding the energy and residual bounds gives \eqref{eq:descent} because
$7/30-1/30=1/5$ and $3/4-1/4=1/2$.

\emph{Output residual bound.}
By \eqref{eq:lyap}, $\Ly_\gamma(\bz^+)\le E_0$ gives only
$\norm{R_\gamma(\bz^+)}_n^2\le\gamma(E_0-F_{\min})$.
For admissibility we need $\norm{R_\gamma(\bz^+)}_n\le\rho=c_R\gamma$.
We therefore retain the quadratic term in \eqref{eq:res-estimate}, since
$\norm d_H^2\le(7/6)^2\omega^2=O(\gamma)$.
Using \eqref{eq:input-smallness-bounds} and the bounds
$\omega\le(16/15)\alpha+\rho$ and $\omega\le7/50$ from \eqref{eq:omega-bounds} gives
\[
 \alpha\omega\le\bigl(\tfrac4{15}+\tfrac3{40}\bigr)\rho
                \le\tfrac38\rho,\qquad
 \omega^2\le\tfrac{16}{15}\alpha\omega+\rho\omega\le\tfrac35\rho.
\]
Using $\norm d_H\le(7/6)\omega$ and $\norm d_\gamma\le(11/8)\omega$ from
\eqref{eq:improvedpolar}, $\norm R_n\le\rho$ since $\bz\in\mathcal A_\gamma$ in \eqref{eq:omega},
$\lambda_{F'}\le\rho$ from \eqref{eq:input-smallness-bounds}, and the bound on $\norm{P^+-P_Z}_n$ yields
\[
 \norm{R_\gamma(\bz^+)}_n
 \le\tfrac1{100}\rho+\tfrac12(\tfrac76)^2\omega^2
              +\tfrac{11}{24}\alpha\omega+\tfrac{11}8\rho\omega
 \le\bigl(\tfrac1{100}+\tfrac12+\tfrac15+\tfrac15\bigr)\rho<\rho ,
\]
where the mixed coefficient uses
$\sqrt2(\sigma+(3/8)\alpha)\le1/3$. This gives the required residual
bound whenever \eqref{eq:working-set} holds.

\emph{Continuation and admissibility.}
To establish \eqref{eq:working-set}, we keep the constants fixed and consider,
for $0\le\tau\le1$, the step size and the input
\[
 \gamma_\tau=\tau\gamma,\qquad \bz_\tau=(1-\tau)\bu+\tau\bz,
\]
which interpolate between the input $\bu$ with step size $0$ and the given input $\bz$
with step size $\gamma$. Since $\bz=\bu P_Z$ with $\bu=P(\bz)$ by \eqref{eq:polar}, we have
$\bz_\tau=\bu((1-\tau)I+\tau P_Z)$, where the factor $(1-\tau)I+\tau P_Z$ is positive
definite. Hence $P(\bz_\tau)=\bu$ and $P_{Z_\tau}=(1-\tau)I+\tau P_Z$. For $\tau>0$,
\eqref{eq:residual} gives $R_{\gamma_\tau}(\bz_\tau)=\tau R$, and \eqref{eq:lyap},
$\tau\le1$, and $\Ly_\gamma(\bz)\le E_0$ give
\[
 \Ly_{\gamma_\tau}(\bz_\tau)
 =E_h(\bu)+\tau\norm{R_\gamma(\bz)}_n^2/\gamma\le E_0,
 \qquad
 \norm{R_{\gamma_\tau}(\bz_\tau)}_n\le c_R\gamma_\tau.
\]
For $\tau>0$, the input is admissible and
$0<\gamma_\tau\le\gamma$ preserves (C1)--(C4).
Lemma~\ref{lem:polar} therefore gives full rank of the output $\bz_\tau^+$.
The projected output $\bu_\tau^+=P(\bz_\tau^+)$ varies continuously
with $\tau$. At $\tau=0$ it equals $\bu$, with
$a(\bu,\bu)\le c_1<2c_1$.

Suppose, to the contrary, that $a(\bu_\tau^+,\bu_\tau^+)>2c_1$ for some
$\tau\in(0,1]$. By continuity, there is a smallest $\tau_1\in(0,1]$ with
$a(\bu_{\tau_1}^+,\bu_{\tau_1}^+)=2c_1$. Then \eqref{eq:working-set} holds for the step
from $\bz_{\tau_1}$ with step size $\gamma_{\tau_1}$, so the descent estimate proved above
under \eqref{eq:working-set} gives
\[
 E_h(\bu_{\tau_1}^+)\le\Ly_{\gamma_{\tau_1}}(\bz_{\tau_1}^+)
 \le\Ly_{\gamma_{\tau_1}}(\bz_{\tau_1})\le E_0,
\]
and Lemma~\ref{lem:energy-derivative-bounds} gives
$a(\bu_{\tau_1}^+,\bu_{\tau_1}^+)\le c_1<2c_1$, a contradiction. Hence \eqref{eq:working-set} holds for every $\tau\in[0,1]$, in
particular at $\tau=1$, where $\bz_1=\bz$ and $\gamma_1=\gamma$. Descent gives
$\Ly_\gamma(\bz^+)\le E_0$, and the residual bound and full rank give
$\bz^+\in\mathcal A_\gamma$.
\end{proof}

\section{General convergence results}\label{sec:convergence}

\subsection{Descent and subsequence convergence}\label{sec:main-theorem}\label{sec:accumulation}
The following theorem is the general convergence result for both
models discretized on a fixed mesh, with $F_h\in C^2$ as the only assumption on the energy.
We denote $R_\gamma(\bz^k)$ and $\Ly_\gamma(\bz^k)$ by $R^k$ and $\Ly^k$,
respectively, where the residual $R_\gamma$ and the Lyapunov function $\Ly_\gamma$
are defined in \eqref{eq:residual} and \eqref{eq:lyap}.

\begin{theorem}[Descent and convergence of DYS]\label{thm:A}
Consider the energy $E_h$ in \eqref{eq:energy} on the constraint set $\Mset$ in
\eqref{eq:stiefel}, and assume \ref{as:C2}. Define \(c_1\) by \eqref{eq:c1B} and \(c_R\) and \(\gamma_*\) by \eqref{eq:cR}, for any initial guess $\bz^0\in\Mset$,
any $E_0>E_h(\bz^0)$, and any fixed step size satisfying \eqref{eq:gammastar} with
$\bu^0=P(\bz^0)=\bz^0$,   the iterates of the scheme \eqref{eq:intro-dys} have the following properties.
\begin{enumerate}[label=(\roman*)]
\item Every iterate is well defined. Each $\bz^k$ has full rank in every
block, $a(\bu^k,\bu^k)\le c_1$, and
\[
 \Ly^k\le\Ly^0,\qquad \norm{R^k}_n\le c_R\gamma,
 \qquad\norm{P_{Z^k}-I}_n\le\tfrac18.
\]
\item The Lyapunov decrease satisfies \eqref{eq:descent} at each
iteration. The residuals $R^k$ and $g(\bu^k)$ tend to zero, and $E_h(\bu^k)$
converges. With $E_{\min}=\min_{\Mset}E_h$, $g$ as defined in \eqref{eq:gfun}, and the norm
$\norm{g(\bu)}_X$ given in \eqref{eq:dualnorms}, for every $k_{\max}\ge1$,
\begin{equation}\label{eq:complexity}
 \min_{0\le k<k_{\max}}\left(\norm{g(\bu^k)}_X^2+
                         \gamma^{-2}\norm{R^k}_n^2\right)
 \le\frac{C(\Ly^0-E_{\min})}{\gamma k_{\max}}.
\end{equation}
One may take the absolute constant $C=55$.
\item The projected iterates have convergent subsequences. For any
subsequence $\bu^{k_\ell}\to\bar\bu$, the limit $\bar\bu$ is a
constrained critical point. Its energy equals the limit of the energy
values along the full sequence:
\[
 E_h(\bar\bu)=\lim_{k\to\infty}E_h(\bu^k).
\]
Along the same subsequence, the auxiliary iterates converge to a fixed
point of \eqref{eq:algorithm}:
\[
 \bz^{k_\ell}\longrightarrow\bar\bz
 =\bar\bu(I-\gamma\Lambda(\bar\bu)),
\]
where $\Lambda(\bar\bu)$ is as defined in \eqref{eq:explicit-multiplier}.
\end{enumerate}
\end{theorem}

\begin{proof}
By \eqref{eq:admissible0} and \eqref{eq:omega}, $\bz^0\in\mathcal A_\gamma$.
Proposition~\ref{prop:one-step} then gives $\bz^k\in\mathcal A_\gamma$
for every $k$ by induction and yields \eqref{eq:descent} at every step.
Since $E_h(\bu^k)\le\Ly^k\le E_0$,
Lemma~\ref{lem:energy-derivative-bounds} gives
$a(\bu^k,\bu^k)\le c_1$ and, by \eqref{eq:residual},
$\norm{P_{Z^k}-I}_n\le\norm{R^k}_n+\gamma\norm{\Lambda(\bu^k)}_n
\le2\gamma c_R$, since $\norm{R^k}_n\le c_R\gamma$ and $c_1+c_2\le c_R$ by
\eqref{eq:cR}. The bound $2\gamma c_R\le3/25<1/8$ follows from (C3) in
\eqref{eq:C1C4}.

The set $\Mset$ is compact since it is closed and bounded in a
finite-dimensional space, so $\Ly^k\ge E_{\min}$. Summing \eqref{eq:descent}
gives square summability of the projected steps and multiplier residuals.
It follows from \eqref{eq:one-step-bounds}
that $g(\bu^k)\to0$ in $X$ and that the squared auxiliary steps are
summable in the $\gamma$-norm. More precisely, \eqref{eq:descent} gives
$\norm{\bu^{k+1}-\bu^k}_\gamma^2+\norm{R^k}_n^2\le5\gamma(\Ly^k-\Ly^{k+1})$ and
$\norm{R^k}_n^2\le2\gamma(\Ly^k-\Ly^{k+1})$, which together with the second bound in
\eqref{eq:one-step-bounds} give
\[
 \norm{g(\bu^k)}_X^2+\gamma^{-2}\norm{R^k}_n^2
 \le \frac{5(1+\sqrt5)^2+2}{\gamma}(\Ly^k-\Ly^{k+1}).
\]
Summing and taking the minimum proves \eqref{eq:complexity}, since
$5(1+\sqrt5)^2+2<55$. The Lyapunov values decrease to a finite limit,
and $E_h(\bu^k)=\Ly^k-\gamma^{-1}\norm{R^k}_n^2$ tends to the same limit.

Since every $\bu^k$ lies in the compact set $\Mset$, the projected iterates
have convergent subsequences, and every limit lies in $\Mset$.
For any convergent subsequence $\bu^{k_\ell}\to\bar\bu$, continuity gives
$g(\bar\bu)=0$ and $E_h(\bar\bu)=\lim_k E_h(\bu^k)$.
Along that subsequence, \eqref{eq:residual} gives
$P_{Z^{k_\ell}}=I-\gamma\Lambda(\bu^{k_\ell})+R^{k_\ell}$, which tends to
$I-\gamma\Lambda(\bar\bu)$ since $R^k\to0$ as shown above and $\Lambda$ is continuous.
The limit is positive definite by the bound
on $\norm{P_{Z^k}-I}_n$ in (i). Multiplying by $\bu^{k_\ell}$ gives the
limit $\bar\bz$ of $\bz^{k_\ell}$, which is a fixed point of \eqref{eq:algorithm} by
\eqref{eq:step-primal}, since $P(\bar\bz)=\bar\bu$, $R_\gamma(\bar\bz)=0$, and $g_h(\bar\bu)=0$.
\end{proof}

\subsection{Whole-sequence convergence and rates}\label{sec:LS}
Theorem~\ref{thm:A} gives convergence along subsequences, and we now
prove that the whole sequence converges, with a rate, as soon as the
Kurdyka--\L{}ojasiewicz (KL) gradient inequality holds at one accumulation
point.
Near a constrained critical point $\bar\bu$, the KL inequality with
constants $c,\varepsilon>0$ and exponent $0<\theta\le1/2$, in the norms of
\eqref{eq:metric} and \eqref{eq:dualnorms}, reads
\begin{equation}\tag{KL}\label{eq:LS}
 |E_h(\bu)-E_h(\bar\bu)|^{1-\theta}
       \le c\norm{g(\bu)}_{\Vs^*},\qquad
 \bu\in\Mset,\quad\norm{\bu-\bar\bu}_{\Vs}<\varepsilon.
\end{equation}
For the coupled GP and KS energies in Section~\ref{sec:extensions},
\eqref{eq:LS} holds at every constrained critical point, including a degenerate
one. In Appendix~\ref{app:KL} we prove this by applying the classical
\L{}ojasiewicz gradient inequality for real analytic functions to the ordinary
Lagrangian of Section~\ref{sec:iteration}, with the energy replaced by a real
analytic lifting when the energy is not real analytic.

Once \eqref{eq:LS} holds, Proposition~\ref{prop:conv} below follows from the
classical convergence analysis of descent methods under the KL
inequality~\cite{AB,ABS}. Since the descent inequality \eqref{eq:descent} is for
the Lyapunov function $\Ly_\gamma$, whereas \eqref{eq:LS} is for $E_h$ on
$\Mset$, we include the proof for completeness.

\begin{proposition}[Whole-sequence convergence and rates]\label{prop:conv}
Consider the iteration under the assumptions of Theorem~\ref{thm:A}.
If \eqref{eq:LS} holds at an accumulation point $\bar\bu$, the whole
sequences $\bu^k$ and $\bz^k$ converge to $\bar\bu$ and
$\bar\bz=\bar\bu(I-\gamma\Lambda(\bar\bu))$, respectively, and the auxiliary
sequence has finite length, i.e., $\sum_k\norm{\bz^{k+1}-\bz^k}_{\Vs}<\infty$.
Let $e_k=\Ly^k-E_h(\bar\bu)$ be the Lyapunov gap. For sufficiently large $k$,
\begin{itemize}
\item if $\theta=1/2$, there is $0<\varrho<1$ such that
$e_{k+1}\le\varrho e_k$ and
$\norm{\bz^k-\bar\bz}_{\Vs}+\norm{\bu^k-\bar\bu}_{\Vs}
\le C\varrho^{k/2}$;
\item if $0<\theta<1/2$, then
$e_k\le Ck^{-1/(1-2\theta)}$ and
$\norm{\bz^k-\bar\bz}_{\Vs}+\norm{\bu^k-\bar\bu}_{\Vs}
\le Ck^{-\theta/(1-2\theta)}$.
\end{itemize}
\end{proposition}
\begin{proof}
Put $s_k=\norm{\bz^{k+1}-\bz^k}_{\Vs}$.
Combining \eqref{eq:descent}, \eqref{eq:one-step-bounds}, and the norm
comparison in \eqref{eq:metricfacts} under (C1) in \eqref{eq:C1C4} gives
$s_k^2\le25(e_k-e_{k+1})$.

Apply both sides of \eqref{eq:step} to $\bu^kD$ with $D\in\mathcal H$.
The tangent term vanishes since $g(\bu^k)[\bu^kD]=0$ by \eqref{eq:gfun}, because
$g_h(\bu^k)$ is tangent and $\bu^kD$ is normal, and \eqref{eq:normfacts} with
$\gm{\bu^k}{\bu^k}=I$ gives $\hp{\bu^kR^k}{\bu^kD}=\langle R^k,D\rangle_n$. Hence
\[
 -\langle R^k,D\rangle_n
 =\big((J+\gamma K)(\bz^{k+1}-\bz^k)\big)[\bu^kD].
\]
For any $\bv,\bw\in H$, the Cauchy--Schwarz inequalities for $\hp\cdot\cdot$ and
$a(\cdot,\cdot)$ and $\gamma\le1$ from (C1) give
\[
 |((J+\gamma K)\bv)[\bw]|\le\norm\bv_H\norm\bw_H+a(\bv,\bv)^{1/2}a(\bw,\bw)^{1/2}
 \le\norm\bv_{\Vs}\norm\bw_{\Vs},
\]
where the last inequality is the Cauchy--Schwarz inequality in $\R^2$. Thus
$\norm{(J+\gamma K)\bv}_{\Vs^*}\le\norm\bv_{\Vs}$. Also,
$\norm{\bu^kD}_{\Vs}^2\le (1+c_1)\norm D_n^2$ by \eqref{eq:column}
and Theorem~\ref{thm:A}(i). Hence
$|\langle R^k,D\rangle_n|\le\sqrt{1+c_1}\,s_k\norm D_n$, and taking $D=R^k$ gives
$\norm{R^k}_n\le\sqrt{1+c_1}\,s_k$.
Now take the $\Vs^*$ norm in \eqref{eq:step} and use
$\norm{J(\bu^kR^k)}_{\Vs^*}\le\norm{\bu^kR^k}_H=\norm{R^k}_n$,
$\norm{(J+\gamma K)(\bz^{k+1}-\bz^k)}_{\Vs^*}\le s_k$, and the bound on $\norm{R^k}_n$
above to obtain
\[
 \norm{R^k}_n+\gamma\norm{g(\bu^k)}_{\Vs^*}
 \le(1+2\sqrt{1+c_1})s_k.
\]

Theorem~\ref{thm:A}(ii)--(iii) gives $e_k\downarrow0$. If $e_k=0$ at
some index, then $e_j=0$ for all $j\ge k$, and the bound $s_j^2\le25(e_j-e_{j+1})$
makes the sequence constant thereafter.
Otherwise, $\bar\bz$ has full block rank and $P(\bar\bz)=\bar\bu$ by
Theorem~\ref{thm:A}(iii) and its proof. Choose a ball about $\bar\bz$
in which the projected points satisfy \eqref{eq:LS}. Since
$\norm{R^k}_n\le c_R\gamma$ by Theorem~\ref{thm:A}(i), $c_R\gamma\le3/50$ by (C3)
in \eqref{eq:C1C4}, and $2(1-\theta)\ge1$,
the residual power below is bounded by $\norm{R^k}_n$. For $\bz^k$
in the ball we obtain
\[
 e_k^{1-\theta}
 \le |E_h(\bu^k)-E_h(\bar\bu)|^{1-\theta}
      +\gamma^{\theta-1}\norm{R^k}_n^{2(1-\theta)}
 \le C_1s_k .
\]
Here the first inequality uses
$e_k\le|E_h(\bu^k)-E_h(\bar\bu)|+\gamma^{-1}\norm{R^k}_n^2$ from \eqref{eq:lyap} and
$(x+y)^{1-\theta}\le x^{1-\theta}+y^{1-\theta}$ for $x,y\ge0$, and the second uses
\eqref{eq:LS} and the bound on $\norm{R^k}_n+\gamma\norm{g(\bu^k)}_{\Vs^*}$ above.
Concavity of $t^\theta$ and the bounds $s_k^2\le25(e_k-e_{k+1})$ and
$e_k^{1-\theta}\le C_1s_k$ above give
\[
 e_k^\theta-e_{k+1}^\theta
 \ge \theta\frac{e_k-e_{k+1}}{e_k^{1-\theta}}
 \ge C_2s_k,\qquad C_2=\theta/(25C_1).
\]
Choose $k_0$ along the subsequence converging to $\bar\bz$ so that
$\norm{\bz^{k_0}-\bar\bz}_{\Vs}+C_2^{-1}e_{k_0}^\theta$ is smaller
than the ball radius. Suppose $\bz^{k_0},\ldots,\bz^m$ lie in the ball.
Summing the preceding inequality from $k_0$ to $m$ gives
\[
 \norm{\bz^{m+1}-\bar\bz}_{\Vs}
 \le\norm{\bz^{k_0}-\bar\bz}_{\Vs}+\sum_{j=k_0}^m s_j
 \le\norm{\bz^{k_0}-\bar\bz}_{\Vs}
       +C_2^{-1}(e_{k_0}^\theta-e_{m+1}^\theta).
\]
Thus $\bz^{m+1}$ is also in the ball by the choice of $k_0$.
By induction all subsequent iterates stay in the ball, so summing
from $k$ to infinity gives
$\sum_{j\ge k}s_j\le C_2^{-1}e_k^\theta$ for $k\ge k_0$.
Thus $\bz^k\to\bar\bz$ and, by the local Lipschitz continuity of $P$,
$\bu^k\to\bar\bu$. The same tail bound controls both iterate errors.

The estimates also give $e_k-e_{k+1}\ge c_3e_k^{2(1-\theta)}$ with
$c_3=1/(25C_1^2)$, since $e_k^{2(1-\theta)}\le C_1^2s_k^2\le25C_1^2(e_k-e_{k+1})$.
This is a geometric recursion for $\theta=1/2$. For $\theta<1/2$,
the mean value theorem for $\phi(t)=t^{-(1-2\theta)}$ gives
$\phi(e_{k+1})-\phi(e_k)\ge(1-2\theta)e_k^{-2(1-\theta)}(e_k-e_{k+1})\ge(1-2\theta)c_3$,
and summation gives $e_k\le Ck^{-1/(1-2\theta)}$. In both cases, the tail bound
$\sum_{j\ge k}s_j\le C_2^{-1}e_k^\theta$ yields the stated rates for the iterates.
\end{proof}

At a constrained critical point $\bar\bu$, the constrained Hessian is the
self-adjoint operator on $T_{\bar\bu}\Mset$ defined by
\[
 \hp{\Hess(E_h|_{\Mset})(\bar\bu)[\xi]}\eta
 =L_{\bu\bu}''(\bar\bu,\bar\Lambda)[\xi,\eta]
 =E_h''(\bar\bu)[\xi,\eta]-\hp{\xi\bar\Lambda}\eta,
 \qquad \xi,\eta\in T_{\bar\bu}\Mset,
\]
where $L$ is the ordinary Lagrangian of Section~\ref{sec:iteration} and
$\bar\Lambda=\Lambda(\bar\bu)$. We use the metric induced by $\hp\cdot\cdot$ in \eqref{eq:ip}.

\begin{theorem}[Local linear convergence under Hessian nondegeneracy]\label{thm:rate}
Under the assumptions of Theorem~\ref{thm:A}, suppose an accumulation point $\bar\bu$
satisfies one of the following conditions.
\begin{enumerate}[label=(\roman*)]
\item The constrained Hessian $\Hess(E_h|_{\Mset})(\bar\bu)$ is invertible.
\item $\bar\bu$ lies on a positive-dimensional $C^1$ submanifold $\mathcal K\subset\Mset$
of constrained critical points and
\[
 \ker\Hess(E_h|_{\Mset})(\bar\bu)=T_{\bar\bu}\mathcal K.
\]
\end{enumerate}
Then \eqref{eq:LS} holds with $\theta=1/2$. Thus the geometric bounds of
Proposition~\ref{prop:conv} apply, i.e., the Lyapunov gap converges eventually
Q-linearly and both sequences R-linearly.
\end{theorem}
\begin{proof}
Let $\psi:\mathcal O\to\Mset$ be a smooth local parametrization with $\psi(0)=\bar\bu$,
where $\mathcal O$ is open in $\R^{d_{\Mset}}$ and $d_{\Mset}=\dim_\R\Mset$.
We use $\norm{\cdot}$ for the Euclidean norm and its dual norm.
For $\bu=\psi(x)\in\Mset$, set $f(x)=E_h(\bu)=L(\bu,\bar\Lambda)$.
By Theorem~\ref{thm:A}(iii), $\bar\bu$ is a constrained critical point, so $L_\bu'(\bar\bu,\bar\Lambda)=0$
and $f'(0)=0$. The chain rule gives
\[
 f''(0)[v,w]=L_{\bu\bu}''(\bar\bu,\bar\Lambda)[\psi'(0)v,\psi'(0)w]
 +L_\bu'(\bar\bu,\bar\Lambda)[\psi''(0)[v,w]]
 =\hp{\Hess(E_h|_{\Mset})(\bar\bu)[\psi'(0)v]}{\psi'(0)w}.
\]
Let $Ax=f''(0)[x,\cdot]$. Since $\psi'(0):\R^{d_{\Mset}}\to T_{\bar\bu}\Mset$
is an isomorphism, $\psi'(0)(\ker A)=\ker\Hess(E_h|_{\Mset})(\bar\bu)$.

In case (i), $A$ is invertible. Taylor's formula gives
\[
 f(x)-f(0)=\tfrac12 f''(0)[x,x]+o(\norm x^2),\qquad
 f'(x)=Ax+o(\norm x).
\]
Thus $|f(x)-f(0)|\le C\norm x^2$ near zero.
Also, $\norm x\le\norm{A^{-1}}_\op\norm{Ax}$, so
$\norm{Ax}\ge c\norm x$ for some $c>0$. For $x$ sufficiently small,
the second expansion gives $\norm{f'(x)-Ax}\le(c/2)\norm x$. Hence
\[
 \norm{f'(x)}
 \ge\norm{Ax}-\norm{f'(x)-Ax}\ge\tfrac c2\norm x.
\]
It follows that $|f(x)-f(0)|^{1/2}\le\sqrt C\norm x
\le(2\sqrt C/c)\norm{f'(x)}$.

In case (ii), the set $\psi^{-1}(\mathcal K)$ is a $C^1$ manifold of critical points of $f$
with $T_0(\psi^{-1}(\mathcal K))=\ker A$. Since $A$ is invertible on $(\ker A)^\perp$, the
implicit function theorem applied to the component of $f'$ in $(\ker A)^\perp$ shows that
the critical points of $f$ near zero lie on a $C^1$ graph over $\ker A$. This graph coincides
with $\psi^{-1}(\mathcal K)$ near zero, since $\psi^{-1}(\mathcal K)$ is contained in it and has
the same dimension. Hence the critical set of $f$ near zero is a manifold of dimension
$\dim\ker A$ containing zero in its interior, and \cite[Theorem~2.2(2)]{FM} gives
$|f(x)-f(0)|^{1/2}\le C\norm{f'(x)}$.

In either case, since $\psi'(x)v\in T_\bu\Mset$ and $\psi'$ is locally bounded,
the chain rule and \eqref{eq:gfun} give
\[
 |f'(x)[v]|=|g(\bu)[\psi'(x)v]|
 \le\norm{g(\bu)}_{\Vs^*}\norm{\psi'(x)v}_{\Vs}
 \le C_\psi\norm{g(\bu)}_{\Vs^*}\norm v.
\]
Taking the supremum over $\norm v\le1$ gives
$\norm{f'(x)}\le C_\psi\norm{g(\bu)}_{\Vs^*}$.
Thus \eqref{eq:LS} holds with $\theta=1/2$, and Proposition~\ref{prop:conv}
gives the stated rates.
\end{proof}

\section{Application to the Gross--Pitaevskii and Kohn--Sham models}\label{sec:extensions}
We now specialize the convergence results of Section~\ref{sec:convergence} to
the coupled GP and KS models.
In this section, $M$, $\mathsf S$, and $E_h$ denote the original mass
matrix and stiffness matrix in \eqref{eq:MS} and the original discrete energy
in \eqref{eq:GP-energy} or \eqref{eq:discrete-KS-energy}, before the rescaling
\eqref{eq:scaling} for GP.

\subsection{Coupled Gross--Pitaevskii model}\label{sec:oblique}
Throughout this subsection, we take $\K=\R$ and consider the coupled GP
energy \eqref{eq:GP-energy} on $\mathcal M_{{\rm GP},h}$ in \eqref{eq:discrete-constraints},
with $M=\operatorname{diag}(w_a)$, $V_{j,a}\ge0$, and $\mathsf B=(\kappa_{ij})\succ0$.
Recall that $(v,w)_h=v^TMw$. With the scaling \eqref{eq:scaling}, we have
\begin{equation}\label{eq:ON}
 \norm v_h^2=(v,v)_h,\qquad
 \norm U_h^2=\sum_{j=1}^p\norm{u_j}_h^2=N_*\norm U_H^2.
\end{equation}
We write the energy and define the nodal density vector by
\begin{equation}\label{eq:ob-energy}
 E_h(U)=\tfrac12\sum_j u_j^T\mathsf Su_j+F_{{\rm GP},h}(U),
 \qquad r_a(U)=(u_{1,a}^2,\ldots,u_{p,a}^2)^T,
\end{equation}
where $F_{{\rm GP},h}$ consists of the trap and interaction terms of
$E_{{\rm GP},h}$ in \eqref{eq:GP-energy}.
The interaction term in $F_{{\rm GP},h}$ is
$\tfrac14\sum_a w_a r_a(U)^T\mathsf B r_a(U)$.
The condition $V_{j,a}\ge0$ loses no generality, since a constant shift
of a trap changes $E_h$ only by a constant on $\mathcal M_{{\rm GP},h}$, and
$\mathsf B\succ0$ makes the interaction energy convex in the densities while
still allowing attractive cross interactions, e.g., the test of
Section~\ref{sec:numGP3d} has $\kappa_{12}<0$ and $\kappa_{23}<0$.
For convergence to the ground state we also assume \ref{as:monotone},
which is the monotonicity used for
scalar GP~\cite[Assumption~2.1]{GPE}.
Under these conditions there is a unique positive discrete ground state
$U_{\rm GS}$, and it is the only nonnegative critical point
(Lemma~\ref{lem:ob-ground}), so nonnegativity of the iterates selects the
global minimizer.

\emph{Component formulas and step bounds.}
The effective potential, Hamiltonian, multipliers, and projected gradient
for $U\in\mathcal M_{{\rm GP},h}$ are
\begin{equation}\label{eq:ob-residual}
 \begin{gathered}
 q_j(U)_a=V_{j,a}+\sum_i\kappa_{ij}u_{i,a}^2,\qquad
 H_j(U)=-\Delta_h+\operatorname{diag}(q_j(U)),\\
 \lambda_j(U)=N_j^{-1}(u_j,H_j(U)u_j)_h,\qquad
 \Lambda(U)=\operatorname{diag}(\lambda_j(U)),\qquad
 [g_h(U)]_j=H_j(U)u_j-\lambda_j(U)u_j.
 \end{gathered}
\end{equation}
For $Z$ with nonzero columns, the componentwise form of \eqref{eq:algorithm} is
\begin{equation}\label{eq:ob-dys}
 \left\{
 \begin{aligned}
 &u_j=z_j/s_j,\qquad s_j=\norm{z_j}_h/\sqrt{N_j},\\
 &x_j=(I-\gamma\Delta_h)^{-1}[2u_j-z_j-\gamma q_j(U)\mathbin{\odot}u_j],\\
 &z_j^+=z_j+x_j-u_j,
 \end{aligned}
 \right.
\end{equation}
where $\odot$ denotes entrywise multiplication, and the normalization factors
$s_j$ give $Z=US_Z$ with $S_Z=\operatorname{diag}(s_j)$.
With the scaling \eqref{eq:scaling}, the multiplier $\Lambda(U)$ and the projected
gradient $g_h(U)$ in \eqref{eq:explicit-multiplier} are given by \eqref{eq:ob-residual}, and
the positive definite factor $P_Z$ in \eqref{eq:polar} is $S_Z$.

We use the scaling \eqref{eq:scaling}, with $N_*=\min_jN_j$,
$n_j=N_j/N_*$ and $E_o=E_h/N_*$. Since $F_{{\rm GP},h}\ge0$, we can take
$F_{\min}=0$ in \eqref{eq:c1B} and thus $c_1=2E_0$ for $E_0>E_o(U^0)$. We define
\begin{equation}\label{eq:ob-constants}
 n_{\rm tot}=\sum_jn_j,\quad U_{\max}=\frac{\sum_j N_j}{\min_a w_a},
 \quad V_{\max}=\max_{j,a}V_{j,a},\quad b=\norm{\mathsf B}_{\op},\quad
 Q_{\max}=V_{\max}+bU_{\max}.
\end{equation}
For $U\in\mathcal B$ in \eqref{eq:c1B}, the scaling \eqref{eq:scaling} gives
$\sum_a(w_a/N_*)\sum_j u_{j,a}^2=\norm U_H^2\le n_{\rm tot}$, so
$\sum_j u_{j,a}^2\le U_{\max}$ at each node. Let
$D_a=\operatorname{diag}(u_{1,a},\ldots,u_{p,a})$. Since
$|r_a|\le\sum_j u_{j,a}^2$ and $\norm{D_a}_\op^2=\max_j u_{j,a}^2$,
we have $|q_j(U)_a|\le Q_{\max}$ and the nodal interaction Hessian satisfies
\[
 \norm{\operatorname{diag}(\mathsf B r_a)+2D_a\mathsf B D_a}_\op
 \le b|r_a|+2b\norm{D_a}_\op^2\le3bU_{\max}.
\]
The scaled energy and the discrete $L^2$ inner product have the same
weights $w_a/N_*$. Summing over $a$ and using the Cauchy--Schwarz
inequality with these weights gives
$\norm{F_h'(U)}\le Q_{\max}\norm U_H$ and
$\norm{F_h''(U)}\le V_{\max}+3bU_{\max}$ for the scaled $F_h$.
Hence \eqref{eq:kato}--\eqref{eq:gradbound} hold with
\begin{equation}\label{eq:ob-data}
 C_{F''}=\max\{1,L_{F'}\},\qquad
 L_{F'}=V_{\max}+3bU_{\max},\qquad c_2=Q_{\max}\sqrt{n_{\rm tot}}.
\end{equation}
Let $c_R$ and $\gamma_*$ be defined by \eqref{eq:cR} with $c_1=2E_0$ and the
constants in \eqref{eq:ob-data}. With
$\norm{\Lambda(U)}_n^2=\sum_j n_j\lambda_j(U)^2$, we set
\begin{equation}\label{eq:gp-step}
 \gamma_{\rm GP}:=\min\left\{\gamma_*,
       \frac{E_0-E_o(U^0)}{\norm{\Lambda(U^0)}_n^2}\right\},
 \qquad C_s=c_R+c_1+c_2,\qquad
 \Lambda_d=\max_a\frac{\mathsf S_{aa}}{w_a},
\end{equation}
and
\begin{equation}\label{eq:gp-positive-step}
 \gamma_{\rm pos}:=
 \min\left\{\frac1{2(Q_{\max}+C_s)},\,
 \frac1{Q_{\max}+\sqrt{Q_{\max}^2+2C_s\Lambda_d}}\right\},
 \qquad
 \gamma_{\rm GS}:=\min\{\gamma_{\rm GP},\gamma_{\rm pos}\}.
\end{equation}
The convention in \eqref{eq:gammastar} applies when $\Lambda(U^0)=0$.

\begin{theorem}[Convergence for coupled GP]\label{thm:ob-critical}
For the real model \eqref{eq:ob-energy} with $V_{j,a}\ge0$ and
$\mathsf B\succ0$, any initial guess $U^0\in\mathcal M_{{\rm GP},h}$, and any $E_0>E_o(U^0)$, where
$E_o=E_h/N_*$ and $N_*=\min_jN_j$, the DYS iterates with $Z^0=U^0$ have the
following properties.
\begin{enumerate}[label=(\roman*)]
\item For any fixed $0<\gamma\le\gamma_{\rm GP}$ in \eqref{eq:gp-step},
the projected iterates converge to a constrained critical point $U^*$.
The Lyapunov function is nonincreasing and the auxiliary sequence has
finite length and converges to $U^*(I-\gamma\Lambda(U^*))$.
\item Suppose $U^0$ is entrywise nonnegative and \ref{as:monotone} holds.
For any fixed $0<\gamma\le\gamma_{\rm GS}$ in \eqref{eq:gp-positive-step},
the iterates $U^k$ and $Z^k$ are strictly positive for $k\ge1$.
The limit $U^*$ is the unique nonnegative discrete ground state
$U_{\rm GS}$, which is strictly positive. Both sequences converge
eventually R-linearly and the Lyapunov gap converges eventually Q-linearly.
\end{enumerate}
\end{theorem}
 \begin{proof}[Proof of Theorem~\ref{thm:ob-critical}(i)]
Since the scaled GP energy is a polynomial, \ref{as:C2} holds and
\eqref{eq:LS} holds at
every constrained critical point by Lemma~\ref{lem:KL-lift}. As shown before \eqref{eq:ob-data}, the bounds
\eqref{eq:kato}--\eqref{eq:gradbound} hold with the constants in \eqref{eq:ob-data}, so
$\gamma\le\gamma_{\rm GP}$ in \eqref{eq:gp-step} is the step-size condition
\eqref{eq:gammastar} for the scaled energy. The assertions
follow from Theorem~\ref{thm:A}(i)--(iii) with \eqref{eq:gp-step} and
Proposition~\ref{prop:conv}.
\end{proof}

\emph{Positivity and ground-state identification.}
For $\gamma\le\gamma_{\rm GP}$, Theorem~\ref{thm:A}(i) and
Lemma~\ref{lem:energy-derivative-bounds} give
$\norm{R_\gamma(Z^k)}_n\le c_R\gamma$ and
$\norm{\Lambda(U^k)}_n\le c_1+c_2$.
Since $S_{Z^k}-I=R_\gamma(Z^k)-\gamma\Lambda(U^k)$ by \eqref{eq:residual} and $n_j\ge1$,
we have $|s_j^k-1|\le\norm{S_{Z^k}-I}_n\le(c_R+c_1+c_2)\gamma=C_s\gamma$ with
$C_s$ as defined in \eqref{eq:gp-step}. Under the assumptions on $\mathsf S$ in
Theorem~\ref{thm:ob-critical}(ii),
$(I-\gamma\Delta_h)^{-1}=(M+\gamma\mathsf S)^{-1}M$ is entrywise
positive by the irreducible Stieltjes-matrix
argument~\cite[proof of Lemma~2.2(ii)]{GPE}.

\begin{lemma}[Preservation of positivity]\label{lem:ob-positive}
Suppose \ref{as:monotone} holds. Consider one step of \eqref{eq:ob-dys} from $Z=US_Z$. If
$U\in\mathcal M_{{\rm GP},h}$ is entrywise nonnegative,
$|s_j-1|\le C_s\gamma$, and
\begin{equation}\label{eq:ob-positive-step}
 \gamma(Q_{\max}+C_s)\le\tfrac12,\qquad
 \gamma Q_{\max}+C_s\gamma^2\Lambda_d\le\tfrac12,
\end{equation}
or equivalently $0<\gamma\le\gamma_{\rm pos}$ in \eqref{eq:gp-positive-step},
with $Q_{\max}$, $C_s$, and $\Lambda_d$ as defined in \eqref{eq:ob-constants}
and \eqref{eq:gp-step},
then \eqref{eq:ob-dys} gives $Z^+>0$ entrywise.
\end{lemma}

\begin{proof}
We adapt the positivity argument of \cite[Lemma~4.4]{GPE}, allowing the
normalization factors $s_j$ to lie on either side of one.
Write $A_\gamma=I-\gamma\Delta_h$ and fix $j$. Substituting $z_j=s_ju_j$ into
\eqref{eq:ob-dys} gives
\[
 z_j^+=(s_j-1)u_j+
 A_\gamma^{-1}[(2-s_j-\gamma q_j(U))\mathbin{\odot}u_j].
\]
If $s_j\ge1$, then $z_j^+>0$, because the first term is nonnegative and the
bracket is at least $u_j/2$, a nonzero nonnegative vector, since
$s_j\le1+C_s\gamma$, $|q_j(U)_a|\le Q_{\max}$ by the argument before
\eqref{eq:ob-data}, which uses only $\norm U_H^2\le n_{\rm tot}$, and
$\gamma(Q_{\max}+C_s)\le\tfrac12$ by
\eqref{eq:ob-positive-step}.
If $s_j\le1$, applying $A_\gamma$ to this expression gives
\[
 A_\gamma z_j^+=u_j-\gamma q_j(U)\mathbin{\odot}u_j
                      +\gamma(1-s_j)\Delta_hu_j.
\]
Since $\mathsf S_{ab}\le0$ for $a\ne b$ and $u_j\ge0$, we have
$(-\Delta_hu_j)_a\le\Lambda_d u_{j,a}$.
The right side is therefore at least
$(1-\gamma Q_{\max}-C_s\gamma^2\Lambda_d)u_j\ge u_j/2$, where we used
$0\le1-s_j\le C_s\gamma$ and the second condition in \eqref{eq:ob-positive-step}.
Since $A_\gamma^{-1}$ is entrywise positive under \ref{as:monotone}, as stated before
the lemma, this proves the assertion in both cases.
\end{proof}

\begin{remark}[Mesh dependence]
The threshold $\gamma_{\rm GS}$ is a sufficient one, built from
worst-case bounds such as $U_{\max}$ in \eqref{eq:ob-constants}, and it scales with the mesh size $h$
as follows.
On quasi-uniform meshes with $\min_a w_a\asymp h^d$ and $\Lambda_d\asymp h^{-2}$,
fix the model data and the positive energy margin $E_0-E_o(U^0)$. For bounded
traps $V_j$ and bounded initial energies, $Q_{\max},C_s\asymp h^{-d}$ and
$\gamma_*\asymp h^d$. For any $U\in\mathcal M_{{\rm GP},h}$, we have
\[
 \norm{\Lambda(U)}_n\le\sum_jn_j|\lambda_j(U)|
 \le\frac{4b}{\lambda_{\min}(\mathsf B)}E_o(U),
\]
where the first inequality uses $n_j\ge1$, and the second follows from
\eqref{eq:ob-energy}, \eqref{eq:ob-residual}, $V_{j,a}\ge0$, and
$\sum_j|(\mathsf Br_a)_j|u_{j,a}^2\le b\,r_a^Tr_a
\le b\lambda_{\min}(\mathsf B)^{-1}r_a^T\mathsf Br_a$ at each node. Hence the
quotient in \eqref{eq:gp-step} is bounded away from zero, and
$\gamma_{\rm GP}\asymp h^d$.
Thus \eqref{eq:gp-positive-step} gives $\gamma_{\rm GS}\asymp\min\{h^d,h^{1+d/2}\}$,
of orders $h^{3/2}$, $h^2$, and $h^3$ for $d=1,2,3$. Under the same energy
assumption, the scalar proof uses sharper Sobolev estimates and gives
a threshold of order $h$~\cite[Remark~3.3]{GPE}.

The constant initial guess of Section~\ref{sec:numGP3d} has finite
energy on each fixed grid, so one can choose $E_0>E_o(U^0)$ there, but its
energy is not bounded under refinement. Across grids, the boundary
differences give kinetic energy of order $h^{-1}$, with bounded trap and
interaction energies. In three dimensions the scalar threshold is of order
$h^2$~\cite[Remark~3.3]{GPE}. For a fixed energy margin in the coupled proof,
$E_0$ and $\norm{\Lambda(U^0)}_n$ grow like $h^{-1}$, giving an initialization
bound of order $h^2$ in \eqref{eq:gp-step}. The estimates based on $U_{\max}$ give
$\gamma_{\rm GP}\asymp\gamma_{\rm GS}\asymp h^3$.
\end{remark}

\begin{lemma}[The positive critical point is the ground state]\label{lem:ob-ground}
For the coupled GP model \eqref{eq:ob-energy}, suppose \ref{as:monotone} holds. Then $E_h|_{\mathcal M_{{\rm GP},h}}$ has a unique
componentwise nonnegative minimizer $U_{\rm GS}$, which is strictly
positive. Every nonnegative critical point equals $U_{\rm GS}$.
Its constrained Hessian on the real tangent space is positive definite,
and every real minimizer differs from $U_{\rm GS}$ only by independent
overall signs of its components.
\end{lemma}

\begin{proof}
Since $\mathcal M_{{\rm GP},h}$ is compact and $E_h$ is continuous, a minimizer
$U$ of $E_h$ on $\mathcal M_{{\rm GP},h}$ exists. As in~\cite[Section~3]{CLLZ2},
the entrywise absolute value $|U|$ is also a minimizer. Indeed, for any $v\in\R^N$,
we have $|v|^T\mathsf S|v|\le v^T\mathsf S v$ since the diagonal terms agree and
$\mathsf S_{ab}|v_av_b|\le\mathsf S_{ab}v_av_b$ for $a\ne b$ by
\ref{as:monotone}. The masses in \eqref{eq:discrete-constraints} and the trap and
interaction terms in \eqref{eq:GP-energy} depend only on the squares of the nodal
values. Thus $|U|\in\mathcal M_{{\rm GP},h}$ and $E_h(|U|)\le E_h(U)$, so $|U|$ is a
nonnegative minimizer, and in particular a nonnegative constrained critical point.

Let $U\ge0$ be any constrained critical point, and let $\lambda_j=\lambda_j(U)$.
For each $j$, $g_h(U)=0$ and \eqref{eq:ob-residual} give $H_j(U)u_j=\lambda_j u_j$,
with $u_j\ne0$ since $\norm{u_j}_h^2=N_j>0$. We adapt the scalar GP argument
in~\cite[Appendix~A.3]{GPE}. Since $q_j(U)$ may take negative values, we shift
$H_j(U)$ and define $A=cI-H_j(U)$ with a constant $c>\max_a(H_j(U))_{aa}$. By
\eqref{eq:MS} and \eqref{eq:ob-residual}, the off-diagonal entries of $A$ are
$-\mathsf S_{ab}/w_a$, which are nonnegative by \ref{as:monotone}, and its diagonal
entries are positive by the choice of $c$, so $A$ is entrywise nonnegative. It is irreducible since the
graph in \ref{as:monotone} is connected. Since
$MA=cM-\mathsf S-M\operatorname{diag}(q_j(U))$ is symmetric, $A$ is self-adjoint with
respect to $(\cdot,\cdot)_h$, so its eigenvalues are real and its eigenvectors for
distinct eigenvalues are orthogonal with respect to $(\cdot,\cdot)_h$. By the
Perron--Frobenius theorem, the largest eigenvalue of $A$ is simple with
an eigenvector $z>0$. We have $(z,u_j)_h>0$ since $z>0$, $u_j\ge0$, and $u_j\ne0$.
Since $Au_j=(c-\lambda_j)u_j$, the orthogonality implies that $c-\lambda_j$ is the
largest eigenvalue of $A$. Since this eigenvalue is simple, $u_j$ is a positive
multiple of $z$. Thus $u_j>0$, and $\lambda_j$ is the smallest eigenvalue of
$H_j(U)$, which is simple.

For any $v\in\R^N$, \eqref{eq:MS} and \eqref{eq:ob-residual} give
$(v,(H_j(U)-\lambda_jI)v)_h=v^T\mathsf Sv+\sum_aw_a(q_j(U)_a-\lambda_j)v_a^2$. Row $a$
of $M(H_j(U)-\lambda_jI)u_j=0$ gives
$w_a(q_j(U)_a-\lambda_j)=-(\mathsf S u_j)_a/u_{j,a}$, where $u_{j,a}>0$. Substituting
this, we obtain $\sum_{a,b}\mathsf S_{ab}\bigl(v_av_b-v_a^2u_{j,b}/u_{j,a}\bigr)$, in
which the terms with $a=b$ vanish. Since $\mathsf S$ is symmetric,
pairing the $(a,b)$ and $(b,a)$ terms gives the discrete ground state
representation
\begin{equation}\label{eq:ob-ground-transform}
 (v,(H_j(U)-\lambda_j I)v)_h
 =\sum_{a<b}(-\mathsf S_{ab})u_{j,a}u_{j,b}
 \left(\frac{v_a}{u_{j,a}}-\frac{v_b}{u_{j,b}}\right)^2\ge0.
\end{equation}
The inequality holds since $\mathsf S_{ab}\le0$ for $a\ne b$ by \ref{as:monotone}
and $u_j>0$. Equality holds if and only if $v_a/u_{j,a}=v_b/u_{j,b}$ whenever
$\mathsf S_{ab}<0$. Since the graph in \ref{as:monotone} is connected, this holds if
and only if $v_a/u_{j,a}$ does not depend on $a$, i.e.,
$v\in\operatorname{span}\{u_j\}$. For $H_j(U)v=\mu v$ with $v\ne0$, the left-hand
side of \eqref{eq:ob-ground-transform} is $(\mu-\lambda_j)\norm v_h^2$, which
also shows that $\lambda_j$ is the smallest eigenvalue of $H_j(U)$ and is simple.

For any $Y\in\mathcal M_{{\rm GP},h}$, we denote $\delta r_a=r_a(Y)-r_a(U)$. By
\eqref{eq:GP-energy} and \eqref{eq:ob-energy}, the trap term of $F_{{\rm GP},h}(U)$ is
$\tfrac12\sum_{a,j}w_aV_{j,a}u_{j,a}^2$, which is linear in $r_a(U)$, and the
interaction term is $\tfrac14\sum_aw_ar_a(U)^T\mathsf Br_a(U)$. Since $\mathsf B$ is
symmetric and
$q_j(U)_a=V_{j,a}+(\mathsf B r_a(U))_j$ by \eqref{eq:ob-residual}, expanding the
interaction term at $r_a(U)$ gives
\[
 F_{{\rm GP},h}(Y)-F_{{\rm GP},h}(U)
 =\tfrac12\sum_{a,j}w_a q_j(U)_a(y_{j,a}^2-u_{j,a}^2)
  +\tfrac14\sum_a w_a\,\delta r_a^T\mathsf B\delta r_a.
\]
By \eqref{eq:MS} and \eqref{eq:ob-residual}, we have
$(v,H_j(U)v)_h=v^T\mathsf Sv+\sum_aw_aq_j(U)_av_a^2$ for any $v\in\R^N$. Adding the
kinetic terms of \eqref{eq:ob-energy} to the identity above therefore turns its first
sum into $\tfrac12\sum_j[(y_j,H_j(U)y_j)_h-(u_j,H_j(U)u_j)_h]$. Since
$(u_j,H_j(U)u_j)_h=\lambda_j N_j$ by \eqref{eq:ob-residual} and
$N_j=\norm{y_j}_h^2$ by \eqref{eq:discrete-constraints}, we obtain
\begin{equation}\label{eq:ob-gap}
 E_h(Y)-E_h(U)
 =\tfrac12\sum_j(y_j,(H_j(U)-\lambda_jI)y_j)_h
   +\tfrac14\sum_a w_a\,\delta r_a^T\mathsf B\delta r_a\ge0.
\end{equation}
The inequality follows from \eqref{eq:ob-ground-transform} and
$\mathsf B\succ0$. Thus every nonnegative constrained critical point $U$ is a
minimizer of $E_h$ on $\mathcal M_{{\rm GP},h}$. If $E_h(Y)=E_h(U)$, then every term
in the first sum of \eqref{eq:ob-gap} vanishes, so
$y_j\in\operatorname{span}\{u_j\}$ by the equality case of
\eqref{eq:ob-ground-transform}, and $y_j=\pm u_j$ since
$\norm{y_j}_h^2=\norm{u_j}_h^2=N_j$. Hence every minimizer differs from $U$ only by
the signs of its components, and $U$ is the only nonnegative minimizer. For any other
nonnegative constrained critical point $U'$, the same argument shows that $U'$ is a
minimizer, so $U'=U$. Together with the existence of a nonnegative minimizer shown
above, this proves that the nonnegative minimizer $U_{\rm GS}$ is unique and strictly
positive, and that every nonnegative constrained critical point equals $U_{\rm GS}$.

Finally, let $U=U_{\rm GS}$ and let $\Xi=(\xi_j)_j\ne0$ be tangent at $U$.
With $D_a=\operatorname{diag}(u_{1,a},\ldots,u_{p,a})$ and
$\Xi_a=(\xi_{1,a},\ldots,\xi_{p,a})^T$, we have $r_a'(U)[\Xi]=2D_a\Xi_a$.
Differentiating \eqref{eq:ob-energy} twice and using \eqref{eq:ob-residual}, we obtain
the constrained Hessian quadratic form
\[
 E_h''(U)[\Xi,\Xi]-\sum_j\lambda_j\norm{\xi_j}_h^2
 =\sum_j(\xi_j,(H_j(U)-\lambda_j I)\xi_j)_h
   +2\sum_a w_a(D_a\Xi_a)^T\mathsf B(D_a\Xi_a).
\]
By \eqref{eq:ob-ground-transform} and $\mathsf B\succ0$, both sums on the right are
nonnegative. If the first vanishes, then $\xi_j\in\operatorname{span}\{u_j\}$ for
every $j$ by the equality case of \eqref{eq:ob-ground-transform}. Since
$(u_j,\xi_j)_h=0$ by \eqref{eq:tangent}, this would give $\Xi=0$. Thus the constrained
Hessian is positive definite. By \eqref{eq:ON}, the scaling \eqref{eq:scaling} divides both the
energy and the inner product by $N_*$ and hence leaves the Hessian operator unchanged.
\end{proof}

\begin{remark*}[Complex-valued ground states]
Under \ref{as:monotone}, $V_{j,a}\ge0$, and $\mathsf B\succ0$, allowing complex-valued $U$
in \eqref{eq:GP-energy} does not change the ground state energy. Indeed, for
$v\in\mathbb C^N$, \ref{as:monotone} and
$\operatorname{Re}(\overline{v_a}v_b)\le |v_a||v_b|$ give
$|v|^T\mathsf S|v|\le v^*\mathsf S v$. Taking absolute values preserves the
masses and the trap and interaction terms, so $E_h(|U|)\le E_h(U)$.
Thus for any complex minimizer $U$, $|U|=U_{\rm GS}>0$ by Lemma~\ref{lem:ob-ground}, and equality requires
$u_{j,a}$ and $u_{j,b}$ to have the same phase whenever $\mathsf S_{ab}<0$.
By connectivity, the complex ground states are precisely
$U_{\rm GS}\operatorname{diag}(e^{i\theta_1},\ldots,e^{i\theta_p})$, $\theta_j\in\R$.
For the continuous two-component model without rotation,
see~\cite[Theorem~1.3(2)]{ANS}. We take $\K=\R$ in this subsection to
study positivity of the iterates in Theorem~\ref{thm:ob-critical}(ii) and to
exclude the phase directions along which the constrained Hessian at $U_{\rm GS}$
vanishes.
\end{remark*}

\begin{proof}[Proof of Theorem~\ref{thm:ob-critical}(ii)]
We follow~\cite{HP} in using positivity
to identify the ground state.
For scalar GP, one induction established positivity and the radial and
Lyapunov bounds~\cite[Eq.~(5.1)]{GPE}. Here $\gamma\le\gamma_{\rm GP}$
by \eqref{eq:gp-positive-step}, so Theorem~\ref{thm:A}(i) and
Lemma~\ref{lem:energy-derivative-bounds} give
$1-C_s\gamma\le s_j^k\le1+C_s\gamma$ for all $j,k$, independently of the
signs of the iterates.

We prove positivity by induction, starting from $U^0\ge0$. Suppose $U^k\ge0$.
Since $\gamma\le\gamma_{\rm pos}$, Lemma~\ref{lem:ob-positive} gives
$Z^{k+1}>0$, and hence $u_j^{k+1}=z_j^{k+1}/s_j^{k+1}>0$ for every $j$.
Thus $Z^k,U^k>0$ for $k\ge1$.
All accumulation points of $U^k$ are
therefore nonnegative. They are critical by Theorem~\ref{thm:A}(iii), and
Lemma~\ref{lem:ob-ground} identifies each with $U_{\rm GS}$.
Compactness gives convergence of $U^k$, and Theorem~\ref{thm:A}(iii)
gives the limit of the auxiliary iterates $Z^k$.

The ground-state Hessian is positive definite on the real tangent space
by Lemma~\ref{lem:ob-ground}. The linear rates follow from
Theorem~\ref{thm:rate}(i).
\end{proof}

\subsection{Kohn--Sham model}\label{sec:KS}
We use the Kohn--Sham density functional model~\cite{KS65} with a
spin-unpolarized local-density approximation (LDA) for exchange and
correlation~\cite[Section~2.2]{LinLuES}.
The convergence theorem of this subsection holds for Dirac exchange with or
without a correlation term which is real analytic at positive densities and
regularized below a small density, and the density is allowed to vanish. This
includes the regularized PW92 correlation of Remark~\ref{rem:PW92}, so the
theorem applies to the LDA energy used in the experiments of
Section~\ref{sec:numerics}.
At the quadrature point $x_a$ of weight $w_a>0$, let $y_a\in\K^p$ be the vector of
the values of the $p$ spatial orbitals. Set $\rho_a=\sum_{j=1}^p|y_{a,j}|^2$
and let $n_a=f\rho_a$ be the electron density for common occupation $f$.
The discrete electronic energy divided by $f$ is
\begin{equation}\label{eq:KS}
 E_h(\bu)=\sum_{j=1}^p u_j^*\bigl(\tfrac12\mathsf S+B_{\rm nl}\bigr)u_j
 +\sum_a w_a\Bigl(V_{{\rm loc},a}\rho_a
   +\tfrac f2\rho_a(A_h\rho)_a+\tfrac1f e_{\rm xc}(n_a)\Bigr).
\end{equation}
We minimize $E_h$ over $\St=\mathcal M_{{\rm KS},h}$ in \eqref{eq:discrete-constraints}, defined by
$\bu^*M\bu=I_p$.
For nodal quadrature the energy reduces to \eqref{eq:discrete-KS-energy}.
We take $f=2$ in the experiments.
The local potential $V_{\rm loc}$ and Hermitian nonlocal matrix
$B_{\rm nl}$ come from separable dual-space Gaussian
pseudopotentials~\cite{GTH} with the parameters in~\cite[Table~I]{HGH}. The discrete
Poisson map $A_h$ is self-adjoint with respect to the quadrature inner product
$\sum_a w_a f_a g_a$ and gives
the Hartree potential. The nuclei are fixed, so their mutual
interaction contributes an additive constant to the total energy.
Plane-wave discretizations of periodic Kohn--Sham LDA are analyzed
in~\cite[Section~4]{CCMPlaneWave}, and spectral finite elements with
Gauss--Lobatto quadrature for pseudopotential Kohn--Sham calculations
are benchmarked in~\cite{MotamarriDFTFE}.
Section~\ref{sec:numerics}
specifies the basis and Poisson boundary data for each experiment.

The exchange--correlation energy per unit volume is
\begin{equation}\label{eq:exc}
 \begin{gathered}
 e_{\rm xc}(n)=e_{\rm x}(n)+\widetilde e_{\rm c}(n),\qquad
 e_{\rm x}(n)=-c_{\rm x}n^{4/3},\qquad c_{\rm x}=\tfrac34(3/\pi)^{1/3},\\
 \widetilde e_{\rm c}(n)=
 \begin{cases}R(n),&0\le n<n_0,\\ e_{\rm c}(n),&n\ge n_0,\end{cases}
 \end{gathered}
\end{equation}
where $e_{\rm x}$ is the Dirac exchange~\cite{Dirac1930} and
$\widetilde e_{\rm c}$ is the correlation term.
Here $e_{\rm c}$ is any function that is real analytic on $(0,\infty)$,
$n_0>0$ is a small density, and $R$ is the unique polynomial of degree at most
three with $R(0)=0$ that matches $e_{\rm c}$ and its first two derivatives at
$n_0$, so that
$\widetilde e_{\rm c}$ is twice continuously differentiable on $[0,\infty)$.
We use the PW92 correlation of Remark~\ref{rem:PW92} in the experiments and also consider
exchange alone, which is the case $e_{\rm c}=0$ with $\widetilde e_{\rm c}=0$.

\begin{remark}[Regularized PW92 correlation]\label{rem:PW92}
The Perdew--Wang (PW92) correlation~\cite[Eq.~(10) and Table~I]{PW92}
parametrizes the correlation energy per electron of the uniform electron gas using
Ceperley--Alder Monte Carlo data. For the unpolarized gas at $n>0$, let
$r_s=(3/(4\pi n))^{1/3}$ be the radius of a sphere containing one
electron on average, in atomic units. The correlation energy per unit
volume is $e_{\rm c}(n)=n\varepsilon_{\rm c}(r_s)$, where
\[
 \varepsilon_{\rm c}(r_s)=-2A(1+\alpha_1r_s)\log\bigl(1+1/Q(r_s)\bigr),\qquad
 Q(r_s)=2A(\beta_1r_s^{1/2}+\beta_2r_s+\beta_3r_s^{3/2}+\beta_4r_s^2).
\]
We use $A=0.031091$, $\alpha_1=0.21370$, and
$(\beta_1,\beta_2,\beta_3,\beta_4)=(7.5957,3.5876,1.6382,0.49294)$.
This expression is analytic for $n>0$, so it is an example of
$e_{\rm c}$ in \eqref{eq:exc}.
The analysis uses that the correlation term is $C^2$ in
the orbital values, including at zero density, and that the energy has a
real analytic lifting as defined in \eqref{eq:KL-lift}. The continuation in
\eqref{eq:exc} below a small density $n_0$ ensures the $C^2$ regularity and
allows the real analytic lifting constructed in Appendix~\ref{app:lift-xc}.
The experiments use $n_0=10^{-14}$ in atomic units.
\end{remark}

\emph{Regularity and step-size bound.}
In the unified formulation $\bu$ is one block with mass one per
orbital, and $F_h$ contains all terms in \eqref{eq:KS} except the kinetic energy.
The potential terms are quadratic in the orbital coefficients, the
Hartree term is quartic, and the exchange--correlation term is
$\sum_a w_a G(y_a)$ with
\begin{equation}\label{eq:G}
 G(y)=f^{-1}e_{\rm xc}(f|y|^2),\qquad y\in\K^p,
\end{equation}
where $y_{a,j}=\ell_a(u_j)$ with the same $\K$-linear functional
$\ell_a$ for all $j$.
We first verify \ref{as:C2}.
For exchange alone, \eqref{eq:exc} and \eqref{eq:G} give
$G(y)=-c_{\rm x}f^{1/3}|y|^{8/3}$. In real and
imaginary coordinates,
\[
 \norm{G'(y)}=\tfrac83c_{\rm x}f^{1/3}|y|^{5/3},\qquad
 \norm{G''(y)}_{\op}\le\tfrac{40}{9}c_{\rm x}f^{1/3}|y|^{2/3}
 \qquad (y\ne0).
\]
The powers of $|y|$ in $G$ and $G'$ give $G'(0)=G''(0)=0$.
The Hessian bound gives continuity at zero, so $G\in C^2$
for exchange alone. The correlation term of $G$ is
$f^{-1}\widetilde e_{\rm c}(f|y|^2)$, which is the composition of the twice
continuously differentiable function $\widetilde e_{\rm c}$ in \eqref{eq:exc} with a
polynomial in the real and imaginary coordinates of $y$. Thus
$G\in C^2(\K^p;\R)$ for every $e_{\rm xc}$ in \eqref{eq:exc}, and the finite
quadrature sum and polynomial terms
give $F_h\in C^2(H;\R)$. Given $\bu^0\in\St$ and
$\delta=E_0-E_h(\bu^0)>0$, let $\gamma_*$ be as defined in
\eqref{eq:cR}. The upper bound in \eqref{eq:gammastar}
then becomes
\begin{equation}\label{eq:ks-step}
 \gamma_{\rm KS}:=\min\left\{\gamma_*,
                  \frac{\delta}{\norm{\Lambda(\bu^0)}_n^2}\right\},
\end{equation}
where $\Lambda(\bu^0)$ is as defined in \eqref{eq:explicit-multiplier}.
The quotient is $+\infty$ when $\Lambda(\bu^0)=0$.

Part (i) of the following theorem holds also when the limit is a degenerate critical point, and it gives
convergence of the orbitals themselves, not only of the subspace they span.
The inequality \eqref{eq:LS} is proven in Appendix~\ref{app:KL} by a real
analytic lifting of the exchange--correlation energy \eqref{eq:exc}. For any other
exchange--correlation energy $e_{\rm xc}$ in \eqref{eq:G}, the conclusions of the
theorem hold whenever $G\in C^2(\K^p;\R)$ and \eqref{eq:LS} holds at every
constrained critical point.

\begin{theorem}[Convergence for KS]\label{thm:KS-linear-rate}
For the discrete model \eqref{eq:KS} with the exchange--correlation energy
\eqref{eq:exc}, i.e., Dirac exchange alone or with a regularized correlation term
such as the PW92 correlation of Remark~\ref{rem:PW92}, any initial guess
$\bu^0\in\St$, any
$E_0>E_h(\bu^0)$, and any fixed step
$0<\gamma\le\gamma_{\rm KS}$ in \eqref{eq:ks-step}, the DYS iterates with
$\bz^0=\bu^0$ have the following properties.
\begin{enumerate}[label=(\roman*)]
\item The whole sequence of projected iterates converges to a
constrained critical point $\bar\bu$. The auxiliary sequence has finite length and
converges to $\bar\bu(I-\gamma\Lambda(\bar\bu))$.
\item If the constrained Hessian at $\bar\bu$ is invertible as a real
operator on the horizontal tangent space
$\{\xi\in\K^{N\times p}:\bar\bu^*M\xi=0\}$, both iterate sequences
converge eventually R-linearly and the Lyapunov gap converges eventually
Q-linearly.
\end{enumerate}
\end{theorem}

As shown in the proof of part (ii), the constrained Hessian at $\bar\bu$ maps the
horizontal tangent space into itself. The condition in part (ii) is the invertibility of
its restriction to this space.

\begin{proof}[Proof of Theorem~\ref{thm:KS-linear-rate}(i)]
Since $G\in C^2(\K^p;\R)$, \ref{as:C2} holds. By
Appendix~\ref{app:lift-xc}, the energy \eqref{eq:KS} has a real analytic lifting
\eqref{eq:KL-lift} at every feasible point, so Lemma~\ref{lem:KL-lift} gives
\eqref{eq:LS} at every constrained critical point.
Theorem~\ref{thm:A}(i)--(iii) gives descent and critical
accumulation points. Proposition~\ref{prop:conv} in
Section~\ref{sec:LS} then gives convergence of both sequences and
the finite length of the auxiliary sequence.
\end{proof}

\begin{proof}[Proof of Theorem~\ref{thm:KS-linear-rate}(ii)]
Right multiplication by a unitary matrix $Q$ (orthogonal over $\R$) preserves
the density and the summed quadratic terms in \eqref{eq:KS} and maps $T_{\bar\bu}\St$ onto $T_{\bar\bu Q}\St$.
Thus $E_h'(\bar\bu Q)[\xi Q]=E_h'(\bar\bu)[\xi]=0$ for all $\xi\in T_{\bar\bu}\St$,
so the orbit $\mathcal K=\bar\bu U(p)$, or $\bar\bu O(p)$ over $\R$, consists of
critical points. Since $\bar\bu^*M\bar\bu=I_p$, the linear map $Q\mapsto\bar\bu Q$ is
injective, so it embeds this compact group and $\mathcal K$ is a smooth submanifold of $\St$.

For $\Omega^*=-\Omega$, set $\bu(t)=\bar\bu\exp(t\Omega)$ and $Y(t)=\Lambda(\bu(t))$, which
is $C^1$ in $t$ by \ref{as:C2} and \eqref{eq:explicit-multiplier}.
Differentiating $\nabla E_h(\bu(t))=\bu(t)Y(t)$ at $t=0$ and taking the inner product
with $\eta\in T_{\bar\bu}\St$ gives
\[
 \hp{\Hess(E_h|_{\St})(\bar\bu)[\bar\bu\Omega]}\eta
 =E_h''(\bar\bu)[\bar\bu\Omega,\eta]-\hp{\bar\bu\Omega Y(0)}\eta
 =\hp{\bar\bu Y'(0)}\eta=0,
\]
since $Y'(0)$ is Hermitian and $\bar\bu Y'(0)$ is normal by \eqref{eq:normal}.
Thus the Hessian annihilates $T_{\bar\bu}\mathcal K=\{\bar\bu\Omega:\Omega^*=-\Omega\}$.

By \eqref{eq:tangent}, any $\xi\in T_{\bar\bu}\St$ has the orthogonal decomposition
$\xi=\bar\bu\Omega+\xi_0$ with $\Omega=\bar\bu^*M\xi=-\Omega^*$ and $\bar\bu^*M\xi_0=0$.
By self-adjointness, the Hessian maps the horizontal space into itself.
If $\xi$ lies in the kernel, so does $\xi_0$, which vanishes by horizontal invertibility.
Thus $\ker\Hess(E_h|_{\St})(\bar\bu)=T_{\bar\bu}\mathcal K$.
For $p=1$ over $\R$, $\mathcal K=\{\pm\bar\bu\}$ and Theorem~\ref{thm:rate}(i)
applies. Otherwise $\dim\mathcal K>0$ and Theorem~\ref{thm:rate}(ii) applies.
\end{proof}

For the energy \eqref{eq:discrete-KS-energy}, with $n=(n_a)_a$ and
$e_{\rm xc}'$ applied entrywise, the discrete Hamiltonian is
\begin{equation}\label{eq:KSham}
 H_{{\rm KS},h}[n]
 =\tfrac12M^{-1}\mathsf S+M^{-1}B_{\rm nl}
       +\operatorname{diag}(V_{\rm loc}+A_hn+e_{\rm xc}'(n)).
\end{equation}
The gradient is $\nabla E_h(\bu)=2H_{{\rm KS},h}[n_\bu]\bu$,
where $n_\bu$ is the density of $\bu$. Stationarity gives
$H_{{\rm KS},h}[n_{\bar\bu}]\bar\bu=\bar\bu\Lambda(\bar\bu)/2$,
so the physical orbital energies are the eigenvalues of $\Lambda(\bar\bu)/2$.

\emph{A sufficient gap condition for Dirac exchange.}
To illustrate when the horizontal nondegeneracy condition in
Theorem~\ref{thm:KS-linear-rate}(ii) holds, consider nodal quadrature with
$M=\operatorname{diag}(w_a)$, a nonnegative Hartree form, i.e.,
$\sum_aw_ag_a(A_hg)_a\ge0$ for all real $g=(g_a)_a$, and $e_{\rm xc}=e_{\rm x}$ in \eqref{eq:exc}. Suppose $\bar\bu$ spans the
lowest $p<N$ eigenstates of $H_{{\rm KS},h}[n_{\bar\bu}]$ (an Aufbau
state). For the ordered physical eigenvalues $\epsilon_j$ and nodal
densities $n_a=f|\bar\bu_a|^2$, the condition is
\[
 \varepsilon_{\rm gap}:=2(\epsilon_{p+1}-\epsilon_p)>\mu_{\rm xc},
 \qquad \mu_{\rm xc}:=\tfrac{16}{9}c_{\rm x}\max_a n_a^{1/3}.
\]
Here $\bar\bu_a\in\K^p$ is the vector of orbital values at node $a$. For a
horizontal direction $\xi$, i.e., $\bar\bu^*M\xi=0$, set
$\delta\rho_a=2\operatorname{Re}(\bar\bu_a^*\xi_a)$.
Along $\bar\bu+t\xi$ we have $\rho_a(t)=\rho_a+t\delta\rho_a+t^2|\xi_a|^2$.
In the second derivative of \eqref{eq:KS}, the terms with $\rho_a''(0)=2|\xi_a|^2$
combine with the kinetic and nonlocal terms to give the first term below
by \eqref{eq:KSham} and the self-adjointness of $A_h$.
The cross term in the second derivative of $\tfrac f2\rho_a(A_h\rho)_a$
is $f\delta\rho_a(A_h\delta\rho)_a$. For exchange at $n_a>0$, the chain rule gives
$f^{-1}e_{\rm x}''(n_a)(f\delta\rho_a)^2=fe_{\rm x}''(n_a)\delta\rho_a^2$.
The constrained Hessian quadratic
form, i.e., the second derivative of
$E_h(\bu)-\tfrac12\operatorname{Re}\operatorname{tr}(\Lambda(\bar\bu)\bu^*M\bu)$ at $\bar\bu$
along $\xi$, is
\[
 2\operatorname{Re}\operatorname{tr}\big(\xi^*MH_{{\rm KS},h}[n_{\bar\bu}]\xi\big)
 -\operatorname{Re}\operatorname{tr}\big(\Lambda(\bar\bu)\xi^*M\xi\big)
 +f\sum_aw_a\delta\rho_a(A_h\delta\rho)_a
 +f\sum_{a:n_a>0}w_ae_{\rm x}''(n_a)\delta\rho_a^2.
\]
If $n_a=0$, then $\bar\bu_a=0$ and $G(t\xi_a)=O(|t|^{8/3})$, so
the exchange contribution to the second derivative at this node is zero. The
first two terms form the frozen-density term. Since
$MH_{{\rm KS},h}[n_{\bar\bu}]$ is Hermitian and the columns of $\xi$ are $M$-orthogonal
to the eigenvectors of the lowest $p$ eigenvalues, the first term is at least
$2\epsilon_{p+1}\norm\xi_H^2$. Since the eigenvalues of $\Lambda(\bar\bu)$ are
$2\epsilon_1,\ldots,2\epsilon_p$, the second term is at least
$-2\epsilon_p\norm\xi_H^2$. Thus the frozen-density term is at least
$\varepsilon_{\rm gap}\norm\xi_H^2$. The third term, the Hartree variation, is
nonnegative by assumption. For the last term, the exchange variation, the
Cauchy--Schwarz inequality in $\K^p$ gives
$\delta\rho_a^2\le4|\bar\bu_a|^2|\xi_a|^2=4f^{-1}n_a|\xi_a|^2$. Since $e_{\rm x}''<0$ and
$4ne_{\rm x}''(n)=-\tfrac{16}{9}c_{\rm x}n^{1/3}$ by \eqref{eq:exc}, each summand satisfies
\[
 fw_ae_{\rm x}''(n_a)\delta\rho_a^2\ge4w_an_ae_{\rm x}''(n_a)|\xi_a|^2
 =-\tfrac{16}{9}c_{\rm x}n_a^{1/3}w_a|\xi_a|^2\ge-\mu_{\rm xc}w_a|\xi_a|^2.
\]
Since $\norm\xi_H^2=\sum_aw_a|\xi_a|^2$ for nodal quadrature, the constrained Hessian
quadratic form is at least $(\varepsilon_{\rm gap}-\mu_{\rm xc})\norm\xi_H^2$. Hence the
horizontal Hessian is positive definite, and in particular invertible.

\section{Numerical experiments}\label{sec:numerics}
We test the Davis--Yin splitting scheme~\cite{DY} in \eqref{eq:algorithm}
on three three-dimensional benchmarks: a coupled GP condensate with $p=3$
components on a $511^3$ finite-difference grid ($4.0\times 10^8$ unknowns,
Section~\ref{sec:numGP3d}), an isolated pentacene molecule in KS density
functional theory with $p=51$ orbitals on a $Q^8$ spectral-element mesh
($191^3$ interior nodes, Section~\ref{sec:numKScompare}), and periodic KS
water boxes in a plane-wave basis with $p=512$, $p=1024$, and $p=4096$
orbitals (Section~\ref{sec:numKSaccel}).
These tests use real components and orbitals, and
Section~\ref{sec:numKScomplex} adds a small KS test for methane with complex orbitals.
For GP, the variant DYS~II with Anderson acceleration and nonlinear PCG
are the two fastest of nine solvers, within $3\%$ of each other.
For KS, DYS with Anderson acceleration is as fast as Riemannian Newton,
the fastest of the other solvers, on the pentacene problem, and about $1.5$ times faster
than RCG on the smaller water problems and about $1.7$ times faster with $p=4096$.
Section~\ref{sec:discrete} specifies
the stopping criteria, Anderson acceleration, and timing protocol.

Theorems~\ref{thm:ob-critical} and~\ref{thm:KS-linear-rate} hold for any
constant step size below the thresholds $\gamma_{\rm GP}$ in \eqref{eq:gp-step}
and $\gamma_{\rm KS}$ in \eqref{eq:ks-step}, which are only sufficient conditions
derived from worst-case bounds. As in~\cite{GPE}, the step sizes in our
experiments are much larger than these thresholds, for GP by several orders of
magnitude (Section~\ref{sec:numGP3d}). Unlike~\cite{GPE}, where the step size
$\gamma_k=c/L_k$ varies with the Lipschitz constant $L_k$ of $\nabla F_h$ at the
current iterate, we use a constant step size $\gamma$ tuned by a few trial runs,
since the theorems are for constant step sizes and Anderson acceleration is
applied to the iteration map with a fixed step size.

\subsection{Implementation details}\label{sec:discrete}
All runs use JAX in double precision. We measure stationarity of all components or
orbitals in the discrete $L^2$ norm
$\norm V_h^2=\operatorname{Re}\tr(V^*MV)$ with the original mass matrix $M$, before the GP rescaling
\eqref{eq:scaling}. The stopping test is $r_k\le10^{-8}$, where
\begin{equation}\label{eq:rk}
 r_k=\norm{g_h(\bu^k)}_h.
\end{equation}
Here $g_h$ is the projected gradient in \eqref{eq:explicit-multiplier},
given componentwise by \eqref{eq:ob-residual} for GP. We have
$\norm{\cdot}_h=\sqrt{N_*}\norm{\cdot}_H$ for GP by \eqref{eq:ON} and
$\norm{\cdot}_h=\norm{\cdot}_H$ for KS. KS calculations using DYS also require
$\norm{R_\gamma(\bz^k)}_n\le10^{-8}$ for the multiplier residual in
\eqref{eq:residual}.

\emph{Anderson acceleration.}
Let $T_\gamma$ be the auxiliary update in \eqref{eq:algorithm} and
$d^k=T_\gamma(\bz^k)-\bz^k$. One \emph{map evaluation} is one evaluation of
$T_\gamma(\bz)$, which consists of one projection
$P(\bz)$, one gradient $\nabla F_h$, and one $(I-\gamma\Delta_h)^{-1}$ solve,
and also supplies $\Ly_\gamma(\bz)$ and the residuals at $P(\bz)$. DYS + AA($m$) applies Anderson
acceleration~\cite{WalkerNi} to $T_\gamma$. With $1\le m_k\le m$ stored
differences, let $D_z$ and $D_d$ have columns of successive differences
of $\bz$ and $d$, respectively. For mixing parameter $\beta_{\rm AA}$, the candidate is
\begin{equation}\label{eq:AA}
 \begin{aligned}
 \theta^k&=\operatorname*{arg\,min}_{\theta\in\R^{m_k}}
   \bigl\{\norm{d^k-D_d\theta}_h^2+\eta_k\norm\theta_2^2\bigr\},\\
 \bz_{\rm AA}^{k+1}&=\bz^k+\beta_{\rm AA}d^k-(D_z+\beta_{\rm AA}D_d)\theta^k,
 \qquad
 \eta_k=10^{-10}\max\bigl\{m_k^{-1}\textstyle\sum_i\norm{(D_d)_i}_h^2,10^{-300}\bigr\}.
 \end{aligned}
\end{equation}
An Anderson candidate is accepted when its Lyapunov value \eqref{eq:lyap}
is defined, finite, and at most $\Ly^k+10^{-13}|\Ly^k|$.
Testing $\bz_{\rm AA}^{k+1}$ in this safeguard takes one map evaluation. If
the candidate is accepted, this evaluation supplies $T_\gamma(\bz^{k+1})$ for the next step. If it is rejected, we
discard that evaluation, clear the history, and take the plain DYS step
$T_\gamma(\bz^k)$ already computed, which is also used when the history is
empty. Thus $K$ updates with $n_{\rm rej}$ rejections use $K+1+n_{\rm rej}$
map evaluations, including the initial evaluation.
The convergence theorems are proved for DYS without acceleration, with
the same operator $-\Delta_h$ for all components and $\bz^0=\bu^0$. Anderson acceleration,
DYS~II (Section~\ref{sec:numGP3d}), and the unnormalized $\bz^0$ of the water
tests are not covered by them and are tested as practical variants.

\emph{Timing.}
We report single-run wall-clock times after setup and JIT warm-up, with
stopping checks included for the GP, water, and methane tests. The pentacene convergence
plots use diagnostic runs that record residuals and energies at each
iteration or map evaluation.

\subsection{Numerical tests for coupled GP}\label{sec:numOB}\label{sec:numGP3d}
\begin{figure}[!tp]
\centering
\includegraphics[width=0.95\linewidth]{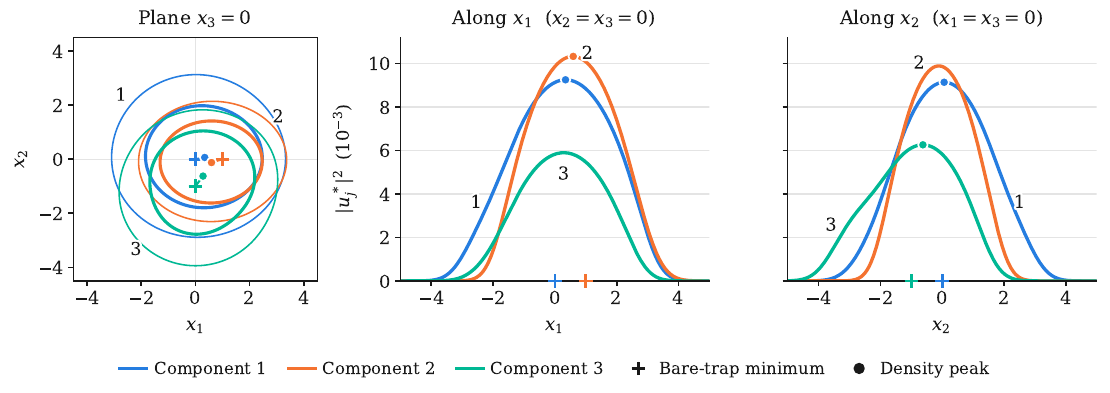}
\caption[Ground-state densities of the three-component GP problem]{Ground-state
densities $|u_j^\ast|^2$ computed by DYS + AA(5) on the $511^3$ grid.
Left: contours on the plane $x_3=0$ at $10\%$ (thin) and $50\%$ (thick) of
each component's maximum. Middle and right: the densities along the $x_1$
axis and the $x_2$ axis. Crosses mark the bare-trap minima and dots mark the
density peaks. The middle and right panels show the trap minima on the axis
and the maxima along it.}
\label{fig:GP3d-state}
\end{figure}

This test compares four Davis--Yin variants with five established
solvers on a large three-component condensate on one GPU.
We use the coupled GP energy \eqref{eq:ob-energy} on $\Omega=(-8,8)^3$ with
homogeneous Dirichlet conditions.
The masses, interaction matrix, and traps are
\[
\begin{gathered}
 (N_1,N_2,N_3)=(0.5,0.3,0.2),\qquad
 \mathsf B=2000\begin{pmatrix}
 1&-0.5&0.3\\-0.5&1&-0.4\\0.3&-0.4&1
 \end{pmatrix},\\
 V_1=x^2+y^2+z^2,\quad V_2=(x-1)^2+2y^2+z^2,\quad
 V_3=x^2+(y+1)^2+2z^2.
\end{gathered}
\]
The interaction matrix is positive definite and includes both attractive and
repulsive cross interactions. The benchmark uses seven-point finite differences
on $N_h^3$ interior nodes with $N_h=511$, $h=16/(N_h+1)$, and $M=h^3I$.
We start from $u_j^0=\sqrt{N_j/(h^3N_h^3)}$ with $Z^0=U^0$.
Only edges from an interior node to a zero boundary value contribute to the
initial kinetic energy. There are $6N_h^2$ such edges, giving total kinetic
energy $3/(N_hh^2)$ since $\sum_jN_j=1$.

\suppressfloats[t]
Figure~\ref{fig:GP3d-state} shows the three overlapping components and the
displacement of each density peak from its bare-trap minimum.
Components 1 and 2, which attract each other, have their peaks at
$x_1=0.34$ and $x_1=0.59$, between the trap minima at $x_1=0$ and $x_1=1$,
and component 2 reaches the largest density although its mass is smaller
than that of component 1. On the central slice, each peak coincides at
a grid node with the minimum of
$V_j+\sum_{i\ne j}\kappa_{ij}|u_i^\ast|^2$, the trap plus cross interactions.

\begin{table}[tp]
\centering\small\setlength{\tabcolsep}{8pt}
\begin{tabular}{@{}lrr@{}}
\toprule
Method & Count & Solver time (s)\\
\midrule
DYS, $\gamma=0.0083$ & 450 & 101.74\\
DYS + AA(5), $\gamma=0.007$ & 118 & 37.62\\
DYS~II, $\gamma=0.025$ & 150 & 30.99\\
DYS~II + AA(5), $\gamma=0.017$ & 58 & 16.85\\
GFLM, $\tau=0.02$, $\alpha=60$ & 450 & 102.67\\
Alternating eaRGD, $\tau=0.7$ & 73 & 58.45\\
Alternating LgrRGD & $29+7$ & 44.84\\
Riemannian Newton & $29+4$ & 33.03\\
Nonlinear PCG, $\alpha=30$ & 41 & 16.42\\
\bottomrule
\end{tabular}
\medskip
\caption{Three-component GP on a $511^3$ grid with $400\,298\,493$ unknowns
on one 80~GB A100 GPU.
Counts are DYS and DYS~II iterations, AA map evaluations ($116$ and $56$
updates, each with the initial evaluation and one rejection), GFLM steps, eaRGD sweeps, start-up sweeps plus
solver steps for LgrRGD and Newton, and PCG iterations. Times include start-up
and checks every ten plain DYS or DYS~II iterations or GFLM steps, or at each
map evaluation, sweep, Newton step, or PCG iteration. Final residuals
lie between $10^{-9}$ and $10^{-8}$.}
\label{tab:GP3d}
\end{table}

\begin{figure}[!tp]
\centering
\includegraphics[width=0.85\linewidth]{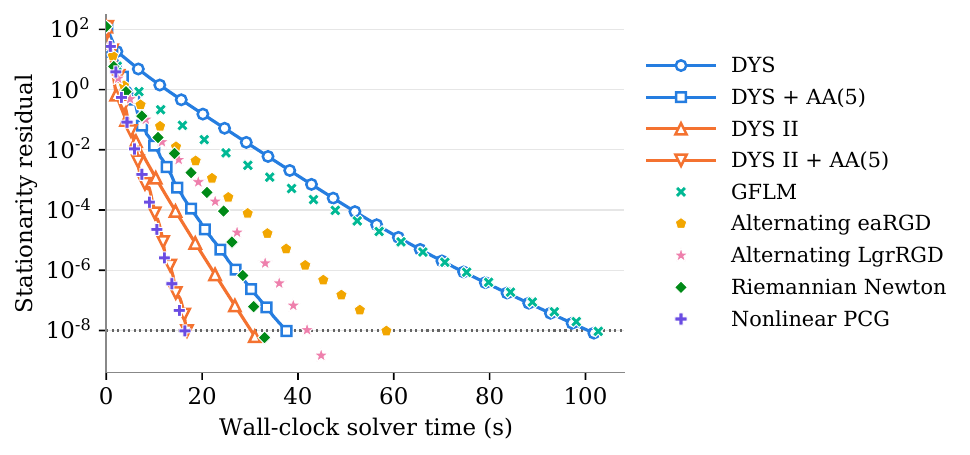}
\caption{Stationarity residual versus wall-clock solver time for the nine
solvers of Table~\ref{tab:GP3d} on the $511^3$ grid. Each curve ends at the
solver time listed in the table. The LgrRGD and Newton curves include the
eaRGD start-up. The dotted line marks the $10^{-8}$ tolerance.
The four DYS variants are drawn as lines with open markers, and the other
solvers as filled markers.}
\label{fig:GP3d-methods}
\end{figure}

\emph{Methods compared.}
Write $D(v)=\operatorname{diag}(v)$ and let $q_j^k$ and $\lambda_{j,k}$
denote the effective potential and Rayleigh quotient from
\eqref{eq:ob-residual}.
DYS and DYS + AA(5) use fast sine transforms. DYS + AA(5) applies them one
component at a time to reduce memory. Both accelerated variants use five
stored differences and unit mixing.
DYS~II~\cite[scheme~(1.7)]{GPE} moves the trap into the implicit part, i.e., for
component $j$ it replaces $I-\gamma\Delta_h$ in \eqref{eq:algorithm} by
$I+\gamma(-\Delta_h+D(V_j))$ and keeps only the interaction explicit. The
traps are separable here, and we apply the inverse by per-axis dense
tensor-product transforms~\cite{LiuZhang}.
On this grid, the worst-case sufficient threshold $\gamma_{\rm GP}$ in
\eqref{eq:gp-step} is at most $1.14\cdot10^{-10}$, because $U_{\max}$ in
\eqref{eq:ob-constants} bounds
every nodal density using the total mass divided by $h^3$, whereas along the
computed trajectory the nodal densities remain $O(1)$ and permit the much
larger steps in Table~\ref{tab:GP3d}.

The alternating methods use the latest available components in $q_j^k$.
Alternating eaRGD solves with $-\Delta_h+D(q_j^k)$, takes a relaxed
inverse-iteration step, and normalizes the updated component. Alternating
Lagrangian-based Riemannian gradient descent (LgrRGD) solves with
$-\Delta_h+D(q_j^k+2\kappa_{jj}|u_j^k|^2)-\lambda_{j,k}I$ against the
component residual and the current component to form a tangent direction.
It then takes a unit step and normalizes. Riemannian Newton solves the
coupled tangent-space Hessian system and takes a full retracted step.
LgrRGD and Riemannian Newton~\cite[Section~5]{AHPSoblique} start with eaRGD
sweeps to residual $10^{-4}$.
During start-up, each component takes the lowest-energy normalized update
among $400$ equally spaced steps in $[0.005,2]$.
eaRGD, LgrRGD, and Newton solve their linear systems by preconditioned
conjugate gradients with tolerance $0.1$ relative to the initial
linear residual and the separable preconditioner
$(-\Delta_h+\operatorname{diag}(V_j))^{-1}$, applied by dense tensor-product
transforms~\cite{LiuZhang}. For unshifted eaRGD, the inner iteration stops at nonpositive
curvature and the outer sweep uses the last inner iterate.

The gradient flow with Lagrange multiplier (GFLM)~\cite{LiuCai} solves
with $(1+\tau\alpha_j^k)I-\tau\Delta_h$ and right-hand side
$[(1+\tau(\alpha_j^k+\lambda_{j,k}))I-\tau D(q_j^k)]u_j^k$.
It normalizes the result to mass $N_j$. It uses $\alpha_j^k=60$, $\tau=0.02$, and the
same sine transforms as DYS. Nonlinear PCG follows~\cite[Algorithm~2]{ALT} with
Polak--Ribi\`ere$+$. All components move along a
common geodesic of $\mathcal M_{{\rm GP},h}$ to the first stationary point
of the energy on it, computed from inner products of the iterate and the
search direction. The preconditioner for component $j$ is
$D_j^{1/2}(\alpha I-\Delta_h)^{-1}D_j^{1/2}$ with
$D_j=D\bigl((\alpha+\max\{q_j^k,0\})^{-1}\bigr)$ and $\alpha=30$, after the
combined preconditioner of~\cite{ALT}. We tuned the parameters listed in
Table~\ref{tab:GP3d} on this grid.

The smallest nodal value along the DYS + AA(5) trajectory was
$-1.20\cdot10^{-2}$. Its final iterate, shown in Figure~\ref{fig:GP3d-state},
has smallest nodal value $-5.84\cdot10^{-12}$. The final plain DYS iterate
had no nodal value below
$-1.04\cdot10^{-11}$. Plain DYS and DYS + AA(5) ended with stationarity
residuals of $8.17\cdot10^{-9}$ and $9.60\cdot10^{-9}$, respectively, and
the same recorded energy.
Thus Anderson acceleration does not keep the iterates positive along the
way. Since the nonnegative critical point is unique by
Lemma~\ref{lem:ob-ground}, the two final iterates, stationary to the
tolerance and nonnegative up to about $10^{-11}$, are consistent with
convergence to the same discrete ground state.

Figure~\ref{fig:GP3d-methods} shows the residual histories of the runs in
Table~\ref{tab:GP3d}.
DYS~II + AA(5) and nonlinear PCG have the shortest solver times, which agree
within $3\%$ (Table~\ref{tab:GP3d}). They use $54.7$ and $40.8$~GiB of peak
memory, respectively.
Even without acceleration, DYS~II is faster than Riemannian Newton
($30.99$~s against $33.03$~s).
Plain DYS~II uses $21.9$~GiB and takes about one-third
of the solver time of plain DYS, which uses $28.9$~GiB. The nine solvers agree
in final energy within $2\cdot10^{-15}$.

\FloatBarrier
\subsection{Solver performance and electronic structure of pentacene}\label{sec:numKScompare}\label{sec:numKSpent}
\begin{figure}[!tp]
\centering
\includegraphics[width=\linewidth]{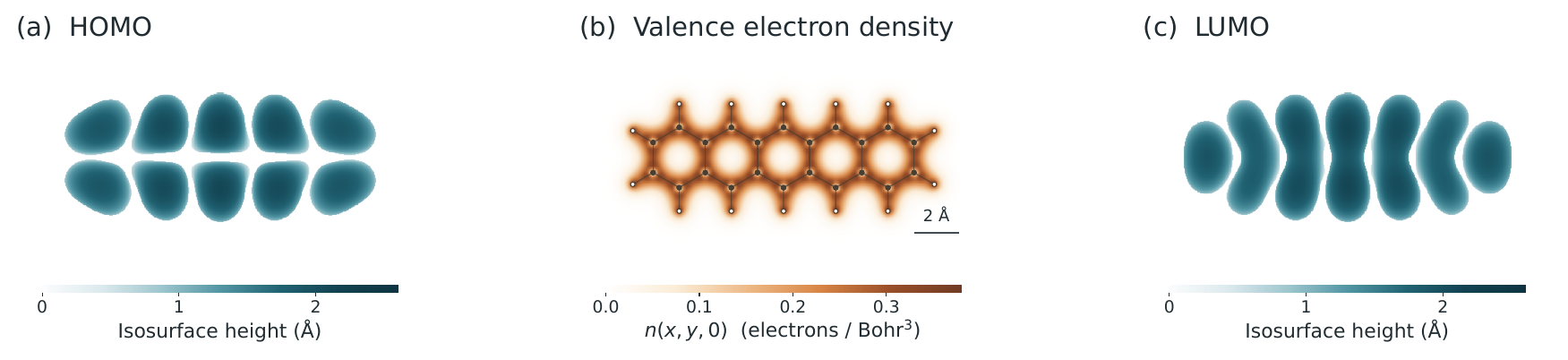}
\caption[Electronic structure of isolated pentacene from the converged DYS solution]{Electronic
structure of isolated pentacene from the converged DYS solution. Panels (a) and (c)
show top views of the HOMO and LUMO at the orbital probability density
$|\psi|^2=5\times10^{-4}\,\text{\AA}^{-3}$, for comparison with the
constant-$|\psi|^2$ contours in~\cite[Figure~3]{Repp}. Color gives the height of the upper isosurface
above the molecular plane in \AA. Panel (b) shows the valence electron density
$n(x,y,0)$ in that plane, with the molecular framework superimposed.}
\label{fig:pentfields}

\medskip
\includegraphics[width=0.88\linewidth]{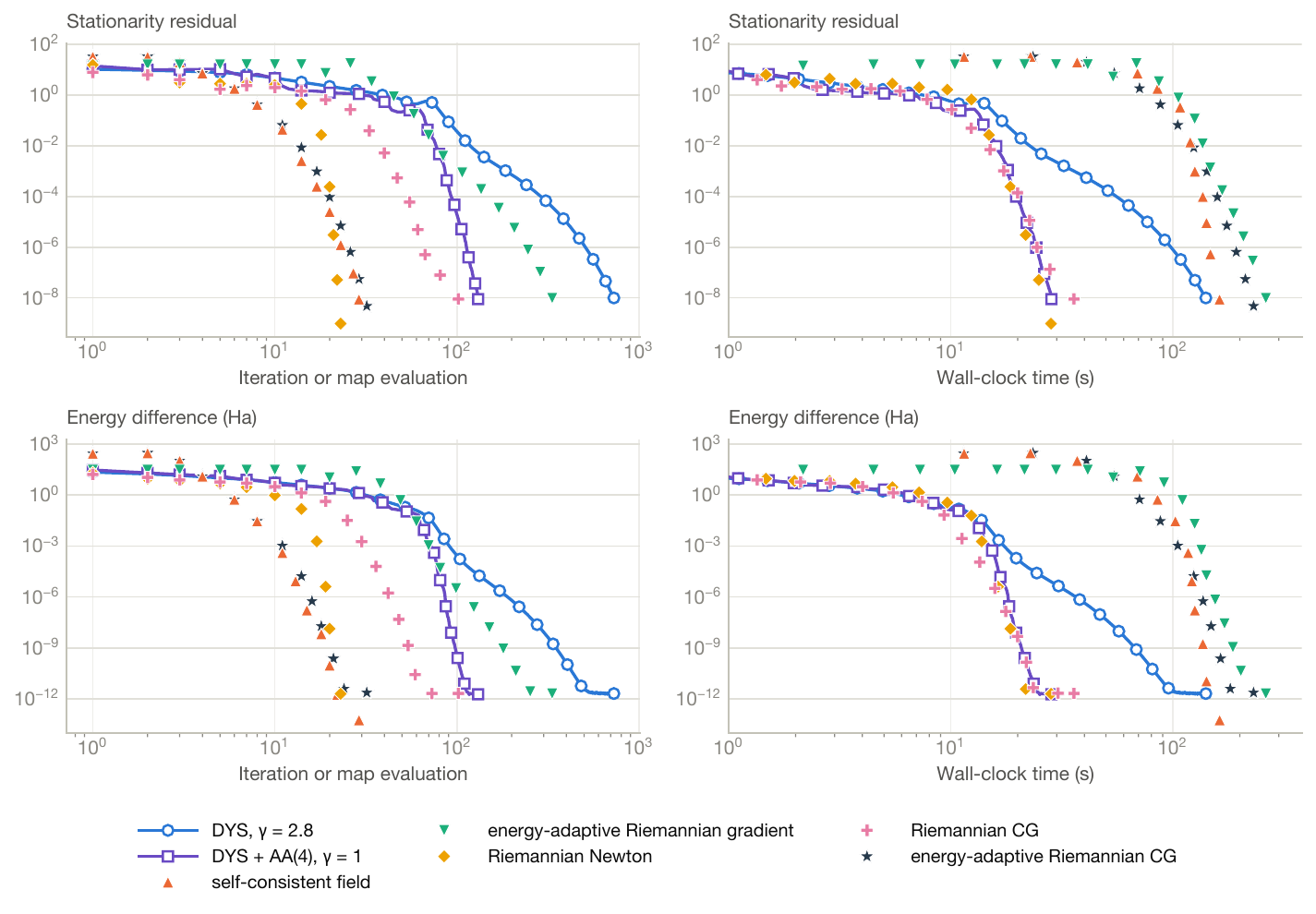}
\caption[Pentacene convergence by step and wall-clock time]{Pentacene on
$191^3$ spectral-element nodes ($51\times191^3\approx355$ million unknowns) and one GH200 GPU. The top row shows the
stationarity residual $r_k$ in \eqref{eq:rk} and the $10^{-8}$ target. The bottom row shows
$|E_h(\bu^k)-E_{\rm ref}|$ in Hartree. Here $E_h$ is the electronic energy
divided by $f=2$, and $E_{\rm ref}$ is its value for a same-grid SCF run
with stationarity residual below $10^{-10}$.
The left panels show iteration count (map evaluations for DYS + AA(4), and
SCF sweeps followed by updates for the energy-adaptive Riemannian CG).
The right panels show measured wall-clock time, including diagnostics, from
1~s onward.
All horizontal axes are logarithmic.
The two DYS variants are drawn as lines with open markers, and the other
solvers as filled markers.}
\label{fig:KSpent}
\end{figure}

This test compares DYS and DYS + AA(4) with RCG, RGD, eaRCG, Riemannian Newton,
and SCF on an isolated molecule, and computes its frontier orbitals from the
converged DYS solution.
Pentacene ($\mathrm C_{22}\mathrm H_{14}$) has $p=51$ real, doubly occupied orbitals.
The carbon atoms form five fused regular hexagons of side $1.40$~\AA{} in
$x_3=0$, with the long axis along $x_1$. Each C--H bond extends radially
outward from its ring and is $1.09$~\AA{} long. We use degree-eight tensor-product
spectral elements on $24$ cells per axis of $(-18,18)^3$ Bohr with
homogeneous Dirichlet orbital conditions. Co-locating nine-point
Legendre--Gauss--Lobatto quadrature with the $Q^8$ nodal basis yields a
diagonal lumped mass matrix $M=\operatorname{diag}(w_a)$ on the $191^3$
interior nodes and makes $-\Delta_h=M^{-1}\mathsf S$ a Kronecker sum of
one-dimensional operators, so $-\Delta_h$ and $(I-\gamma\Delta_h)^{-1}$ diagonalize via one
$191\times191$ one-dimensional generalized eigenproblem~\cite{LiuShenZhang}
and the discrete energy matches~\eqref{eq:discrete-KS-energy}.

The discrete KS energy \eqref{eq:KS} combines Dirac exchange with PW92
correlation~\cite{PW92}, using the cubic continuation below $n_0=10^{-14}$ in
atomic units (Remark~\ref{rem:PW92}). We use separable dual-space Gaussian
pseudopotentials~\cite{GTH} with the LDA parameters in~\cite[Table~I]{HGH} and one nonlocal projector per carbon.
To prevent core aliasing when sampling at the Gauss--Lobatto nodes, we filter
the short-range local part and the projectors in radial Fourier space with a
cosine-squared taper on $[0.75q_c,q_c]$, where $q_c=\pi/h_{\rm eff}$ with
average nodal spacing $h_{\rm eff}=36/(24\cdot8)$ Bohr. We then add the smooth
tail $-Z\,\operatorname{erf}(r/r_f)/r$ ($r_f=6/q_c$) analytically and
normalize the sampled projectors in the discrete $L^2$ norm. For the isolated Hartree potential,
solid-harmonic multipole moments of $\rho$ through order ten specify Dirichlet
values on $\partial\Omega$ that are lifted into the interior stiffness solve of
$-\Delta_h v=4\pi\rho$. Replacing the resulting linear map $A_0+L$ by
$A_h=A_0+\tfrac12(L+M^{-1}L^TM)$ preserves the quadratic Hartree energy while
enforcing $MA_h=A_h^TM$.

All methods start from the polar projection of atom-centred $s$ and $p_x$
Gaussians of widths $1$ and $1.5$ Bohr, with Gaussian noise of standard deviation
$10^{-3}$ (seed $0$) and smoothing by $(\alpha-\Delta_h)^{-1}$,
$\alpha=5(2\pi/36)^2$.
DYS reuses the one-dimensional spectral-element diagonalization for the kinetic
inverse and the homogeneous Dirichlet part of the Poisson solve~\cite{LiuShenZhang}.
Scans selected $\gamma=2.8$ for DYS and $\gamma=1$,
$\beta_{\rm AA}=1.5$ in \eqref{eq:AA}, and history length four for DYS + AA(4).

\emph{Methods compared.}
The kinetic preconditioner $(I-\Delta_h/(2T_j))^{-1}$ uses orbital kinetic
energies $T_j$ floored at $10^{-8}$ Hartree. It preconditions the RCG
gradient and the inner solves in RGD, eaRCG, Newton, and SCF.
RCG uses Polak--Ribi\`ere$+$ with
tangent-projection transport, a quadratic trial step, and Armijo
backtracking~\cite[Section~8.3]{AbsMahSep2008}. The corrected energy-adaptive
RGD~\cite{APS} uses a Barzilai--Borwein trial step and a nonmonotone Armijo search.
It uses at most ten PCG steps in the discrete $L^2$ inner product (relative tolerance $10^{-3}$)
to solve $(2H_{{\rm KS},h}[n_{\bu^k}]+\sigma_k I)W=\bu^k$, where
$\sigma_k=0.5+\max\{0,-\lambda_{\min}(\Lambda(\bu^k))\}$ with $\Lambda$ as defined
in \eqref{eq:explicit-multiplier}. It forms a
tangent direction by projecting $W\operatorname{sym}((\bu^k)^*MW)^{-1}-\bu^k$.
Riemannian Newton~\cite{APSnewton}
uses up to fifteen truncated CG steps on the Grassmann manifold, with residual
target $\min(0.5,\sqrt{r_k})r_k$ and Armijo backtracking.
These three methods use polar retraction. SCF computes the occupied
eigenspace at the current input density with LOBPCG~\cite{LOBPCG}, then
updates the density by Pulay mixing~\cite{Pulay} with parameter $0.3$ and
history length six. LOBPCG takes at most
$30$ iterations, with tolerance $10^{-3}$ initially and subsequently one tenth
of the previous density residual clipped to $[10^{-10},10^{-3}]$.
The energy-adaptive RCG (eaRCG) of~\cite{PPS} is run with the algorithm and
the parameters of the molecular benchmark in~\cite{PPS}, without further tuning.
It starts with the SCF sweeps above until the density residual is below $0.1$.
To compute the energy-adaptive gradient at $Y=\bu^k$,
each eaRCG update approximately solves the Sylvester equation
\[
 HD-D(A-\mu I)=HY-YA,\qquad \mu=0.01\ \text{Hartree},
\]
where $H=H_{{\rm KS},h}[n_Y]$ and $A=Y^*MHY$.
We use block full orthogonalization with the kinetic
preconditioner, relative residual target $0.025$, and at most
ten block expansions. The line search uses polar retraction.

The highest occupied molecular orbital (HOMO) and the lowest unoccupied
molecular orbital (LUMO) are the frontier orbitals. Their shapes help
interpret scanning tunneling microscopy images at the electron-removal
and electron-addition resonances, respectively~\cite{Repp}.
For Figure~\ref{fig:pentfields} we repeated plain DYS on one 80~GB A100 with
the same model, start, step, and stopping criteria. At the converged density
we obtained the HOMO by occupied Rayleigh--Ritz and the LUMO by
LOBPCG in the discrete $L^2$ inner product on the orthogonal complement of the occupied space.

The HOMO has two rows of lobes along the molecular axis, and the LUMO lobes
extend across it. These shapes are comparable to the free-molecule
calculations in the bottom row of~\cite[Figure~3]{Repp}.

DYS + AA(4) is as fast as Riemannian Newton and ahead of RCG, SCF, eaRCG, and
RGD.
In the diagnostic runs on one GH200 GPU plotted in Figure~\ref{fig:KSpent}, DYS + AA(4)
reaches tolerance in $28.4$~s with $131$ map evaluations, including
$13$ rejected candidates. Newton reaches tolerance in $23$ iterations
($28.3$~s), RCG in $102$ ($35.9$~s), SCF in $29$ ($162.3$~s), and RGD
in $334$ ($262.2$~s). The eaRCG run takes ten SCF sweeps followed by $22$
eaRCG updates and reaches tolerance in $230.9$~s, of which $98.8$~s are spent in
the SCF sweeps. Plain DYS takes $729$ iterations and $140.7$~s.
In a separate plain DYS run with residual checks every ten iterations,
the first check meeting the tolerance is at iteration $730$, after $65.2$~s.
After the SCF sweeps, eaRCG needs only $22$ updates, comparable to the $23$
iterations of Newton, but each update solves a linear system that depends on
the iterate, by about eleven block Krylov steps, thus it is not among the fastest
methods in wall-clock time. The same was observed for the energy-adaptive metric
for GP in~\cite{ZhengZhang}. The wall-clock time of the energy-adaptive
methods depends on how these linear systems are solved. Following the
implementation in~\cite{PPS}, we solve them in eaRCG inexactly by preconditioned
Krylov iterations with the kinetic preconditioner, which is applied here by the
fast shifted Laplacian solver as in~\cite{ZhengZhang}.
The seven reported runs agree within $5\cdot10^{-12}$ Hartree on this
grid, with total energy $E_{\rm tot}=fE_h+E_{\rm ion\text{-}ion}\simeq-133.604$
Hartree. For a test charge of pentacene's extent in the same box, the order-ten
Hartree energy differs from its converged multipole value by about
$1.2\cdot10^{-3}$ Hartree.

\FloatBarrier
\subsection{Anderson acceleration for periodic water}\label{sec:numKSaccel}
This test measures what Anderson acceleration adds to DYS on periodic
water boxes, with RCG for reference, and then runs DYS + AA(4) and RCG on the largest
box with eight GPUs.
The periodic cubic water boxes use Dirac exchange, regularized PW92
correlation, and the same LDA pseudopotential parameter set, with one
nonlocal projector per oxygen.
The molecules have O--H bonds of $1.81$ Bohr and a bond angle of $104.5^\circ$.
Orientations are drawn with seed $0$, subject to a minimum-image separation
of $3$ Bohr between atoms of different molecules. The doubly occupied real orbitals belong to the $\Gamma$-point plane-wave space
with $\tfrac12|G|^2\le25$ Hartree and are stored in scaled real-symmetric
Fourier coordinates, in which $M=I_N$, $-\Delta_h=\operatorname{diag}(|G|^2)$,
and $(I-\gamma\Delta_h)^{-1}$ is an entrywise scaling $(1+\gamma|G|^2)^{-1}$
requiring no FFTs. Densities, $V_{\rm loc}$, $e_{\rm xc}$, and the zero-mean
periodic Hartree potential (solved diagonally in reciprocal space, with Ewald
ion--ion energy) are evaluated as in~\eqref{eq:KS} on a uniform $n^3$ real-space
FFT grid with weights $w_a=(L/n)^3$, using two inverse and one forward 3D
real-to-complex FFTs per orbital per DYS step (to save memory, each orbital is
transformed to the grid once for the density and again for the product with the
effective potential). The nonlocal projectors are sampled
and normalized in the discrete $L^2$ norm on the FFT grid once and then applied directly in packed
plane-wave space.

For $128$ and $256$ molecules ($p=512$ and $p=1024$ orbitals), the cell sides
are $L=29.565287$ and $37.249927$ Bohr, with body-centred and face-centred cubic
oxygen lattices, $N=154\,467$ and $308\,707$ real plane-wave coordinates per
orbital, and FFT grids of $n^3=160^3$ and $200^3$, respectively, run on one
80~GB A100 GPU.
We build $\bz^0$ from oxygen-centred $s,p_x,p_y,p_z$ Gaussians of widths
$1,1.5,2,2.5$ Bohr. We add Gaussian noise with standard deviation
$10^{-3}(L/n)^{3/2}$ in packed plane-wave coordinates (seed $0$) and smooth
with $(5(2\pi/L)^2 I-\Delta_h)^{-1}$. Both DYS variants start from this unnormalized $\bz^0$,
and RCG starts from $\bu^0=P(\bz^0)$.

\suppressfloats[t]
\begin{table}[!htbp]
\centering\small\setlength{\tabcolsep}{10pt}
\begin{tabular}{@{}rllrr@{}}
\toprule
Orbitals ($p$) & GPUs & Method & Iterations & Solver time (s)\\
\midrule
$512$ & 1 A100 (80~GB) & DYS & $316$ & $183.8$\\
      & & DYS + AA(4) & $76$ & $48.2$\\
      & & RCG & $63$ & $73.3$\\
\midrule
$1024$ & 1 A100 (80~GB) & DYS & $317$ & $751.0$\\
       & & DYS + AA(4) & $80$ & $206.2$\\
       & & RCG & $68$ & $309.6$\\
\midrule
$4096$ & 8 H200 (141~GB) & DYS + AA(4) & $154$ & $617.8$\\
       & & RCG & $148$ & $1061.7$\\
\bottomrule
\end{tabular}
\medskip
\caption{Solver performance for the periodic water tests.
Memory capacities are per GPU.
Measured solver times include residual evaluation and exclude setup and
compilation. Iterations count outer state updates. With zero AA rejections, the
$p=512$ and $p=1024$ DYS and DYS~+~AA(4) runs use one additional map evaluation
at the initial guess ($317$, $77$, $318$, and $81$ map evaluations), and the
$p=4096$ DYS~+~AA(4) entry (selected trial plus continuation) uses $156$ map evaluations,
including the initial evaluation and one repeated evaluation when continuing the
$40$-evaluation trial. The $p=4096$ RCG time is the measured $1120.9$~s minus
$59.2$~s of logged compilation.}
\label{tab:KSaccel}
\end{table}

\begin{figure}[!htbp]
\centering
\includegraphics[width=0.95\linewidth]{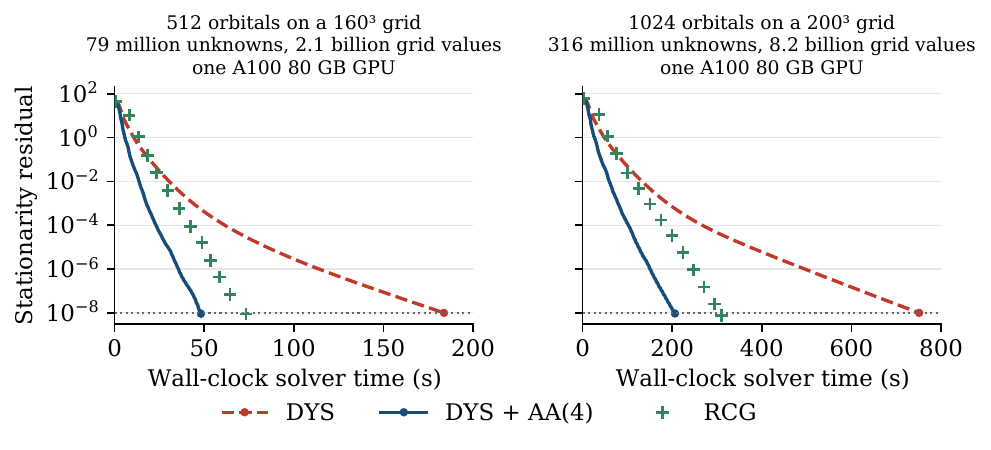}

\bigskip
\includegraphics[width=0.95\linewidth]{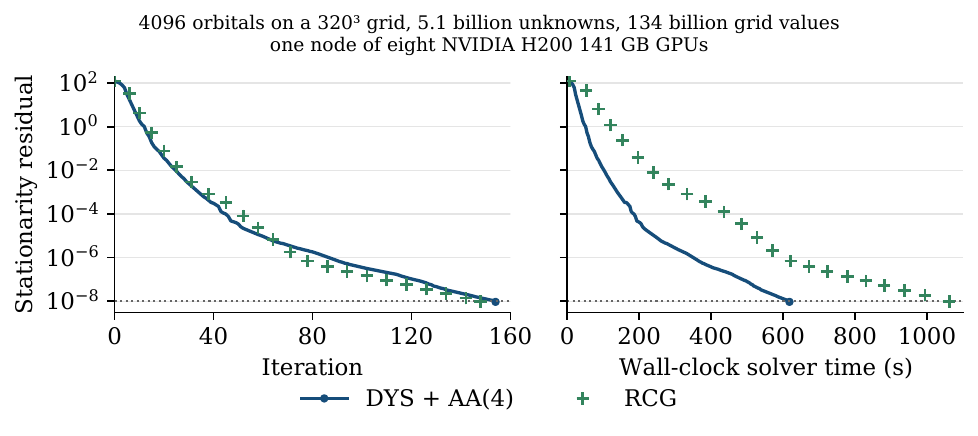}
\caption{Stationarity residual for the periodic water tests. The top row shows
the residual versus wall-clock solver time with $p=512$ and $p=1024$ orbitals. The
bottom row shows the residual versus iteration number (left) and wall-clock solver
time (right) with $p=4096$ orbitals, where the DYS + AA(4) time includes the selected
trial and its continuation and the RCG time is the measured solver time minus
$59.2$~s of logged compilation. The dotted lines mark the $10^{-8}$ tolerance.}
\label{fig:KSaccel}
\label{fig:KS4096}
\end{figure}

We use a common $\gamma=0.7$ to measure the effect of adding AA. With
$\beta_{\rm AA}=1.5$, AA(4) accepts all proposals and the plain-step safeguard
leaves $\gamma$ unchanged. RCG uses the direction update, line search, and
polar retraction described in Section~\ref{sec:numKScompare}, with the
plane-wave Teter preconditioner~\cite{PTA}. The batch size is $32$
orbitals.

The largest box contains $1024$ molecules on a body-centred cubic oxygen
lattice in a cell of side $L=59.130574$ Bohr. It has $p=4096$ orbitals with
$N=1\,233\,977$ real plane-wave coordinates each, evaluated on a $320^3$ FFT
grid in batches of $16$ orbitals across eight H200 GPUs (141~GB each). We pad
the packed plane-wave dimension to a multiple of eight (with seed-$0$ initial
noise on the padded layout) and alternate via all-to-all transposes on the
packed coefficients between coefficient-row sharding, used for Gram matrices, polar
projection, nonlocal projectors, the shifted-Laplacian inverse, and Anderson mixing, and
orbital sharding, so that all 3D FFTs run locally without inter-GPU
communication.
To choose the parameters of this run, we tested six settings from this
common initial guess, including variable step sizes,
with a nominal budget of $40$ map evaluations each.
We favoured lower total energy and used the smaller residual to break ties
within a relative energy tolerance of $10^{-7}$. The selected AA(4) run
used a fixed step $\gamma=0.7$ and unit mixing.
We then continued the selected run to the tolerance, after clearing its
Anderson history.
RCG starts from the projection $P(\bz^0)$ of the same initial guess and uses the settings
of the smaller boxes, with batches of $16$ orbitals on the same eight GPUs.

For $p=512$ and $p=1024$ orbitals, DYS + AA(4) is about $1.5$ times
faster than RCG at both sizes, and $3.8$ and $3.6$ times faster than plain
DYS (Table~\ref{tab:KSaccel} and the top row of Figure~\ref{fig:KSaccel}).
The three methods reach the same energy to roundoff.
This speed costs memory. At $p=1024$ orbitals, the Anderson history
raises peak memory from $17.0$ to $38.2$ GiB.
RCG uses $20.8$ GiB.

The selected run with $p=4096$ orbitals (the bottom row of Figure~\ref{fig:KS4096}) reaches
$r_k=9.26\cdot10^{-9}$ and
$\norm{R^k}_n=2.34\cdot10^{-9}$ in $154$ iterations ($156$ map evaluations).
Solver time is $617.8$~s for the selected trial and its continuation, or
$1404.1$~s with all six trials included.
RCG reaches $r_k=9.79\cdot10^{-9}$ in $148$ iterations, with the same energy to roundoff.
Its measured solver time of $1120.9$~s contains $59.2$~s of logged compilation, and the
remaining $1061.7$~s is about $1.7$ times the solver time of the selected DYS + AA(4) run.

\subsection{A test with complex orbitals}\label{sec:numKScomplex}
To test the scheme for $\K=\mathbb C$, we consider a methane molecule with C--H
bonds of $2.05$ Bohr in a periodic cubic cell of side $12$ Bohr, with $p=4$ doubly
occupied complex orbitals and Dirac exchange alone, discretized as in
Section~\ref{sec:numKSaccel} on a uniform $256^3$ FFT grid without the kinetic cutoff.
RCG, RGD, Newton, and SCF use the settings of Section~\ref{sec:numKScompare} with the
Teter preconditioner~\cite{PTA}, and all runs start from the same smoothed complex
random initial guess. With the residual tested every ten iterations, and every five
for RCG and Newton, DYS with $\gamma=0.5$ meets the tolerance at iteration $120$ after
$2.1$~s on one GH200 GPU, RCG at iteration $35$ after $3.4$~s, Newton at iteration
$15$ after $3.8$~s, SCF at iteration $30$ after $14.1$~s, and RGD at iteration $180$
after $53.2$~s. All runs reach the same total energy
$E_{\rm tot}\simeq-7.62407$ Hartree to roundoff.

\section{Concluding remarks}\label{sec:conclusion}
We have proved global convergence of the Davis--Yin splitting scheme
\eqref{eq:intro-dys} for minimizing the discrete coupled Gross--Pitaevskii and
Kohn--Sham energies. For the coupled GP problem with a positive definite
interaction matrix and a monotone discrete Laplacian, for every nonnegative feasible
initial guess and every constant step size
below the explicit threshold of Theorem~\ref{thm:ob-critical}, the iterates converge to
the unique positive discrete ground state, with no requirement that the initial
guess be close to it. For the KS problem in the local density approximation, for
every orthonormal initial guess and every constant step size below the
threshold of Theorem~\ref{thm:KS-linear-rate}, the whole sequence of orbitals
converges to a critical point of the discrete KS energy, with no spectral gap
assumption. In the numerical tests of Section~\ref{sec:numerics}, the scheme
requires only the inversion of a fixed shifted Laplacian in addition to a gradient
evaluation and a manifold projection at each iteration, and the constant step size
allows Anderson acceleration to be applied directly to the fixed point iteration,
which makes it efficient for large problems on GPUs. With Anderson acceleration,
which is not covered by the convergence theorems, the wall-clock performance of the
variant DYS~II is comparable to that of the nonlinear PCG method for coupled GP, and
DYS is as fast as the Riemannian Newton method on the pentacene problem and about
$1.5$ times faster than RCG on the periodic water boxes with $512$ and $1024$
orbitals and about $1.7$ times faster with $4096$ orbitals.

\appendix

\section{Derivation of the Davis--Yin scheme}\label{app:dys-derivation}
As in the scalar GP derivation~\cite[Appendix~B]{GPE}, minimizing
\eqref{eq:energy} over \eqref{eq:stiefel} is equivalent to minimizing
\begin{equation}
 \Phi(\bu)+\iota_{\Mset}(\bu)+F_h(\bu),\qquad
 \Phi(\bu)=\tfrac12a(\bu,\bu),
\end{equation}
over $H$. The indicator $\iota_{\Mset}$ is zero on $\Mset$ and $+\infty$
elsewhere. For a function $G$ and $\gamma>0$, the proximal step uses the
discrete $L^2$ norm,
\begin{equation}
 \operatorname{prox}_{\gamma G}(\bv)
 \in\operatorname*{arg\,min}_{\bw\in H}
 \left\{G(\bw)+\tfrac1{2\gamma}\norm{\bw-\bv}_H^2\right\}.
\end{equation}
For the indicator, this step is the nearest-point projection onto
$\Mset$. In block $j$, the change of variables
$\bw_j\mapsto n_j^{-1/2}M^{1/2}\bw_j$ reduces the minimization to
Frobenius-norm projection onto matrices with orthonormal columns.
For full-rank blocks the orthonormal polar factor gives
$\operatorname{prox}_{\gamma\iota_{\Mset}}(\bv)=P(\bv)$ as in \eqref{eq:polar}.

For the kinetic term $\Phi$, the first-order condition is
$-\Delta_h\bw+\gamma^{-1}(\bw-\bv)=0$. Hence
\begin{equation}
 \operatorname{prox}_{\gamma\Phi}(\bv)
 =(I-\gamma\Delta_h)^{-1}\bv=(M+\gamma\mathsf S)^{-1}M\bv.
\end{equation}
The third term $F_h$ enters through its gradient $\nabla F_h$. The proximal form
of Davis--Yin splitting~\cite[Algorithm~1]{DY} with unit relaxation is
\begin{equation}
 \left\{
 \begin{aligned}
 &\bu^k=\operatorname{prox}_{\gamma\iota_{\Mset}}(\bz^k),\\
 &\bx^k=\operatorname{prox}_{\gamma\Phi}
          \bigl(2\bu^k-\bz^k-\gamma\nabla F_h(\bu^k)\bigr),\\
 &\bz^{k+1}=\bz^k+\bx^k-\bu^k.
 \end{aligned}
 \right.
\end{equation}
Substituting the two proximal maps gives \eqref{eq:intro-dys}.

\section{\texorpdfstring{The \L{}ojasiewicz gradient inequality by analytic lifting}{The Lojasiewicz gradient inequality by analytic lifting}}\label{app:KL}
In this appendix, we prove that \eqref{eq:LS} holds at every constrained
critical point of the discrete GP and KS energies in Section~\ref{sec:extensions}.
In Appendix~\ref{app:lift}, we derive \eqref{eq:LS} from the classical
\L{}ojasiewicz gradient inequality for any energy with a real analytic lifting.
In Appendix~\ref{app:lift-xc}, we construct such a lifting for the
exchange--correlation energy \eqref{eq:exc}.

\subsection{The gradient inequality for constrained energies}\label{app:lift}
We identify complex variables with their real and imaginary parts.
For any function $\varphi$ that is real analytic near a critical point $\bar x$ in
a finite-dimensional real inner product space, there exist $c>0$ and
$0<\theta\le1/2$ such that
\begin{equation}\label{eq:KL-ambient}
 |\varphi(x)-\varphi(\bar x)|^{1-\theta}
 \le c\norm{\varphi'(x)}_*\qquad\text{for $x$ near $\bar x$},
\end{equation}
where $\norm{\cdot}_*$ is the dual norm. This is the classical
\L{}ojasiewicz gradient inequality~\cite{Loj63}, see also~\cite[Theorem~2.2(1)]{FM}.
For the exponent $\alpha\in(0,1)$ in~\cite[Theorem~2.2(1)]{FM} we can take
$1-\theta=\max\{\alpha,1/2\}$ since
$|\varphi(x)-\varphi(\bar x)|\le1$ near $\bar x$.
For example, $x^4$ satisfies \eqref{eq:KL-ambient} at zero with
$\theta=1/4$ despite its vanishing second derivative. Smoothness alone
does not suffice. For $\varphi(x)=e^{-1/x^2}$ extended by $\varphi(0)=0$,
the ratio $|\varphi(x)|^{1-\theta}/|\varphi'(x)|
=\tfrac12|x|^3e^{\theta/x^2}$ tends to infinity as $x\to0$ for every $\theta>0$.

The discrete KS energy is not real analytic at zero density, so we apply
\eqref{eq:KL-ambient} to a real analytic function of more variables. We say that
$E_h$ has a real analytic lifting at $\bar\bu\in\Mset$ if for
$\bu$ near $\bar\bu$ we can choose $s=s(\bu)\in\R^k$ continuously so that
\begin{equation}\label{eq:KL-lift}
 \widehat E_h(\bu,s(\bu))=E_h(\bu),\qquad
 \widehat E_h'(\bu,s(\bu))[\bv,r]=E_h'(\bu)[\bv],
\end{equation}
for all $\bv\in H$ and $r\in\R^k$, where $\widehat E_h$ is real analytic
near $(\bar\bu,s(\bar\bu))$. If $E_h$ is real analytic near $\bar\bu$,
then \eqref{eq:KL-lift} holds with $\widehat E_h=E_h$ and no auxiliary variable.

\begin{lemma}\label{lem:KL-lift}
If $E_h$ has a real analytic lifting \eqref{eq:KL-lift} at a constrained
critical point $\bar\bu$, then \eqref{eq:LS} holds at $\bar\bu$.
\end{lemma}
\begin{proof}[Proof of Lemma~\ref{lem:KL-lift}]
Let $\widehat L$ be the ordinary Lagrangian of Section~\ref{sec:iteration}
with $E_h$ replaced by $\widehat E_h$, i.e.,
\[
 \widehat L(\bu,s,Y)=\widehat E_h(\bu,s)
 -\tfrac12\langle Y,\gm\bu\bu-I\rangle_n,
\]
which is real analytic near $(\bar\bu,s(\bar\bu),\Lambda(\bar\bu))$ since the
second term is a polynomial.
For any $\bu,\bv\in H$ and $Y,D\in\mathcal H$,
the derivative of $\gm\bu\bu$ along $\bv$ is $\gm\bu\bv+\gm\bv\bu$. By
\eqref{eq:gram}, we have $Y\gm\bu\bv=\gm{\bu Y}\bv$ and
$\gm\bv\bu Y=\gm\bv{\bu Y}$, so \eqref{eq:weighted} and \eqref{eq:normfacts} give
$\langle Y,\gm\bu\bv+\gm\bv\bu\rangle_n=2\hp{\bu Y}\bv$. Thus
\[
 \widehat L'(\bu,s,Y)[\bv,r,D]=\widehat E_h'(\bu,s)[\bv,r]-\hp{\bu Y}\bv
 -\tfrac12\langle D,\gm\bu\bu-I\rangle_n.
\]
For $\bu\in\Mset$ near $\bar\bu$, the last term vanishes since $\gm\bu\bu=I$.
With $s=s(\bu)$ and $Y=\Lambda(\bu)$, \eqref{eq:KL-lift},
\eqref{eq:explicit-multiplier} and \eqref{eq:gfun} give
\begin{equation}\label{eq:KL-Lagrangian}
 \widehat L(\bu,s(\bu),\Lambda(\bu))=E_h(\bu),\qquad
 \widehat L'(\bu,s(\bu),\Lambda(\bu))[\bv,r,D]
 =\hp{\nabla E_h(\bu)-\bu\Lambda(\bu)}\bv=g(\bu)[\bv].
\end{equation}
Let $x_\bu=(\bu,s(\bu),\Lambda(\bu))$. By \eqref{eq:KL-Lagrangian},
$\widehat L'(x_{\bar\bu})=0$ since $g(\bar\bu)=0$. With
$\norm{(\bv,r,D)}^2=\norm\bv_{\Vs}^2+|r|^2+\norm D_n^2$,
\[
 \norm{\widehat L'(x_\bu)}_*
 =\sup_{\norm{(\bv,r,D)}\le1}|g(\bu)[\bv]|
 =\sup_{\norm\bv_{\Vs}\le1}|g(\bu)[\bv]|
 =\norm{g(\bu)}_{\Vs^*},
\]
since $\norm{(\bv,0,0)}=\norm\bv_{\Vs}\le\norm{(\bv,r,D)}$.
We set $s=s(\bu)$ after differentiation.
By continuity of $s$ and $\Lambda$, $x_\bu\to x_{\bar\bu}$ as $\bu\to\bar\bu$ in $\Mset$.
Taking $\varphi=\widehat L$, $\bar x=x_{\bar\bu}$ and $x=x_\bu$ in
\eqref{eq:KL-ambient} and using \eqref{eq:KL-Lagrangian}, we obtain \eqref{eq:LS},
\[
 |E_h(\bu)-E_h(\bar\bu)|^{1-\theta}
 =|\widehat L(x_\bu)-\widehat L(x_{\bar\bu})|^{1-\theta}
 \le c\norm{\widehat L'(x_\bu)}_*
 =c\norm{g(\bu)}_{\Vs^*}.\qedhere
\]
\end{proof}

For GP, the energy in \eqref{eq:GP-energy} is a polynomial, so
Lemma~\ref{lem:KL-lift} with $\widehat E_h=E_h$ gives \eqref{eq:LS} at every
constrained critical point.

\subsection{Analytic lifting of the exchange--correlation energy}\label{app:lift-xc}
For KS, we construct a real analytic lifting \eqref{eq:KL-lift} of the energy
\eqref{eq:KS} with the exchange--correlation energy \eqref{eq:exc}. In the orbital
values, the exchange term is not real analytic at zero density, and the
correlation term is in general not real analytic at the density $n_0$. We lift
the two terms separately.

\emph{Dirac exchange.}
At each quadrature point in \eqref{eq:KS}, we denote the density by $n=f|y_a|^2$.
The first-order Taylor polynomial of $e_{\rm x}(n)=-c_{\rm x}n^{4/3}$ in
\eqref{eq:exc} about $t^3$ for $t>0$
gives a polynomial in both variables,
\[
 \widehat e_{\rm x}(n,t)=-c_{\rm x}\bigl(t^4+\tfrac43t(n-t^3)\bigr)
 =-\tfrac13c_{\rm x}(4nt-t^4).
\]
At $t=n^{1/3}$ we have $\widehat e_{\rm x}(n,t)=e_{\rm x}(n)$,
$\partial_n\widehat e_{\rm x}=-\tfrac43c_{\rm x}t=e_{\rm x}'(n)$, and
$\partial_t\widehat e_{\rm x}=-\tfrac43c_{\rm x}(n-t^3)=0$, including at $n=0$.

\emph{Regularized correlation.}
Let $R$ be the polynomial in \eqref{eq:exc} and
$d=e_{\rm c}-R$ on $(0,\infty)$. Then
$d(n_0)=d'(n_0)=d''(n_0)=0$. With the first-order Taylor polynomial of
$d$ about $q>0$, we define
\[
 \widehat e_{\rm c}(n,q)=R(n)+d(q)+(n-q)d'(q).
\]
At $q=\max\{n,n_0\}$ we have
\[
 \widehat e_{\rm c}(n,q)=\widetilde e_{\rm c}(n),\qquad
 \partial_n\widehat e_{\rm c}=R'(n)+d'(q)=\widetilde e_{\rm c}'(n),\qquad
 \partial_q\widehat e_{\rm c}=(n-q)d''(q)=0.
\]
The last equality follows from $q=n$ or $d''(q)=d''(n_0)=0$.
Since $q\ge n_0>0$ and $d$ is real analytic on $(0,\infty)$, $\widehat e_{\rm c}$ is real
analytic near each such pair $(n,q)$.

In \eqref{eq:KS} we thus use $\widehat e_{\rm x}(n,t)$ for exchange and, when
included, $\widehat e_{\rm c}(n,q)$ for correlation, with separate variables
at each quadrature point. We first differentiate in the independent
variables $\bu,t,q$ and then set $t=n^{1/3}$ and $q=\max\{n,n_0\}$.
For $n=n(\bu)=f|y_a|^2$ and arbitrary directions $\bv,r_t,r_q$,
the identities above give
\[
 \partial_n(\widehat e_{\rm x}+\widehat e_{\rm c})\,n'(\bu)[\bv]
 +\partial_t\widehat e_{\rm x}\,r_t+\partial_q\widehat e_{\rm c}\,r_q
 =e_{\rm xc}'(n)n'(\bu)[\bv].
\]
The choices of $t$ and $q$ are continuous, and their derivatives do not enter.
Multiplying by $w_a/f$ and summing gives \eqref{eq:KL-lift}.
The remaining terms in \eqref{eq:KS} are
polynomials, so the lifted energy is real analytic near $(\bar\bu,s(\bar\bu))$
for every $\bar\bu\in\St$. Thus the energy \eqref{eq:KS} has a real analytic
lifting at every feasible point, and Lemma~\ref{lem:KL-lift} gives \eqref{eq:LS}
at every constrained critical point.

\section*{Acknowledgments}
We used Delta and DeltaAI at the National Center for Supercomputing
Applications (NCSA) through ACCESS allocation MTH260013~\cite{ACCESS2023}.
U.S.\ National Science Foundation (NSF) grants 2138259, 2138286, 2138307,
2137603, and 2138296 support the Advanced Cyberinfrastructure Coordination
Ecosystem: Services \& Support (ACCESS). The University of Illinois
Urbana--Champaign and NCSA jointly developed Delta and DeltaAI with
support from the State of Illinois and NSF awards OAC 2005572 and
OAC 2320345, respectively.

\section*{Data availability statement}
The numerical code and the Lean~4 proofs will be available at
\url{https://github.com/li4944/dys-gp-ks}. We have formalized the one-step descent
estimate and preservation of admissibility (Proposition~\ref{prop:one-step}) and the general
convergence results and rates (Theorem~\ref{thm:A}, Proposition~\ref{prop:conv},
and Theorem~\ref{thm:rate}). The formalization also covers Theorem~\ref{thm:ob-critical}
for coupled GP and Theorem~\ref{thm:KS-linear-rate} for KS over the stated step-size
ranges, including the proof of \eqref{eq:LS} by analytic lifting in Appendix~\ref{app:KL}.

\section*{Declaration of AI-assisted technologies}
The authors have used generative AI tools such as ChatGPT and Claude to assist with mathematical discussions, numerical implementation, and drafting the
manuscript. After using AI tools, the authors have carefully reviewed, edited, and polished the manuscript, and take full
responsibility for the content.

\bibliographystyle{amsplain}
\begingroup
\linespread{0.94}\selectfont
\bibliography{DYS_for_KS}
\endgroup
\end{document}